\documentclass[11pt]{amsart}
\usepackage[margin=1in]{geometry}
\usepackage{amsmath,amssymb,mathtools,mathrsfs}

\usepackage{xcolor}

\usepackage{hyperref}
\numberwithin{equation}{section}
\newtheorem{theorem}{Theorem}[section]

\newtheorem{lemma}[theorem]{Lemma}

\theoremstyle{remark}
\newtheorem{remark}[theorem]{Remark}
\newcommand{\R}{\mathbb R}
\newcommand{\Pp}{\mathbb P}
\newcommand{\dd}{\,\mathrm d}
\newcommand{\eps}{\varepsilon}
\newcommand{\ip}[2]{\left\langle #1,#2\right\rangle}
\newcommand{\norm}[2]{\|#1\|_{#2}}

\newcommand{\normmm}[2]{\bigg\|#1\bigg\|_{#2}}
\DeclareMathOperator{\diver}{div}

\makeatletter
\@namedef{subjclassname@2020}{\textup{2020} Mathematics Subject Classification}
\makeatother

\begin{document}
\title[Stability of the 3D Boussinesq equations]
{Stability of the 3D Boussinesq equations with horizontal viscosity and one-directional thermal diffusion}

\author[Tianyuan Yu]{Tianyuan Yu}
\address[T. Yu]{School of Science, Dalian Maritime University, Dalian, 116026, People's R. China}
\email{tianyuanyupde@163.com; tianyuanyu@dlmu.edu.cn}

\author[Yueyuan Zhong]{Yueyuan Zhong}
\address[Y. Zhong]{School of Mathematical Sciences, Suzhou University of Science and Technology, Suzhou, Jiangsu, 215009, People's Republic of China}
\email{yyzh@usts.edu.cn}

\author[Ning Zhu]{Ning Zhu}
\address[N. Zhu]{School of Mathematics, Shandong University, Jinan, Shandong, 250100, People's Republic of China}
\email{ning.zhu@sdu.edu.cn, mathzhu1@163.com}

\begin{abstract}
For the three-dimensional Boussinesq equations with horizontal viscosity in the whole space, we prove that thermal diffusion in a single horizontal direction suffices for global nonlinear stability of the hydrostatic balance.
Sufficiently small perturbations give rise to unique global solutions that remain uniformly small in $H^4$.
We also obtain explicit time decay rates for the velocity and temperature, with faster decay of the vertical velocity.
The main difficulty is to control the interaction between vertical shear and temperature gradients in the horizontal direction without diffusion.
The available pointwise bound on the shear yields a logarithmic loss in the fourth-order energy estimate. Using the time decay estimates, we decompose the shear into a principal part and a remainder whose $L^\infty$ norm is integrable in time. We then use the one-dimensional heat equation in the direction of thermal diffusion to construct a bounded weight that absorbs the contribution of the principal part and closes the $H^4$ estimate.
\end{abstract}

\maketitle

\section{Introduction}

The Boussinesq equations describe the interaction between fluid motion and temperature through buoyancy. In this work, we consider the three-dimensional incompressible Boussinesq equations on $\R^3$ with horizontal viscosity and thermal diffusion in the $x_1$ direction,
\begin{equation}\label{eq:Bouss}
\begin{cases}
 \partial_t U+U\cdot\nabla U+\nabla P
       =\nu\Delta_h U+\Theta e_3,\qquad x\in\R^3,\quad t>0,\\
 \partial_t\Theta+U\cdot\nabla\Theta=\kappa\partial_1^2\Theta,\\
 \diver U=0.
\end{cases}
\end{equation}
Here $U=(U_1,U_2,U_3)$, $P$ and $\Theta$ are the velocity, pressure and temperature, respectively. The constants $\nu,\kappa>0$ denote the viscosity and thermal diffusivity, respectively. We write $\nabla_h=(\partial_1,\partial_2)$, $\Delta_h=\partial_1^2+\partial_2^2$ and $e_3=(0,0,1)$. Setting $\Theta=0$ gives the Navier--Stokes equations with horizontal viscosity.

The two-dimensional theory provides several global well-posedness results with partial dissipation. Hou--Li~\cite{MR2121245} and Chae~\cite{MR2227730} treated full viscosity without thermal diffusion. Chae also treated full thermal diffusion without viscosity. Danchin--Paicu~\cite{MR2782720} proved global existence with horizontal viscosity alone or with horizontal thermal diffusion alone. Further results on low-regularity data, critical dissipation and directional dissipation can be found in \cite{MR2290277,MR3419749,MR3048599,MR2718654,MR2763332,MR3090072,MR3466839,MR4028995}.

When $\nu=\kappa=0$, \eqref{eq:Bouss} reduces to the inviscid Boussinesq equations. In two dimensions, its vorticity formulation shares a stretching-type mechanism with the three-dimensional axisymmetric Euler equations (see \cite{MR1252833,MR1867882}). Elgindi--Jeong~\cite{MR4098032} constructed finite-energy solutions that develop singularities in finite time on domains with a corner. Chen--Hou~\cite{CHanalysis,MR4846737} proved finite-time blowup for smooth data with finite kinetic energy in the half-plane. On the whole space $\R^2$, Bianchini--Hientzsch--Iandoli~\cite{MR4793470} proved strong ill-posedness in vorticity form. We also refer to \cite{MR4752549,MR4840398,MR4266171} for related results.

We study the nonlinear stability of the hydrostatic balance
\[
 U_{\rm he}=0,\qquad \Theta_{\rm he}=x_3,\qquad
 P_{\rm he}=\frac{1}{2}x_3^2 .
\]
Substituting $u=U-U_{\rm he}$, $\theta=\Theta-\Theta_{\rm he}$ and $p=P-P_{\rm he}$ gives the perturbation equations
\begin{equation}\label{eq:system}
\begin{cases}
 \partial_t u+u\cdot\nabla u+\nabla p
       =\nu\Delta_h u+\theta e_3,\qquad x\in\R^3,\quad t>0,\\
 \partial_t\theta+u\cdot\nabla\theta+u_3=\kappa\partial_1^2\theta,\\
 \diver u=0,\\
 u(x,0)=u_0(x),\qquad \theta(x,0)=\theta_0(x).
\end{cases}
\end{equation}

The stability problem near the hydrostatic balance has been studied for several dissipation regimes. Without thermal diffusion, Doering--Wu--Zhao--Zheng~\cite{MR3815212} studied the long-time behavior in a bounded domain with stress-free boundary conditions. Tao--Wu--Zhao--Zheng~\cite{MR4097325} proved nonlinear stability on $\mathbb T^2$ and studied asymptotic stratification. With vertical viscosity and linear temperature damping, Lai--Wu--Zhong~\cite{MR4153242} proved stability and time decay, and Lai--Wu--Xu--Zhang--Zhong~\cite{MR4200937} obtained optimal time decay rates. Kang--Lee--Nguyen~\cite{MR4708591} treated several configurations of partial dissipation.
With horizontal viscosity and thermal diffusion, Dong--Wu--Xu--Zhu~\cite{MR4265795} proved stability and exponential decay of the nonzero horizontal modes on $\mathbb T\times\R$. Yu~\cite{YTY} obtained exponential decay of the nonzero horizontal modes with horizontal viscosity acting only on the tangential velocity. On the whole space $\R^2$, Wu--Yan--Zhu~\cite{WYZ} obtained stability and precise time decay rates via dispersive estimates.

In three dimensions, Wu--Zhang~\cite{MR4281480} proved stability for symmetric perturbations on $\R^2\times\mathbb T$ with horizontal viscosity and vertical thermal diffusion. With full viscosity and vertical thermal diffusion, they obtained exponential decay of the nonzero vertical modes. 
For the system on $\R^3$ with viscosity $\nu\Delta_hu$ and thermal diffusion $\kappa\Delta_h\theta$, Ji--Yan--Wu~\cite{MR4421827} proved global stability for small $H^m$ perturbations, $m\ge2$, and derived precise time decay rates. Cheng--Ji--Tian--Wu~\cite{MR4853423} then established $H^1$ stability and faster decay of the vertical velocity. Fujii--Li~\cite{FL} derived $L^1$--$L^p$ time decay estimates by anisotropic Littlewood--Paley theory. We also refer to \cite{MR3431131,MR3744818} for linear time decay in stratified Boussinesq systems.

The stability results on the whole space reviewed above involve horizontal viscosity $\nu\Delta_hu$ and thermal diffusion $\kappa\Delta_h\theta$. Since velocity and temperature are coupled, the dissipation in the two equations contributes jointly to stability. It is therefore natural to ask whether global stability persists on $\R^3$ when thermal diffusion acts only in $x_1$. Under the smallness assumptions stated below, we establish global $H^4$ stability and explicit time decay rates for equations \eqref{eq:system}. In particular, the vertical velocity decays faster as a consequence of incompressibility and the horizontal dissipation.

Before stating the main result, we list the notations to be used throughout the paper.

\noindent\textbf{Notations.} We write $x_h=(x_1,x_2)$, $u_h=(u_1,u_2)$ and $\xi_h=(\xi_1,\xi_2)$. For $k\ge1$, $\nabla_h^k$ denotes the horizontal derivatives of order $k$, and $\nabla_h^0$ is the identity. We use $\norm f p$ for $\norm{f}{L^p(\R^3)}$ and set
\[
 \widehat f(\xi)=\frac{1}{(2\pi)^{\frac32}}\int_{\R^3} f(x)e^{-ix\cdot\xi}\dd x,
 \qquad \langle z\rangle=(1+|z|^2)^{\frac12}.
\]
Lebesgue norms of Fourier transforms are taken in $\xi$. We write $\ip{f}{g}$ for the $L^2$ inner product. For $s\in\R$, the inhomogeneous Sobolev norm and inner product are
\[
 \norm f{H^s}^2=\int_{\R^3}\langle\xi\rangle^{2s}|\widehat f(\xi)|^2\dd\xi,
 \qquad
 \ip{f}{g}_{H^s}=\int_{\R^3}
        \langle\xi\rangle^{2s}\widehat f(\xi)\overline{\widehat g(\xi)}\dd\xi .
\]
For an integer $m\ge0$, $\norm f{H^m}$ is equivalent to $\bigl(\sum_{|\alpha|\le m}\norm{\partial^\alpha f}2^2\bigr)^{\frac12}$. For vectors and pairs we take the Euclidean combination of the component norms. We write $[A,B]=AB-BA$. The constants $C,c>0$ may vary from line to line and depend only on $\nu,\kappa$, the fixed cutoffs and the indicated derivative orders. Additional dependencies are indicated by subscripts.

We now state the main result.

\begin{theorem}\label{thm:main}
Let $\nu,\kappa>0$. There are $\eps_0,C>0$, depending only on $\nu,\kappa$, such that, if
$\diver u_0=0$ and
\begin{equation}\label{eq:data}
 \eps=\norm{(u_0,\theta_0)}{H^4}
           +\norm{(u_0,\theta_0)}{L^1}
           +\norm{\partial_3^3(u_0,\theta_0)}{L^1}\le\eps_0,
\end{equation}
then \eqref{eq:system} has a unique global solution $(u,\theta)$ in
$C([0,\infty);H^4(\R^3))$. It satisfies
\begin{equation}\label{eq:main-top}
\begin{aligned}
 \sup_{t\ge0}\norm{(u,\theta)(t)}{H^4}^2 
 +\int_0^\infty\bigl(\nu\norm{\nabla_hu}{H^4}^2+\kappa\norm{\partial_1\theta}{H^4}^2+\norm{\nabla_h\theta}{H^2}^2\bigr)\dd t
 \le C\eps^2 .
\end{aligned}
\end{equation}
For all $t\ge0$, the solution satisfies
\begin{align*}
 \norm{(u,\theta)(t)}{H^{\frac{8}{5}}} &\le C\eps(1+t)^{-\frac{1}{2}},&
 \norm{u(t)}{H^3} &\le C\eps(1+t)^{-\frac{1}{3}},\\
 \norm{\nabla_hu(t)}{H^{\frac{8}{5}}} &\le C\eps(1+t)^{-1},&
 \norm{\partial_1\theta(t)}2 &\le C\eps(1+t)^{-1},\\
 \norm{\nabla_hu(t)}{H^3} &\le C\eps(1+t)^{-\frac12}\log(e+t),&
 \norm{\nabla_h\theta(t)}2 &\le C\eps(1+t)^{-1}\log(e+t),\\
 \norm{u_3(t)}2 &\le C\eps(1+t)^{-\frac{3}{4}}.
\end{align*}
Moreover,
\begin{align}
 \norm{u(t)}{W^{1,\infty}} &\le C\eps(1+t)^{-1},&
 \norm{u(t)}{W^{2,\infty}} &\le C\eps(1+t)^{-\frac{11}{16}},\label{eq:main-point-u}\\
 \norm{\nabla_hu(t)}\infty &\le C\eps(1+t)^{-\frac{9}{8}},&
 \norm{u_3(t)}{W^{2,\infty}} &\le C\eps(1+t)^{-\frac{17}{16}},\label{eq:main-point-u-2}\\
 \norm{\theta(t)}\infty &\le C\eps(1+t)^{-1},&
 \norm{\theta(t)}{W^{1,\infty}} &\le C\eps(1+t)^{-\frac{11}{16}}.\label{eq:main-point-theta}
\end{align}
\end{theorem}

We present the sketch of the proof. We prove the uniform $H^4$ bound \eqref{eq:main-top} and the time decay estimates via bootstrap argument. The viscosity and thermal diffusion directly control $\nabla_hu$ and $\partial_1\theta$ in $L^2(0,T;H^4)$. Adding the cross term $-\gamma\ip{\nabla u_3}{\nabla\theta}_{H^2}$ to the energy, with $\gamma>0$ small, yields the additional dissipation $\norm{\nabla_h\theta}{H^2}^2$ through the coupling between $u_3$ and $\theta$.

The difficulty occurs in the fourth-order estimate for $u_2\partial_2\theta$. Applying $\partial_3^4$ and testing with $\partial_3^4\theta$ gives a term for which the direct estimate is
\[
 \left|\ip{\partial_3u_2\partial_2\partial_3^3\theta}{\partial_3^4\theta}\right|
 \le C\norm{\partial_3u_2}\infty\norm{\theta}{H^4}^2.
\]
The factor $\partial_2\partial_3^3\theta$ contains one more derivative than the recovered dissipation controls. Moreover, the available pointwise bound is $\norm{\partial_3u_2(t)}\infty\le CM\eps(1+t)^{-1}$, where $M$ is the bootstrap constant. Integrating this upper bound in time gives a logarithmic loss.

To isolate the part of the shear responsible for this loss, we first improve the time decay bounds using Duhamel's formula. The linearized equations give the damping factor
\[
 e^{-ct\xi_1^2}\exp\!\left(-\frac{ct|\xi_h|^2}{1+|\xi_h|^2|\xi|^2}\right).
\]
For small $|\xi_h||\xi|$, the second factor gives horizontal heat kernel decay, and the $L^1$ assumptions on the data give 
\[
 \langle\xi_3\rangle^3|\widehat{(u_0,\theta_0)}(\xi)|
 \le C\bigl(\norm{(u_0,\theta_0)}1+\norm{\partial_3^3(u_0,\theta_0)}1\bigr).
\]
We then write the transport terms in divergence form. For each horizontal transport product $f=(u_ju,u_j\theta)$, $j=1,2$, the Cauchy--Schwarz inequality in $\xi_3$ controls $\norm{\langle\xi_3\rangle\widehat f(\xi_h,\cdot)}{L^1_{\xi_3}}$ by $C\norm{f}{L^1_{x_h}H^r_{x_3}}$ when $r>\frac32$. For large $|\xi_h||\xi|$, the second factor gives damping at scale $|\xi|^{-2}$. The $H^r$ decay estimate there uses the nonlinear source in $H^{r+1}$, whose time decay is integrable for $r<2$. We take $r=\frac85$ so that both estimates apply. For the vertical transport term, $\partial_3$ requires one additional vertical derivative. Incompressibility gives $|\widehat u_3|\le |\xi_h||\xi|^{-1}|\widehat u|$, and the faster decay of $u_3$ makes $(u_3u,u_3\theta)$ integrable in time in $L^1_{x_h}H^{\frac{13}{5}}_{x_3}$.

We now return to $\partial_3u_2$. In its Duhamel formula, let $\psi$ consist of the initial term and the vertical transport integral over $0\le s\le t/2$, both restricted to the region of small $|\xi_h||\xi|$. The estimates above give
\[
 \norm{\partial_3u_2(t)-\psi(t)}\infty\le CM\eps(1+t)^{-\frac{33}{32}},
 \qquad
 \norm{\psi(t)}{L^2_{x_1}L^\infty_{x_2,x_3}}\le CM\eps(1+t)^{-\frac34}.
\]
The remainder has an integrable $L^\infty$ bound. For $\psi$, we retain the dependence on $x_1$, the direction of dissipation common to both equations. The one-dimensional heat kernel gives a factor $(t-s)^{-\frac14}$ from $L^2_{x_1}$ to $L^\infty_{x_1}$. Its convolution with $(1+s)^{-\frac34}$ is uniformly bounded in $t$. This allows us to construct a nonpositive weight $B(t,x_1)$ with small $L^\infty$ norm satisfying
\[
 -\partial_tB+\partial_1^2B
 \ge L\norm{\psi}{L^\infty_{x_2,x_3}}
       +\frac{-B}{16(1+t)}+K|\partial_1B|^2
\]
for suitable fixed $L,K\ge1$.
To see how this weight controls the shear term, set $\Delta_{23}=\partial_2^2+\partial_3^2$. In the equation for $\Delta_{23}^2\theta$, the shear multiplies $\partial_2\partial_3\Delta_{23}\theta$. Up to a lower-order term, this derivative is $-\partial_2\partial_3(1-\Delta_{23})^{-1}$ applied to $\Delta_{23}^2\theta$. We choose the Fourier multiplier $Q$ so that
\[
 \frac{|\xi_2\xi_3|}{1+\xi_2^2+\xi_3^2}
 \le Q(\xi)=\frac{(1+\xi_2^2)^{\frac12}}{(1+\xi_2^2+\xi_3^2)^{\frac12}}.
\]
Testing the $\Delta_{23}^2$ equations for $u$ and $\theta$ with the same operator $1+BQ$ preserves the cancellation of the coupling terms. Placing $Q^{\frac12}$ on each temperature factor bounds the contribution of $\psi$, up to integrable errors, by
\[
 C\int_{\R^3}\norm{\psi}{L^\infty_{x_2,x_3}}
                 |Q^{\frac12}\Delta_{23}^2\theta|^2\dd x .
\]
The inequality for $B$ supplies the same integral on the left of the energy estimate with coefficient $L$, so this term can be absorbed.

Finally, adding the weighted term arising from $BQ$ and the cross term $-\gamma\ip{\nabla u_3}{\nabla\theta}_{H^2}$ to the fourth-order energy gives the corrected energy $\mathcal E_4(t)$.
Since $\gamma$ and $\norm{B(t)}\infty$ are small, $\mathcal E_4(t)$ is equivalent to $\norm{(u,\theta)(t)}{H^4}^2$. After integration, the energy and dissipation in \eqref{eq:main-top} on $[0,T]$ are bounded by $C\eps^2+C(M\eps)^3$. The decay estimates hold with coefficient $C_0\eps+C_1M^2\eps^2$. Choosing $M$ large and then $\eps$ small improves both bootstrap bounds, and the local $H^4$ theory extends the solution to all time.

Section~\ref{sec:tools} gives the integral representation and establishes the product, commutator and kernel estimates. Section~\ref{sec:decay} derives the decay estimates. Section~\ref{sec:uniform-fourth} proves the weighted $H^4$ estimate and completes the proof of Theorem~\ref{thm:main}.

\section{Preliminaries and Kernel Estimates}\label{sec:tools}

We first derive the integral representation of the Boussinesq equations \eqref{eq:system}. Then we establish the kernel estimates for \eqref{eq:Duhamel} and the commutator estimates used in Sections~\ref{sec:decay} and \ref{sec:uniform-fourth}.

\subsection{Integral Representation of the Solution}\label{sec:linear}

Taking the Fourier transform of \eqref{eq:system} gives
\begin{equation}\label{eq:Fourier-nonlinear}
\begin{cases}
\partial_t\widehat u+\nu|\xi_h|^2\widehat u+i\xi\widehat p
 =\widehat\theta e_3-\widehat{u\cdot\nabla u},\\
\partial_t\widehat\theta+\kappa\xi_1^2\widehat\theta
 =-\widehat u_3-\widehat{u\cdot\nabla\theta},\qquad
 \xi\cdot\widehat u=0.
\end{cases}
\end{equation}
The divergence of the velocity equation yields
$\Delta p=\partial_3\theta-\diver(u\cdot\nabla u)$. Thus for $\xi\ne0$,
\[
\widehat p=-\frac{i\xi_3}{|\xi|^2}\widehat\theta
 +\frac{i\xi\cdot\widehat{u\cdot\nabla u}}{|\xi|^2},\qquad
\Pp(\xi)=I_3-\frac{\xi\otimes\xi}{|\xi|^2}.
\]
Here $\Pp$ denotes the three-dimensional Leray projection. All Fourier multiplier identities below are understood almost everywhere.
We denote the nonlinear terms by
\begin{equation*}
N_j=-(\Pp(u\cdot\nabla u))_j\quad(j=1,2,3),
\qquad N_4=-u\cdot\nabla\theta.
\end{equation*}
Substituting the pressure formula into \eqref{eq:Fourier-nonlinear} gives
\begin{equation}\label{eq:Fourier-matrix}
\partial_t
\begin{pmatrix}\widehat u_1\\\widehat u_2\\\widehat u_3\\\widehat\theta\end{pmatrix}
=A
\begin{pmatrix}\widehat u_1\\\widehat u_2\\\widehat u_3\\\widehat\theta\end{pmatrix}
+\begin{pmatrix}\widehat N_1\\\widehat N_2\\\widehat N_3\\\widehat N_4\end{pmatrix},
\qquad
A=\begin{pmatrix}
-\nu|\xi_h|^2&0&0&-\frac{\xi_1\xi_3}{|\xi|^2}\\
0&-\nu|\xi_h|^2&0&-\frac{\xi_2\xi_3}{|\xi|^2}\\
0&0&-\nu|\xi_h|^2&\frac{|\xi_h|^2}{|\xi|^2}\\
0&0&-1&-\kappa\xi_1^2
\end{pmatrix}.
\end{equation}
Let $S(t)(u_0,\theta_0)$ be the velocity and temperature at time $t$ for the linearized system
\[
\begin{cases}
\partial_tu+\nabla p =\nu\Delta_hu+\theta e_3,\\
\partial_t\theta+u_3=\kappa\partial_1^2\theta,\\
\diver u=0,\\
(u,\theta)|_{t=0}=(\Pp u_0,\theta_0).
\end{cases}
\]
For the data in \eqref{eq:system}, $\Pp u_0=u_0$. By \eqref{eq:Fourier-matrix},
\begin{align}\label{eq:1}
\widehat{S(t)(u_0,\theta_0)}(\xi)
 =e^{tA(\xi)}
 \begin{pmatrix}\Pp(\xi)\widehat u_0(\xi)\\
                 \widehat\theta_0(\xi)\end{pmatrix}.
\end{align}
The subscripts $1,2,3$ denote the three velocity components and $4$ denotes the temperature. The subscripts $h$, $u$, and $\theta$ denote the horizontal velocity, the full velocity, and the temperature, respectively. More precisely, we write
\begin{equation}\label{eq:14}
\begin{split}
&S(t)(u_0,\theta_0)=((S(t)(u_0,\theta_0))_1,(S(t)(u_0,\theta_0))_2,(S(t)(u_0,\theta_0))_3,(S(t)(u_0,\theta_0))_4),\\
&(S(t)(u_0,\theta_0))_h=((S(t)(u_0,\theta_0))_1,(S(t)(u_0,\theta_0))_2),\\
&(S(t)(u_0,\theta_0))_u=((S(t)(u_0,\theta_0))_h,(S(t)(u_0,\theta_0))_3),\qquad
(S(t)(u_0,\theta_0))_\theta=(S(t)(u_0,\theta_0))_4.
\end{split}
\end{equation}
We record that $\diver u=0$ implies
\begin{equation}\label{eq:incompressibility}
 |\xi|^2|\widehat u_3|^2
 =|\xi_h|^2|\widehat u_3|^2+|\xi_h\cdot\widehat u_h|^2
 \le|\xi_h|^2|\widehat u|^2 .
\end{equation}
Since $\diver u=0$, we have $u\cdot\nabla(u,\theta)=\sum_{j=1}^3\partial_j(u_ju,u_j\theta)$. Applying Duhamel's formula to \eqref{eq:Fourier-matrix}, we obtain
\begin{equation}\label{eq:Duhamel}
\begin{aligned}
(u,\theta)(t)&=S(t)(u_0,\theta_0)
 +\int_0^tS(t-s)\mathcal N(u,\theta)(s)\dd s\\
&=S(t)(u_0,\theta_0)
 -\sum_{j=1}^3\int_0^tS(t-s)\partial_j(u_ju,u_j\theta)(s)\dd s,
\end{aligned}
\end{equation}
where
\(
\mathcal N(u,\theta)=(-\Pp(u\cdot\nabla u),-u\cdot\nabla\theta)
\).
The second formula in \eqref{eq:Duhamel} allows us to estimate $(u_ju,u_j\theta)$ directly in $L^1$ and in mixed norms, since $\Pp$ is included in $S(t)$.

\subsection{Product estimates and commutators}\label{subsec:LP}

For every real $m\ge0$, we use the classical bilinear inequality
\begin{equation}
\label{eq:product-Hm}
\norm{fg}{H^m}\le C_m
 \bigl(\norm{f}{\infty}\norm{g}{H^m}
                   +\norm{f}{H^m}\norm{g}{\infty}\bigr),
\end{equation}
and the weighted product estimate
\begin{equation}\label{eq:product-Fourier}
\begin{split}
\norm{\langle\xi\rangle^m\widehat{fg}}{L^1_\xi}
\le C_m\bigl(&
 \norm{\langle\xi\rangle^m\widehat f}{L^1_\xi}\norm{\widehat g}{L^1_\xi}
 +\norm{\widehat f}{L^1_\xi}
             \norm{\langle\xi\rangle^m\widehat g}{L^1_\xi}\bigr).
\end{split}
\end{equation}
In the mixed norms below, we take the norm in $x_3$ first and then in $x_h$. For instance,
\[
 \norm f{L^1_{x_h}H^m_{x_3}}=\int_{\R^2}\norm{f(x_h,\cdot)}{H^m(\R)}\dd x_h .
\]
We use the following product and Fourier estimates in this norm.

\begin{lemma}\label{lem:mixed-product}
For $m\ge0$ and $\sigma>\frac{1}{2}$,
\begin{equation}\label{eq:mixed-product}
\begin{split}
 \norm{fg}{L^1_{x_h}H^m_{x_3}}&\le C_m\bigl(
 \norm f{L^2_{x_h}L^\infty_{x_3}}
                  \norm g{L^2_{x_h}H^m_{x_3}}
 +\norm g{L^2_{x_h}L^\infty_{x_3}}
                  \norm f{L^2_{x_h}H^m_{x_3}}\bigr)\\
 &\le C_{m,\sigma}\bigl(
 \norm{f}{H^\sigma}\norm{g}{H^m}
                  +\norm{f}{H^m}\norm{g}{H^\sigma}\bigr).	
\end{split}
\end{equation}
Also
\begin{equation}\label{eq:partial-Fourier-bound}
 \sup_{\xi_h}\norm{\langle\xi_3\rangle^m
                      \widehat f(\xi_h,\xi_3)}{L^2_{\xi_3}}
 \le C\norm{f}{L^1_{x_h}H^m_{x_3}}.
\end{equation}
\end{lemma}
\begin{proof}
The inequality \eqref{eq:mixed-product} follows from the classical bilinear estimate
\[
 \norm{fg}{H^m(\R)}
 \le C\bigl(\norm{f}{L^\infty(\R)}\norm{g}{H^m(\R)}
             +\norm{f}{H^m(\R)}\norm{g}{L^\infty(\R)}\bigr)
\]
followed by Cauchy--Schwarz in $x_h$ and the one-dimensional Sobolev embedding $H^{\sigma}(\R)\hookrightarrow L^\infty(\R)$ for $\sigma>\frac{1}{2}$.
Fourier transformation in $x_h$ and Minkowski's inequality prove
\[
 \norm{\langle\xi_3\rangle^m\widehat f(\xi_h,\cdot)}2
 \le C\int_{\R^2}\norm{f(x_h,\cdot)}{H^m(\R)}\dd x_h,
\]
which is \eqref{eq:partial-Fourier-bound}.
\end{proof}

For an integer $n\ge1$ and scalar functions $g,h$, we have
\begin{equation}\label{eq:derivative-product-general}
 \sum_{|\alpha|\le n}\sum_{0<\beta\le\alpha}
 \norm{(\partial^\beta h)\partial^{\alpha-\beta}g}2
 \le C_n\bigl(\norm{\nabla h}\infty\norm g{H^{n-1}}
             +\norm{\nabla h}{H^{n-1}}\norm g\infty\bigr).
\end{equation}
Taking $g=\partial_j f$ in \eqref{eq:derivative-product-general} gives the horizontal and vertical commutator estimates
\begin{align}
 \sum_{|\alpha|\le n}\norm{[\partial^\alpha,h\cdot\nabla_h]f}2
 &\le C_n\bigl(\norm{\nabla h}\infty\norm{\nabla_h f}{H^{n-1}}
                 +\norm h{H^n}\norm{\nabla_h f}\infty\bigr),
 \label{eq:horizontal-commutator-general}\\
 \sum_{|\alpha|\le n}\norm{[\partial^\alpha,h\partial_3]f}2
 &\le C_n\bigl(\norm{\nabla h}\infty\norm f{H^n}
                 +\norm{\nabla h}{H^{n-1}}\norm{\partial_3f}\infty\bigr).
 \label{eq:vertical-commutator-general}
\end{align}
Here $h$ is a two-component vector field in \eqref{eq:horizontal-commutator-general} and a scalar function in \eqref{eq:vertical-commutator-general}. 

We use the following mixed-norm interpolation inequalities for the horizontal transport of $\theta$.

\begin{lemma}\label{lem:mixed-interpolation}
For a smooth function $f$ with the norms on the right finite, we have
\begin{equation}\label{eq:mixed-interpolation}
\begin{aligned}
 \norm{\nabla f}{L^{16}_{x_h}L^4_{x_3}}
 &\le C\norm f\infty^{\frac{1}{2}}
         \norm{\nabla^2 f}{L^8_{x_h}L^2_{x_3}}^{\frac{1}{2}},\\
 \norm{\nabla f}{L^{\frac{16}{7}}_{x_h}L^4_{x_3}}
 &\le C\norm f{L^{\frac{8}{3}}_{x_h}L^\infty_{x_3}}^{\frac{1}{2}}
         \norm{\nabla^2 f}2^{\frac{1}{2}}.
\end{aligned}
\end{equation}
For an integer $n\ge0$ and a smooth vector field $g$, we also have
\begin{equation}\label{eq:horizontal-GN}
 \sum_{|\alpha|\le n}\norm{\partial^\alpha g}{L^8_{x_h}L^2_{x_3}}
 \le C_n\norm g{H^n}^{\frac{1}{4}}\norm{\nabla_h g}{H^n}^{\frac{3}{4}}.
\end{equation}
\end{lemma}

\begin{proof}
Let $\mathcal M$ be the Hardy--Littlewood maximal operator on $\R^3$. By \cite[Theorem~1]{MR1780687},
\[
 |\nabla f(x)|\le C\bigl(\mathcal M f(x)\bigr)^{\frac12}
                    \bigl(\mathcal M(\nabla^2 f)(x)\bigr)^{\frac12}.
\]
Let $\mathcal M_h$ and $\mathcal M_3$ be the maximal operators in $x_h$ and $x_3$. Comparing balls with cylinders gives $\mathcal M f\le C\mathcal M_h(\mathcal M_3 f)$ and
\[
 \sup_{x_3}\mathcal M f(x_h,x_3)
 \le C\mathcal M_h\bigl(\sup_{y_3}|f(\cdot,y_3)|\bigr)(x_h).
\]
By the vector-valued maximal inequality \cite{MR1232192} and the scalar maximal bounds,
\[
 \norm{\mathcal M f}{L^8_{x_h}L^2_{x_3}}\le C\norm f{L^8_{x_h}L^2_{x_3}},
 \qquad
 \norm{\mathcal M f}{L^{\frac83}_{x_h}L^\infty_{x_3}}
 \le C\norm f{L^{\frac83}_{x_h}L^\infty_{x_3}}.
\]
Together with $\norm{\mathcal M f}2\le C\norm f2$ and $\norm{\mathcal M f}\infty\le\norm f\infty$, mixed H\"older's inequality gives \eqref{eq:mixed-interpolation}.

To prove \eqref{eq:horizontal-GN}, apply the Gagliardo--Nirenberg inequality in $\R^2$ to $x_h\mapsto\norm{\partial^\alpha g(x_h,\cdot)}{L^2_{x_3}}$. Its horizontal gradient is bounded in absolute value by $\norm{\nabla_h\partial^\alpha g(x_h,\cdot)}{L^2_{x_3}}$. H\"older's inequality then gives
\begin{align*}
 \sum_{|\alpha|\le n}\norm{\partial^\alpha g}{L^8_{x_h}L^2_{x_3}}
 &\le C\sum_{|\alpha|\le n}\norm{\partial^\alpha g}2^{\frac14}
                             \norm{\nabla_h\partial^\alpha g}2^{\frac34}\\
 &\le C_n\biggl(\sum_{|\alpha|\le n}\norm{\partial^\alpha g}2^2\biggr)^{\frac18}
          \biggl(\sum_{|\alpha|\le n}\norm{\nabla_h\partial^\alpha g}2^2\biggr)^{\frac38}
 \le C_n\norm g{H^n}^{\frac14}\norm{\nabla_h g}{H^n}^{\frac34}.
\end{align*}
The proof is thus complete.
\end{proof}

\subsection{Linear damping and pointwise estimates}\label{subsec:dissipation}

We first derive a pointwise bound for $S(t)$. Set
\begin{equation*}
 \Gamma(\xi)=\frac{|\xi_h|^2}{1+|\xi_h|^2|\xi|^2}.
\end{equation*}

\begin{lemma}\label{lem:linear-energy}
For all $t\ge0$, it holds that
\begin{equation}\label{eq:global-semigroup}
 |\widehat{S(t)(u_0,\theta_0)}|
 \le Ce^{-ct\xi_1^2}e^{-ct\Gamma(\xi)}
                              |\widehat{(u_0,\theta_0)}|.
\end{equation}
The constants depend only on $\nu,\kappa$.
\end{lemma}
\begin{proof}
Fix a frequency with $|\xi_h|>0$, and write $(\widehat u,\widehat\theta)=\widehat{S(t)(u_0,\theta_0)}$.
Set
\[
\sigma=\frac{1}{2}\min\{\nu,\kappa\},\qquad
a_1=\nu|\xi_h|^2-\sigma\xi_1^2,\qquad
a_2=(\kappa-\sigma)\xi_1^2,
\]
and define 
\[
\widetilde u=e^{\sigma t\xi_1^2}\widehat u,\qquad
\vartheta=e^{\sigma t\xi_1^2}\widehat\theta.
\]
By \eqref{eq:1}, they satisfy
\begin{equation}\label{eq:2}
\partial_t\widetilde u=-a_1\widetilde u+\vartheta\Pp(\xi)e_3,
\qquad \partial_t\vartheta=-a_2\vartheta-\widetilde u_3,
\qquad \xi\cdot\widetilde u=0,
\end{equation}
with initial amplitudes $(\Pp\widehat u_0,\widehat\theta_0)$.
The choice of $\sigma$ gives
\begin{equation}\label{eq:residual-dissipation}
\frac{\nu}{2}|\xi_h|^2\le a_1\le\nu|\xi_h|^2,\qquad
a_2\ge0,\qquad
\nu|\xi_h|^2\le a_1+a_2\le(\nu+\kappa)|\xi_h|^2.
\end{equation}
Taking the inner products in \eqref{eq:2} with $\widetilde u$ and $\vartheta$ and adding, we obtain
\begin{equation}\label{eq:4}
\frac{\mathrm d}{\mathrm dt}(|\widetilde u|^2+|\vartheta|^2)
=-2a_1|\widetilde u|^2-2a_2|\vartheta|^2.
\end{equation}
To recover dissipation for $\vartheta$, set
\begin{equation}\label{eq:m-q}
\mathfrak q(\xi)=
\frac{a_1|\xi|^2}{(a_1+a_2)^2|\xi|^2+4|\xi_h|^2}\Pp(\xi)e_3,
\qquad
\mathfrak q_3=
\frac{a_1|\xi_h|^2}{(a_1+a_2)^2|\xi|^2+4|\xi_h|^2},
\end{equation}
and introduce the modified energy
\[
\mathcal E_\xi=|\widetilde u|^2+|\vartheta|^2
-\frac{1}{2}\operatorname{Re}\bigl((\mathfrak q\cdot\widetilde u)
                                                \overline\vartheta\bigr).
\]
By \eqref{eq:residual-dissipation},
\[
(a_1+a_2)^2|\xi|^2+4|\xi_h|^2
\ge4(a_1+a_2)|\xi_h||\xi|
\ge4a_1|\xi_h||\xi|.
\]
Together with
\begin{equation*}
|\Pp(\xi)e_3|=|\xi|^{-2}|(-\xi_1\xi_3,-\xi_2\xi_3,|\xi_h|^2)|=\frac{|\xi_h|}{|\xi|},
\end{equation*}
this gives
\begin{equation}\label{eq:3}
|\mathfrak q(\xi)|\le\frac{1}{4},\qquad \mathfrak q_3(\xi)\le\frac{a_1}{4}, \qquad
\frac{(a_1+a_2)^2|\mathfrak q|^2}{a_1}
=\frac{(a_1+a_2)^2|\xi|^2}{(a_1+a_2)^2|\xi|^2+4|\xi_h|^2}
\mathfrak q_3\le\mathfrak q_3.
\end{equation}
The cross term thus has absolute value at most $\frac{1}{8}|\widetilde u||\vartheta|\le\frac{1}{16}(|\widetilde u|^2+|\vartheta|^2)$, so
\begin{equation}\label{eq:linear-equivalence}
\frac{15}{16}(|\widetilde u|^2+|\vartheta|^2)
\le\mathcal E_\xi
\le\frac{17}{16}(|\widetilde u|^2+|\vartheta|^2).
\end{equation}
Since $\Pp\widetilde u=\widetilde u$, we have
\[
\mathfrak q\cdot\Pp e_3=\mathfrak q_3,\qquad
\mathfrak q\cdot\widetilde u
=\frac{a_1|\xi|^2\widetilde u_3}
       {(a_1+a_2)^2|\xi|^2+4|\xi_h|^2},\qquad
|\widetilde u_3|\le\frac{|\xi_h|}{|\xi|}|\widetilde u|.
\]
Consequently, \eqref{eq:2} implies
\begin{align*}
\frac{\mathrm d}{\mathrm dt}
\operatorname{Re}\bigl((\mathfrak q\cdot\widetilde u)
                                      \overline\vartheta\bigr)
={}&-(a_1+a_2)\operatorname{Re}\bigl((\mathfrak q\cdot\widetilde u)
                                      \overline\vartheta\bigr)
+\mathfrak q_3|\vartheta|^2
-\frac{a_1|\xi|^2|\widetilde u_3|^2}
       {(a_1+a_2)^2|\xi|^2+4|\xi_h|^2}.
\end{align*}
Combining this identity with \eqref{eq:4} yields
\begin{align*}
\frac{\mathrm d}{\mathrm dt}\mathcal E_\xi
={}&-2a_1|\widetilde u|^2-2a_2|\vartheta|^2
+\frac{a_1+a_2}{2}\operatorname{Re}\bigl((\mathfrak q\cdot\widetilde u)
                                      \overline\vartheta\bigr)
-\frac{1}{2}\mathfrak q_3|\vartheta|^2
+\frac{a_1|\xi|^2|\widetilde u_3|^2}
       {2((a_1+a_2)^2|\xi|^2+4|\xi_h|^2)}.
\end{align*}
By Young's inequality and \eqref{eq:3},
\[
\frac{a_1+a_2}{2}|\mathfrak q||\widetilde u||\vartheta|
\le\frac{a_1}{4}|\widetilde u|^2
 +\frac{(a_1+a_2)^2|\mathfrak q|^2}{4a_1}|\vartheta|^2
\le\frac{a_1}{4}|\widetilde u|^2
 +\frac{\mathfrak q_3}{4}|\vartheta|^2.
\]
The last term in the energy derivative satisfies
\[
\frac{a_1|\xi|^2|\widetilde u_3|^2}
     {2((a_1+a_2)^2|\xi|^2+4|\xi_h|^2)}
\le\frac{a_1|\xi_h|^2|\widetilde u|^2}
     {2((a_1+a_2)^2|\xi|^2+4|\xi_h|^2)}
\le\frac{a_1}{8}|\widetilde u|^2.
\]
Hence
\begin{equation}\label{eq:linear-dissipation}
\frac{\mathrm d}{\mathrm dt}\mathcal E_\xi
+\frac{13}{8}a_1|\widetilde u|^2+2a_2|\vartheta|^2
+\frac{1}{4}\mathfrak q_3|\vartheta|^2\le0.
\end{equation}
Finally, \eqref{eq:residual-dissipation} and \eqref{eq:m-q} give
\[
\frac{(\frac{\nu}{2})|\xi_h|^2}
     {4+(\nu+\kappa)^2|\xi_h|^2|\xi|^2}
\le\mathfrak q_3
\le\frac{\nu|\xi_h|^2}{4+\nu^2|\xi_h|^2|\xi|^2}.
\]
Thus
\[
 c_{\nu,\kappa}\Gamma(\xi)\le\mathfrak q_3(\xi)\le C_\nu\Gamma(\xi),
 \qquad a_1\ge\frac{\nu}{2}\Gamma(\xi).
\]
Using \eqref{eq:linear-equivalence} in \eqref{eq:linear-dissipation}, we obtain
\begin{equation*}
\frac{\mathrm d}{\mathrm dt}\mathcal E_\xi+c\Gamma(\xi)\mathcal E_\xi\le0,\qquad
|\widetilde u(t)|^2+|\vartheta(t)|^2
\le Ce^{-ct\Gamma(\xi)}
      (|\Pp\widehat u_0|^2+|\widehat\theta_0|^2).
\end{equation*}
Restoring $(\widehat u,\widehat\theta)=e^{-\sigma t\xi_1^2}(\widetilde u,\vartheta)$ and using $|\Pp\widehat u_0|\le|\widehat u_0|$ prove \eqref{eq:global-semigroup}, after adjusting $c,C$.
The null set $|\xi_h|=0$ is handled directly by the projected linear equations; the value assigned to $\mathfrak q$ there may be zero.
\end{proof}

We split $S(t)$ according to the size of $|\xi_h||\xi|$.
Fix $\rho=\min\{\frac12,\frac{1}{4(\nu+\kappa)}\}$.
Choose a fixed cutoff $\chi\in C^\infty([0,\infty))$ depending only on $\rho$, with $0\le\chi\le1$, $\chi=1$ on $[0,\rho/2]$, and $\chi=0$ on $[\rho,\infty)$.
Let
\begin{equation*}
S_0(t)=\chi(|\xi_h||\xi|)S(t),\qquad S_1(t)=(1-\chi(|\xi_h||\xi|))S(t),
\end{equation*}
where the factors act as Fourier multipliers. Thus $S=S_0+S_1$. The symbol of $S_0(t)$ is supported in $|\xi_h||\xi|\le\rho$, which allows large $|\xi_3|$.
We use the same component subscripts for $S_0(t)(u_0,\theta_0)$ and $S_1(t)(u_0,\theta_0)$ as in \eqref{eq:14}.

\begin{lemma}\label{lem:component-multipliers}
On the region $|\xi_h||\xi|\le\rho$, it holds that
\begin{equation}\label{eq:low-multipliers}
\begin{aligned}
 |\widehat{S_0(t)(u_0,\theta_0)}|
 &\le Ce^{-ct|\xi_h|^2}|\widehat{(u_0,\theta_0)}|,\\
 |\widehat{(S_0(t)(u_0,\theta_0))_3}|
 &\le C\frac{|\xi_h|}{|\xi|}e^{-ct|\xi_h|^2}|\widehat{(u_0,\theta_0)}|.
\end{aligned}
\end{equation}
On the region $|\xi_h||\xi|\ge\rho/2$, it holds that 
\begin{equation}\label{eq:complement-multipliers}
\begin{aligned}
 |\widehat{S_1(t)(u_0,\theta_0)}|
 &\le Ce^{-ct\xi_1^2}e^{-\frac{ct}{\langle\xi\rangle^2}}
                                      |\widehat{(u_0,\theta_0)}|,\\
 |\widehat{(S_1(t)(u_0,\theta_0))_3}|
 &\le C\bigg(\frac{|\xi_h|}{|\xi|}e^{-ct|\xi_h|^2}
      +|\xi|^{-2}e^{-ct\xi_1^2}e^{-\frac{ct}{|\xi|^2}}\bigg)
                                      |\widehat{(u_0,\theta_0)}|.
\end{aligned}
\end{equation}
On the region $|\xi_h||\xi|\ge\rho/2$, the velocity also satisfies
\begin{equation}\label{eq:velocity-remainder}
 \left|\widehat{(S_1(t)(u_0,\theta_0))_u}
       -(1-\chi)e^{-\nu t|\xi_h|^2}\Pp\widehat u_0\right|
 \le \frac{C}{|\xi_h||\xi|}
       e^{-ct\xi_1^2}e^{-\frac{ct}{|\xi|^2}}
                                    |\widehat{(u_0,\theta_0)}|.
\end{equation}
\end{lemma}
\begin{proof}
On the support of $\chi$ we have $\Gamma(\xi)\ge(1+\rho^2)^{-1}|\xi_h|^2$.
The first bound in \eqref{eq:low-multipliers} follows from
\eqref{eq:global-semigroup}. Writing $u_{0,h}=(u_{0,1},u_{0,2})$, we have
\begin{equation}\label{eq:projection-third-row}
 (\Pp\widehat u_0)_3
 =-\frac{\xi_3\xi_h\cdot\widehat u_{0,h}}{|\xi|^2}
   +\frac{|\xi_h|^2}{|\xi|^2}\widehat u_{0,3},
 \qquad |(\Pp\widehat u_0)_3|
 \le\frac{|\xi_h|}{|\xi|}|\widehat u_0|.
\end{equation}
Since the linear velocity is divergence-free, applying this row to the velocity at time $t$ gives the second bound in \eqref{eq:low-multipliers}.

Then we handle the region $|\xi_h||\xi|\ge\rho/2$.
In this region, we have
\begin{equation}\label{eq:5}
 |\xi|\ge\sqrt{\frac{\rho}{2}},\qquad
 |\xi_h|^2\ge\frac{\rho^2}{4|\xi|^2},\qquad
 |\xi|\le\langle\xi\rangle\le C_\rho|\xi|.
\end{equation}
Moreover,
\begin{equation}\label{eq:complement-symbol}
 \Gamma(\xi)
 =\frac{1}{|\xi|^2}
   \frac{|\xi_h|^2|\xi|^2}{1+|\xi_h|^2|\xi|^2}
 \ge\frac{\rho^2}{4+\rho^2}|\xi|^{-2}.
\end{equation}
The first bound in \eqref{eq:complement-multipliers} now follows from \eqref{eq:global-semigroup} and \eqref{eq:complement-symbol}.
Integrating the Fourier transform of the projected velocity equation gives
\begin{align*}
 \widehat{(S(t)(u_0,\theta_0))_u}
 ={}&e^{-\nu|\xi_h|^2t}\Pp\widehat u_0
 +\Pp e_3\int_0^t e^{-\nu|\xi_h|^2(t-s)}
                  \widehat{(S(s)(u_0,\theta_0))_\theta}\dd s,\\
 \widehat{(S(t)(u_0,\theta_0))_3}
 ={}&e^{-\nu|\xi_h|^2t}(\Pp\widehat u_0)_3
 +\frac{|\xi_h|^2}{|\xi|^2}\int_0^t e^{-\nu|\xi_h|^2(t-s)}
                  \widehat{(S(s)(u_0,\theta_0))_\theta}\dd s.
\end{align*}
Since $\xi_1^2\le|\xi_h|^2$ and $\Gamma\le|\xi_h|^2$, choose the exponential constant $c>0$ in \eqref{eq:global-semigroup} smaller, if necessary, so that $c(\xi_1^2+\Gamma)\le \frac{\nu|\xi_h|^2}{2}$. The time integral satisfies
\begin{align*}
 \int_0^t e^{-\nu|\xi_h|^2(t-s)}e^{-cs(\xi_1^2+\Gamma)}\dd s
 =e^{-ct(\xi_1^2+\Gamma)}
   \frac{1-e^{-t(\nu|\xi_h|^2-c(\xi_1^2+\Gamma))}}
        {\nu|\xi_h|^2-c(\xi_1^2+\Gamma)}
 \le\frac{2}{\nu|\xi_h|^2}
             e^{-ct\xi_1^2}e^{-ct\Gamma}.
\end{align*}
Multiplication by $|\xi_h|^2|\xi|^{-2}$ leaves $C|\xi|^{-2}$ for the third component. Together with \eqref{eq:projection-third-row} and \eqref{eq:complement-symbol}, this proves the second bound in \eqref{eq:complement-multipliers}.
For the full velocity vector, $|\Pp e_3|=|\xi_h||\xi|^{-1}$, so the same integral leaves
\[
 \frac{|\xi_h|}{|\xi|}\frac{2}{\nu|\xi_h|^2}
 =\frac{2}{\nu|\xi_h||\xi|}.
\]
This is \eqref{eq:velocity-remainder} after multiplication by $1-\chi$. All constants may depend on the two fixed positive coefficients $\nu,\kappa$.
\end{proof}

\subsection{\texorpdfstring{Kernel estimates on the frequency region $|\xi_h||\xi|\ge\rho/2$}{Kernel estimates for S1}}\label{sec:dispersion}
On the region $|\xi_h||\xi|\ge\rho/2$, \eqref{eq:complement-symbol} gives $\Gamma(\xi)\ge c|\xi|^{-2}$. We use this bound to estimate $S_1(t)$ in Sobolev and weighted norms.

\begin{lemma}\label{lem:complement}
For $s,\delta\ge0$, an integer $k\ge0$, and $t\ge0$, it holds that
\begin{align}
 \norm{\nabla_h^kS_1(t)(u_0,\theta_0)}{H^s}
 &\le C(1+t)^{-\frac{\delta}{2}}\norm{(u_0,\theta_0)}{H^{s+k+\delta}},
 \label{eq:complement-general}\\
 \norm{(S_1(t)(u_0,\theta_0))_3}{H^s}
 &\le C(1+t)^{-1-\frac{\delta}{2}}\norm{(u_0,\theta_0)}{H^{s+\delta}},
 \label{eq:complement-u3-general}\\
 \norm{\nabla_h(S_1(t)(u_0,\theta_0))_u}{H^s}
 &\le C(1+t)^{-1-\frac{\delta}{2}}\norm{(u_0,\theta_0)}{H^{s+1+\delta}}.
 \label{eq:complement-grad-general}
\end{align}
Moreover, one has, for $s\ge0$ and $t>0$,
\begin{equation}\label{eq:complement-grad-bounded}
 \norm{\nabla_h(S_1(t)(u_0,\theta_0))_u}{H^s}
 \le Ct^{-\frac{1}{2}}\norm{(u_0,\theta_0)}{H^s}.
\end{equation}
The constants depend on $s,\delta,k$, the coefficients, and the fixed cutoff.
\end{lemma}

\begin{proof}
For $t\ge1$,
\begin{equation}\label{eq:exponbound}
e^{-\frac{ct}{|\xi|^2}}
=t^{-\frac{\delta}{2}}|\xi|^\delta\Big(\frac{t}{|\xi|^2}\Big)^{\frac{\delta}{2}}e^{-\frac{ct}{|\xi|^2}}
\le C_{\delta}t^{-\frac{\delta}{2}}\langle\xi\rangle^\delta.
\end{equation}
For $0\le t\le1$ the same bound holds with $1+t$ in place of $t$, after enlarging the constant. By \eqref{eq:global-semigroup} and \eqref{eq:complement-symbol}, we further obtain
\[
\langle\xi\rangle^s|\widehat{S_1(t)(u_0,\theta_0)}|
\le C_\delta(1+t)^{-\frac{\delta}{2}}\langle\xi\rangle^{s+\delta}|\widehat{(u_0,\theta_0)}|.
\]
We multiply by $|\xi_h|^k\le\langle\xi\rangle^k$ and take the $L^2_\xi$ norm to obtain \eqref{eq:complement-general}.
For the vertical velocity, \eqref{eq:complement-multipliers} gives 
\begin{equation*}
 |\widehat{(S_1(t)(u_0,\theta_0))_3}|
 \le C\bigg[\frac{|\xi_h|}{|\xi|}e^{-ct|\xi_h|^2}
      +|\xi|^{-2}e^{-ct\xi_1^2}e^{-\frac{ct}{|\xi|^2}}\bigg] |\widehat{(u_0,\theta_0)}|.
\end{equation*}
On the region $|\xi_h||\xi|\ge\rho/2$, one has $|\xi_h||\xi|^{-1}\le2|\xi_h|^2\rho^{-1}$.
For $t\ge1$, this and \eqref{eq:exponbound} imply
\begin{align*}
\frac{|\xi_h|}{|\xi|}e^{-ct|\xi_h|^2}
\le\frac{2}{\rho}|\xi_h|^2e^{-\frac{ct|\xi_h|^2}{2}}e^{-\frac{ct|\xi_h|^2}{2}}
\le Ct^{-1}e^{-\frac{ct|\xi_h|^2}{2}}&\le Ct^{-1}e^{-\frac{c_\rho t}{|\xi|^2}}\le C_\delta(1+t)^{-1-\frac{\delta}{2}}\langle\xi\rangle^\delta,\\	
|\xi|^{-2}e^{-\frac{c_\rho t}{|\xi|^2}}&\le Ct^{-1}e^{-\frac{c_\rho t}{2|\xi|^2}}\le C_\delta(1+t)^{-1-\frac{\delta}{2}}\langle\xi\rangle^\delta.
\end{align*}
Thus using Plancherel's identity proves \eqref{eq:complement-u3-general} for $t\ge1$. For $0\le t\le1$, the uniform bound \eqref{eq:global-semigroup} and $\norm{(u_0,\theta_0)}{H^s}\le\norm{(u_0,\theta_0)}{H^{s+\delta}}$ give the stated estimate.
For one horizontal velocity derivative, multiplying \eqref{eq:velocity-remainder} by $|\xi_h|\langle\xi\rangle^{-1-\delta}$ gives
\begin{align*}
 \langle\xi\rangle^{-1-\delta}|\xi_h|
       \left|\widehat{(S_1(t)(u_0,\theta_0))_u}\right|
 \le \langle\xi\rangle^{-1-\delta}|\xi_h|e^{-\nu t|\xi_h|^2}|\Pp\widehat u_0|+
      C|\xi|^{-1}\langle\xi\rangle^{-1-\delta} e^{-ct\xi_1^2}e^{-\frac{ct}{|\xi|^2}}
                                    |\widehat{(u_0,\theta_0)}|.	
\end{align*}
By \eqref{eq:5}, the second multiplier satisfies
\[
 C|\xi|^{-1}\langle\xi\rangle^{-1-\delta}e^{-\frac{ct}{|\xi|^2}}
 \le C\langle\xi\rangle^{-2-\delta}e^{-\frac{ct}{|\xi|^2}}
 \le C(1+t)^{-1-\frac{\delta}{2}}.
\]
Similarly, the first term becomes
\begin{align*}
 \langle\xi\rangle^{-1-\delta}|\xi_h|e^{-\nu t|\xi_h|^2}
 \le C|\xi_h|^2e^{-\frac{\nu t|\xi_h|^2}{2}}
          \langle\xi\rangle^{-\delta}e^{-\frac{\nu t|\xi_h|^2}{2}}\le Ct^{-1-\frac{\delta}{2}},\qquad t\ge1.
\end{align*}
For $0\le t\le1$, the multiplier in the first term is bounded by one. Plancherel's identity gives \eqref{eq:complement-grad-general}.

For \eqref{eq:complement-grad-bounded}, we multiply \eqref{eq:velocity-remainder} by $|\xi_h|$ and use the bounds
\[
 |\xi_h|e^{-\nu t|\xi_h|^2}\le C_\nu t^{-\frac{1}{2}},\qquad
 |\xi|^{-1}e^{-\frac{ct}{|\xi|^2}} \le Ct^{-\frac{1}{2}}.
\]
Now multiply the pointwise velocity estimate by $\langle\xi\rangle^s$ and take the $L^2_\xi$ norm. This proves \eqref{eq:complement-grad-bounded}.
\end{proof}

We next estimate the weighted norms of the temperature, the velocity, and its third component.

\begin{lemma}\label{lem:complement-fourier}
Let $d,m\ge0$. For the temperature, if $m>d+\frac{3}{2}$, then
\begin{equation}\label{eq:complement-F-theta}
 \norm{\langle\xi\rangle^d
       \widehat{(S_1(t)(u_0,\theta_0))_\theta}}1
 \le C(1+t)^{-(m-d-\frac{1}{2})/2}
                         \norm{(u_0,\theta_0)}{H^m},
 \qquad t\ge0.
\end{equation}
For the velocity, if $m>d+\frac{1}{2}$, then
\begin{equation}\label{eq:complement-F-u1}
 \norm{\langle\xi\rangle^d
       \widehat{(S_1(t)(u_0,\theta_0))_u}}1
 \le Ct^{-(m-d+\frac{1}{2})/2}\norm{(u_0,\theta_0)}{H^m},
 \qquad t\ge1,
\end{equation}
and, for $0<t\le1$,
\begin{equation}\label{eq:complement-F-u2}
 \norm{\langle\xi\rangle^d
       \widehat{(S_1(t)(u_0,\theta_0))_u}}1
 \le C\norm{(u_0,\theta_0)}{H^m}
 \begin{cases}
 t^{-(d+\frac{3}{2}-m)/2},&d+\frac{1}{2}<m<d+\frac{3}{2},\\
 \sqrt{\log(e/t)},&m=d+\frac{3}{2},\\
 1,&m>d+\frac{3}{2}.
 \end{cases}
\end{equation}
For one horizontal velocity derivative, if $m>d+\frac{1}{2}$, then
\begin{equation}\label{eq:complement-F-hu}
\begin{aligned}
 \norm{|\xi_h|\langle\xi\rangle^d
       \widehat{(S_1(t)(u_0,\theta_0))_u}}1
 \le C\norm{(u_0,\theta_0)}{H^m}
 \begin{cases}
 t^{-(m-d+\frac{1}{2})/2},&t\ge1,\\
 t^{-(d+\frac{5}{2}-m)/2},&0<t\le1,\quad m<d+\frac{5}{2},\\
 \sqrt{\log(e/t)},&0<t\le1,\quad m=d+\frac{5}{2},\\
 1,&0<t\le1,\quad m>d+\frac{5}{2}.
 \end{cases}
\end{aligned}
\end{equation}
For the third component, if $m>d-\frac{1}{2}$, then
\begin{equation}\label{eq:complement-F-third}
\begin{aligned}
 \norm{\langle\xi\rangle^d
       \widehat{(S_1(t)(u_0,\theta_0))_3}}1
 \le C\norm{(u_0,\theta_0)}{H^m}
 \begin{cases}
 t^{-(m-d+\frac{3}{2})/2},&t\ge1,\\
 t^{-(d+\frac{3}{2}-m)/2},&0<t\le1,\quad m<d+\frac{3}{2},\\
 \sqrt{\log(e/t)},&0<t\le1,\quad m=d+\frac{3}{2},\\
 1,&0<t\le1,\quad m>d+\frac{3}{2}.
 \end{cases}
\end{aligned}
\end{equation}
The constants depend on $d,m,\nu,\kappa$ and the fixed cutoff. The time factors on the right-hand sides are integrable on $(0,1)$.
\end{lemma}

\begin{proof}
We first estimate the integrals involving $e^{-ct\xi_1^2}$. For $\alpha>\frac{3}{2}$, we have
\begin{equation}\label{eq:common-Gaussian-integral}
 \int_{\R^3}\langle\xi\rangle^{-2\alpha}
       e^{-ct\xi_1^2}e^{-\frac{ct}{\langle\xi\rangle^2}}\dd\xi
 \le C_\alpha(1+t)^{\frac{1}{2}-\alpha}.
\end{equation}
For $t\le1$ the integral of $\langle\xi\rangle^{-2\alpha}$ is finite. Suppose $t\ge1$. On $|\xi_1|\le(1+\xi_2^2+\xi_3^2)^{\frac{1}{2}}$, we have
\[
 1+\xi_2^2+\xi_3^2\le\langle\xi\rangle^2\le2(1+\xi_2^2+\xi_3^2).
\]
Integration in $\xi_1$, followed by polar coordinates in $(\xi_2,\xi_3)$, bounds this part by
\begin{align*}
 Ct^{-\frac{1}{2}}\int_{\R^2}(1+\xi_2^2+\xi_3^2)^{-\alpha}
                 e^{-\frac{ct}{1+\xi_2^2+\xi_3^2}}\dd\xi_2\dd\xi_3
 &=Ct^{-\frac{1}{2}}\int_1^\infty r^{1-2\alpha}e^{-\frac{ct}{r^2}}\dd r\\
 &=Ct^{\frac{1}{2}-\alpha}\int_{\frac{1}{\sqrt t}}^\infty
                        y^{1-2\alpha}e^{-\frac{c}{y^2}}\dd y
 \le C_\alpha t^{\frac{1}{2}-\alpha}.
\end{align*}
On $|\xi_1|>(1+\xi_2^2+\xi_3^2)^{\frac{1}{2}}$, one has $|\xi_1|>1$.
This gives the bound
\[
 Ce^{-\frac{ct}{2}}\int_{\R^3}\langle\xi\rangle^{-2\alpha}
                  e^{-\frac{ct\xi_1^2}{2}}\dd\xi
 \le C_\alpha e^{-\frac{ct}{2}}.
\]
This proves \eqref{eq:common-Gaussian-integral}.
Then for $|z|\ge c_\rho>0$ and $t\ge1$, we claim
\begin{equation}\label{eq:angular-integral}
 \int_{\frac{c_\rho}{|z|}\le|\xi_h|\le C|z|}
       |\xi_h|^{-2}e^{-ct\xi_1^2}\dd\xi_h
 \le C\Bigl(1+\log_+\Big(\frac{|z|}{\sqrt t}\Big)\Bigr),
 \qquad \log_+r=\max\{0,\log r\}.
\end{equation}
The estimate is immediate if the annulus is empty. Otherwise, write $\xi_h=r(\cos\varphi,\sin\varphi)$. Since $\sin\varphi\ge\frac{2}{\pi}\varphi$ on $[0,\frac{\pi}{2}]$,
\[
 \int_0^{2\pi}e^{-ctr^2\cos^2\varphi}\dd\varphi
 =4\int_0^{\frac{\pi}{2}}e^{-ctr^2\sin^2\varphi}\dd\varphi
 \le C\min\{1,(\sqrt t\,r)^{-1}\}.
\]
Hence we obtain that 
\[
\int_{\frac{c_\rho}{|z|}\le|\xi_h|\le C|z|}
       |\xi_h|^{-2}e^{-ct\xi_1^2}\dd\xi_h\le C\int_{\frac{c_\rho}{|z|}}^{C|z|}
        \min\{1,(\sqrt t\,r)^{-1}\}\frac{\dd r}{r}.
\]
If $c_\rho\ge t^{-\frac{1}{2}}|z|$, then
\[
\int_{\frac{c_\rho}{|z|}\le|\xi_h|\le C|z|}
       |\xi_h|^{-2}e^{-ct\xi_1^2}\dd\xi_h\le \frac{C}{\sqrt t}\int_{\frac{c_\rho}{|z|}}^\infty r^{-2}\dd r
 =\frac{C|z|}{c_\rho\sqrt t}\le C.
\]
If $c_\rho\le t^{-\frac{1}{2}}|z|$, then
\[
\int_{\frac{c_\rho}{|z|}\le|\xi_h|\le C|z|}
       |\xi_h|^{-2}e^{-ct\xi_1^2}\dd\xi_h\le C\int_{\frac{c_\rho}{|z|}}^{t^{-\frac{1}{2}}}\frac{\dd r}{r}+\frac{C}{\sqrt t}\int_{t^{-\frac{1}{2}}}^\infty r^{-2}\dd r\le C\log\frac{|z|}{c_\rho\sqrt t}+C.
\]
This proves \eqref{eq:angular-integral}.

Now we present the proof of Lemma. For $m>d+\frac{3}{2}$, \eqref{eq:complement-multipliers} and Cauchy--Schwarz inequality give
\[
 \norm{\langle\xi\rangle^d
             \widehat{(S_1(t)(u_0,\theta_0))_\theta}}1
 \le C\norm{(u_0,\theta_0)}{H^m}
 \bigg[\int_{\R^3}\langle\xi\rangle^{2(d-m)}
       e^{-ct\xi_1^2}e^{-\frac{ct}{\langle\xi\rangle^2}}\dd\xi\bigg]^{\frac{1}{2}}.
\]
Applying \eqref{eq:common-Gaussian-integral} with $\alpha=m-d$ gives \eqref{eq:complement-F-theta}.
To bound \eqref{eq:complement-F-u1} and \eqref{eq:complement-F-u2}, by \eqref{eq:velocity-remainder}, we get
\begin{align*}
 \norm{\langle\xi\rangle^d
       \widehat{(S_1(t)(u_0,\theta_0))_u}}1
 &\le C\int_{|\xi_h||\xi|\ge\frac{\rho}{2}}
 \langle\xi\rangle^d
 \bigg[e^{-ct|\xi_h|^2}
       +\frac{e^{-ct\xi_1^2}e^{-\frac{ct}{|\xi|^2}}}{|\xi_h||\xi|}\bigg]
                 |\widehat{(u_0,\theta_0)}|\dd\xi\\
 &\le C\norm{(u_0,\theta_0)}{H^m}
                    (I_1^{\frac{1}{2}}+I_2^{\frac{1}{2}}),
\end{align*}
where
\[
 \begin{aligned}
 I_1=\int_{|\xi_h||\xi|\ge\frac{\rho}{2}}
       \langle\xi\rangle^{2(d-m)}e^{-ct|\xi_h|^2}\dd\xi,\qquad
 I_2=\int_{|\xi_h||\xi|\ge\frac{\rho}{2}}
       \frac{\langle\xi\rangle^{2(d-m)}}{|\xi_h|^2|\xi|^2}
           e^{-ct\xi_1^2}e^{-\frac{ct}{|\xi|^2}}\dd\xi .
 \end{aligned}
\]
We first estimate $I_1$. Recalling \eqref{eq:5}, we have 
\[
 |\xi_3|^2=|\xi|^2-|\xi_h|^2
 \ge\frac{\rho^2}{4|\xi_h|^2}-|\xi_h|^2.
\]
Hence we can choose $b_\rho\in(0,1)$ so small that $|\xi_h|\le b_\rho$ on the region $|\xi_h||\xi|\ge\rho/2$ implies $|\xi_3|\ge c_\rho|\xi_h|^{-1}\ge1$. 
On this region $|\xi_3|\le\langle\xi\rangle\le\sqrt{3}|\xi_3|$.
Thus for $t\ge1$,
\[
 \begin{aligned}
 \int_{\substack{|\xi_h||\xi|\ge\frac{\rho}{2}\\|\xi_h|\le b_\rho}}
       \langle\xi\rangle^{2(d-m)}e^{-ct|\xi_h|^2}\dd\xi
 &\le C\int_0^{b_\rho}\bigg[\int_{|\xi_3|\ge \frac{c_\rho}{r}}|\xi_3|^{2(d-m)}\dd \xi_3\bigg]re^{-ctr^2}\dd r\\
 &\le C\int_0^{b_\rho}r^{2(m-d)}e^{-ctr^2}\dd r \le Ct^{-(m-d+\frac{1}{2})}.
 \end{aligned}
\]
For $|\xi_h|\ge b_\rho$, we use
\[
 \int_\R(1+r^2+\xi_3^2)^{d-m}\dd \xi_3
 =(1+r^2)^{d-m+\frac{1}{2}}
       \int_\R(1+y^2)^{d-m}\dd y
 =C_{d,m}(1+r^2)^{d-m+\frac{1}{2}}
\]
to obtain, for $t\ge1$,
\[
 \begin{aligned}
 \int_{|\xi_h|\ge b_\rho}
       \langle\xi\rangle^{2(d-m)}e^{-ct|\xi_h|^2}\dd\xi
 \le Ce^{-\frac{ctb_\rho^2}{2}}
       \int_{b_\rho}^\infty
          r(1+r^2)^{d-m+\frac{1}{2}}e^{-\frac{cr^2}{2}}\dd r
 \le Ce^{-c_\rho t}.
 \end{aligned}
\]
Consequently $I_1\le Ct^{-(m-d+\frac{1}{2})}$ for $t\ge1$.
For $0<t\le1$, similar to the procedure as above, we have
\[
 I_1\le C\int_0^\infty
       r(1+r^2)^{d-m+\frac{1}{2}}e^{-ctr^2}\dd r
 \le C+C\int_1^\infty r^{2d-2m+2}e^{-ctr^2}\dd r .
\]
Then the direct computation gives
\begin{equation}\label{eq:6}
\begin{aligned}
 &\int_1^\infty r^{2d-2m+2}e^{-ctr^2}\dd r
 =t^{-(d+\frac{3}{2}-m)}\int_{\sqrt t}^\infty y^{2d-2m+2}e^{-cy^2}\dd y
 \le Ct^{-(d+\frac{3}{2}-m)},\quad m<d+\frac{3}{2};\\
 &\int_1^\infty r^{-1}e^{-ctr^2}\dd r
 \le\int_1^{t^{-\frac{1}{2}}}\frac{\dd r}{r}
        +\int_1^\infty y^{-1}e^{-cy^2}\dd y
 \le C\log(e/t),\quad m=d+\frac{3}{2};\\
 &\int_1^\infty r^{2d-2m+2}e^{-ctr^2}\dd r
 \le\int_1^\infty r^{2d-2m+2}\dd r
 =\frac{1}{2m-2d-3},\quad m>d+\frac{3}{2}.
 \end{aligned}
\end{equation}
We next estimate $I_2$. By \eqref{eq:5}, $|\xi|\le\langle\xi\rangle\le C_\rho|\xi|$.
For $t\ge1$ and $m>d+\frac{1}{2}$, split at $|\xi_h|=|\xi|/2$. On the region $|\xi_h|\ge|\xi|/2$, we have
\[
 \begin{aligned}
 \int_{\substack{|\xi_h||\xi|\ge\frac{\rho}{2}\\|\xi_h|\ge\frac{|\xi|}{2}}}
 \frac{\langle\xi\rangle^{2(d-m)}}{|\xi_h|^2|\xi|^2}
              e^{-ct\xi_1^2}e^{-\frac{ct}{|\xi|^2}}\dd\xi
 &\le C\int_{c_\rho}^\infty
                    r^{2(d-m-2)}e^{-\frac{ct}{r^2}}r^2\dd r\le Ct^{d-m-\frac{1}{2}}.
 \end{aligned}
\]
On $|\xi_h|<|\xi|/2$, we have $|\xi_3|\le|\xi|\le\frac{2}{\sqrt{3}}|\xi_3|$. By \eqref{eq:5}, $|\xi_3|\ge c_\rho$ and $c_\rho|\xi_3|^{-1}\le|\xi_h|\le C|\xi_3|$.
Hence by virtue of \eqref{eq:angular-integral}, we get
\[
 \begin{aligned}
 \int_{\substack{|\xi_h||\xi|\ge\frac{\rho}{2}\\|\xi_h|<\frac{|\xi|}{2}}}
 \frac{\langle\xi\rangle^{2(d-m)}}{|\xi_h|^2|\xi|^2}
              e^{-ct\xi_1^2}e^{-\frac{ct}{|\xi|^2}}\dd\xi
 &\le C\int_{|\xi_3|\ge c_\rho}|\xi_3|^{2(d-m-1)}
             e^{-\frac{ct}{\xi_3^2}}\Bigl(1+\log_+\Big(\frac{|\xi_3|}{\sqrt t}\Big)\Bigr)\dd\xi_3\\
 &\le Ct^{d-m-\frac{1}{2}}\int_0^\infty
       y^{2(d-m-1)}e^{-\frac{c}{y^2}}(1+\log_+y)\dd y
 \le Ct^{d-m-\frac{1}{2}}.
 \end{aligned}
\]
The last substitution is $|\xi_3|=\sqrt t\,y$.
For $0<t\le1$, dropping the exponentials instead gives
\[
 I_2\le C\int_{c_\rho}^\infty r^{2(d-m-1)}\dd r
       +C\int_{c_\rho}^\infty
                     \xi_3^{2(d-m-1)}\log(e+\xi_3)\dd\xi_3
 \le C.
\]
Both integrals converge when $m>d-\frac{1}{2}$.
Thus $I_2\le C(1+t)^{-(m-d+\frac{1}{2})}$.
Taking square roots of the bounds for $I_1,I_2$ proves \eqref{eq:complement-F-u1}--\eqref{eq:complement-F-u2}.

To bound \eqref{eq:complement-F-hu}, multiplying \eqref{eq:velocity-remainder} by $|\xi_h|\langle\xi\rangle^d$ yields
\begin{align*}
 &\norm{|\xi_h|\langle\xi\rangle^d
       \widehat{(S_1(t)(u_0,\theta_0))_u}}1\\
 \le{}&C\int_{|\xi_h||\xi|\ge\frac{\rho}{2}}
 \bigg[|\xi_h|\langle\xi\rangle^{d-m}e^{-ct|\xi_h|^2}
       +\frac{\langle\xi\rangle^{d-m}}{|\xi|}
                   e^{-ct\xi_1^2}e^{-\frac{ct}{|\xi|^2}}\bigg]
 \langle\xi\rangle^m|\widehat{(u_0,\theta_0)}|\dd\xi\\
 \le{} &C\norm{(u_0,\theta_0)}{H^m}
                         (J_1^{\frac{1}{2}}+J_2^{\frac{1}{2}}),
\end{align*}
where
\[
 \begin{aligned}
 J_1=\int_{|\xi_h||\xi|\ge\frac{\rho}{2}}
       |\xi_h|^2\langle\xi\rangle^{2(d-m)}
                                      e^{-ct|\xi_h|^2}\dd\xi,\qquad
 J_2=\int_{|\xi_h||\xi|\ge\frac{\rho}{2}}
       \frac{\langle\xi\rangle^{2(d-m)}}{|\xi|^2}
                       e^{-ct\xi_1^2}e^{-\frac{ct}{|\xi|^2}}\dd\xi.
 \end{aligned}
\]
For $J_2$, combining $|\xi|\le\langle\xi\rangle\le C_\rho|\xi|$ from \eqref{eq:5} with \eqref{eq:common-Gaussian-integral} at $\alpha=m+1-d>\frac{3}{2}$ gives
\[
 J_2\le C\int_{\R^3}
 \langle\xi\rangle^{-2(m+1-d)}
                       e^{-ct\xi_1^2}e^{-\frac{ct}{\langle\xi\rangle^2}}\dd\xi
 \le C(1+t)^{-(m-d+\frac{1}{2})}.
\]
Estimating $J_1$ as for $I_1$, we obtain, for $t\ge1$,
\[
 \begin{aligned}
 J_1\le C\int_0^{b_\rho}r^{2(m-d)+2}e^{-ctr^2}\dd r
                  +Ce^{-c_\rho t}\le Ct^{-(m-d+\frac{3}{2})}.
 \end{aligned}
\]
For $0<t\le1$, we have
\[
 \begin{aligned}
 J_1
 &\le C\int_0^\infty
             r^3(1+r^2)^{d-m+\frac{1}{2}}e^{-ctr^2}\dd r
 \le C+C\int_1^\infty r^{2d-2m+4}e^{-ctr^2}\dd r.
 \end{aligned}
\]
Hence similar to \eqref{eq:6}, we also have
\[
 \begin{aligned}
 &\int_1^\infty r^{2d-2m+4}e^{-ctr^2}\dd r\le Ct^{-(d+\frac{5}{2}-m)},\quad m<d+\frac{5}{2};\\
 &\int_1^\infty r^{-1}e^{-ctr^2}\dd r \le C\log(e/t),\quad m=d+\frac{5}{2};\\
 &\int_1^\infty r^{2d-2m+4}e^{-ctr^2}\dd r
 \le\frac{1}{2m-2d-5},\quad m>d+\frac{5}{2}.
 \end{aligned}
\]
Taking square roots and adding $J_2^{\frac{1}{2}}$ proves \eqref{eq:complement-F-hu}.

To bound \eqref{eq:complement-F-third}, by \eqref{eq:complement-multipliers}, we have
\begin{align*}
 &\norm{\langle\xi\rangle^d
       \widehat{(S_1(t)(u_0,\theta_0))_3}}1\\
 \le{} &C\int_{|\xi_h||\xi|\ge\frac{\rho}{2}}
 \bigg[\frac{|\xi_h|}{|\xi|}\langle\xi\rangle^{d-m}
                         e^{-ct|\xi_h|^2}
       +\frac{\langle\xi\rangle^{d-m}}{|\xi|^2}
                         e^{-ct\xi_1^2}e^{-\frac{ct}{|\xi|^2}}\bigg]
 \langle\xi\rangle^m|\widehat{(u_0,\theta_0)}|\dd\xi\\
 \le{} &C\norm{(u_0,\theta_0)}{H^m}
                            (K_1^{\frac{1}{2}}+K_2^{\frac{1}{2}}),
\end{align*}
where
\[
 \begin{aligned}
 K_1=\int_{|\xi_h||\xi|\ge\frac{\rho}{2}}
      \frac{|\xi_h|^2}{|\xi|^2}\langle\xi\rangle^{2(d-m)}
                                      e^{-ct|\xi_h|^2}\dd\xi,\qquad
 K_2=\int_{|\xi_h||\xi|\ge\frac{\rho}{2}}
      \frac{\langle\xi\rangle^{2(d-m)}}{|\xi|^4}
                       e^{-ct\xi_1^2}e^{-\frac{ct}{|\xi|^2}}\dd\xi.
 \end{aligned}
\]
Using $|\xi|\le\langle\xi\rangle\le C_\rho|\xi|$ from \eqref{eq:5} and \eqref{eq:common-Gaussian-integral} with $\alpha=m+2-d>\frac{3}{2}$, we obtain
\[
 K_2\le C\int_{\R^3}\langle\xi\rangle^{-2(m+2-d)}
             e^{-ct\xi_1^2}e^{-\frac{ct}{\langle\xi\rangle^2}}\dd\xi
 \le C(1+t)^{-(m-d+\frac{3}{2})}.
\]
Estimating $K_1$ as for $I_1$, we obtain, for $t\ge1$,
\[
 \begin{aligned}
 K_1
 \le C\int_0^{b_\rho}r^{2(m-d)+4}e^{-ctr^2}\dd r
                         +Ce^{-c_\rho t} \le Ct^{-(m-d+\frac{5}{2})} .
 \end{aligned}
\]
For $0<t\le1$, we use $|\xi|^{-2}\le C_\rho\langle\xi\rangle^{-2}$ on the support of $S_1$. With $r=|\xi_h|$ and $m>d-\frac12$, we have
\[
 \int_{\R}(1+r^2+\xi_3^2)^{d-m-1}\dd\xi_3
 =(1+r^2)^{d-m-\frac12}\int_{\R}(1+y^2)^{d-m-1}\dd y
 \le C_{d,m}(1+r^2)^{d-m-\frac12}.
\]
It follows that
\[
 K_1\le C\int_0^\infty
       r^3(1+r^2)^{d-m-\frac{1}{2}}e^{-ctr^2}\dd r
 \le C+C\int_1^\infty r^{2d-2m+2}e^{-ctr^2}\dd r .
\]
Applying \eqref{eq:6} to $K_1$ and combining the bounds for $K_1,K_2$ gives \eqref{eq:complement-F-third}.
\end{proof}

By \eqref{eq:complement-grad-bounded}, a horizontal derivative gives a time factor $t^{-\frac{1}{2}}$ without increasing the required Sobolev order. For vertical derivatives we use the following estimate.

\begin{lemma}\label{lem:complement-product}
For $f\in H^4(\R^3)\cap L^1_{x_h}H^4_{x_3}$ and $t\ge1$, we have
\begin{equation}\label{eq:complement-u3order-vertical}
 \norm{(S_1(t)\partial_3f)_u}{H^3}
 \le Ct^{-\frac12}
       \bigl(\norm{f}{H^4}
             +\norm{f}{L^1_{x_h}H^4_{x_3}}\bigr).
\end{equation}
\end{lemma}

\begin{proof}
By Plancherel's identity and \eqref{eq:velocity-remainder},
\begin{align*}
 \norm{(S_1(t)\partial_3f)_u}{H^3}
 &\le C\bigg[\int_{|\xi_h||\xi|\ge\frac{\rho}{2}}\langle\xi\rangle^6|\xi_3|^2
     e^{-ct|\xi_h|^2}|\widehat{f}(\xi)|^2\dd\xi\bigg]^{\frac12}\\
 &\quad+C\bigg[\int_{\substack{|\xi_h|\ge1\\|\xi_h||\xi|\ge\frac{\rho}{2}}}
     \frac{\langle\xi\rangle^6|\xi_3|^2}{|\xi_h|^2|\xi|^2}
     e^{-ct\xi_1^2}e^{-\frac{ct}{|\xi|^2}}
     |\widehat{f}(\xi)|^2\dd\xi\bigg]^{\frac12}\\
 &\quad+C\bigg[\int_{\substack{|\xi_h|\le1\\|\xi_h||\xi|\ge\frac{\rho}{2}}}
     \frac{\langle\xi\rangle^6|\xi_3|^2}{|\xi_h|^2|\xi|^2}
     e^{-ct\xi_1^2}e^{-\frac{ct}{|\xi|^2}}
     |\widehat{f}(\xi)|^2\dd\xi\bigg]^{\frac12}\\
 &\eqqcolon P_1+P_2+P_3.
\end{align*}
By $\langle\xi\rangle^3|\xi_3|\le\langle\xi_h\rangle^3\langle\xi_3\rangle^4$ and \eqref{eq:partial-Fourier-bound},
\begin{align*}
 P_1^2
 &\le C\norm{f}{L^1_{x_h}H^4_{x_3}}^2
           \int_{\R^2}\langle\xi_h\rangle^6e^{-ct|\xi_h|^2}\dd\xi_h
 \le Ct^{-1}\norm{f}{L^1_{x_h}H^4_{x_3}}^2.
\end{align*}
On $|\xi_h|\ge1$, the estimate $|\xi|^{-1}e^{-ct/|\xi|^2}\le Ct^{-\frac12}$ gives
\[
 P_2\le Ct^{-\frac12}\norm{f}{H^4}.
\]
For $P_3$, let $\mathcal F_v$ denote the Fourier transform in $x_3$. Fourier transformation in $x_h$ and Minkowski's inequality give
\[
 \bigg(\int_\R\langle\xi_3\rangle^8
     \sup_{\xi_h}|\widehat{f}(\xi)|^2\dd\xi_3\bigg)^{\frac12}
 \le C\int_{\R^2}\norm{\langle\xi_3\rangle^4\mathcal F_vf(x_h,\xi_3)}{L^2_{\xi_3}}\dd x_h
 = C\norm{f}{L^1_{x_h}H^4_{x_3}}.
\]
On the region of $P_3$, \eqref{eq:5} and $|\xi_h|\le1$ give
\[
 |\xi|\le\langle\xi\rangle\le C_\rho|\xi|,
 \qquad
 c_\rho\langle\xi_3\rangle\le|\xi|\le\langle\xi_3\rangle .
\]
Hence $|\xi_h|\ge c_\rho\langle\xi_3\rangle^{-1}$. By \eqref{eq:angular-integral},
\begin{align*}
 P_3^2
 \le C\norm{f}{L^1_{x_h}H^4_{x_3}}^2
       \sup_{\xi_3\in\R}\bigg[
        \langle\xi_3\rangle^{-2}e^{-\frac{ct}{\langle\xi_3\rangle^2}}
        \Bigl(1+\log_+\Bigl(\frac{\langle\xi_3\rangle}{\sqrt t}\Bigr)\Bigr)\bigg]
 \le Ct^{-1}\norm{f}{L^1_{x_h}H^4_{x_3}}^2.
\end{align*}
The last inequality follows from the boundedness of $y^{-2}e^{-c/y^2}(1+\log_+y)$ for $y>0$. Combining the bounds for $P_1,P_2,P_3$ proves \eqref{eq:complement-u3order-vertical}.
\end{proof}

\subsection{\texorpdfstring{Kernel estimates on the frequency region $|\xi_h||\xi|\le\rho$}{Kernel estimates for S0}}\label{subsec:component-dispersion}

On the region $|\xi_h||\xi|\le\rho$, we use the factor $e^{-ct|\xi_h|^2}$ in \eqref{eq:low-multipliers} to estimate the terms in \eqref{eq:Duhamel} involving $S_0$.
In the following estimates, $S_0(t)\nabla_h f$ consists of $S_0(t)\partial_j f$ for $j=1,2$.

\begin{lemma}\label{lem:low-product}
Let $t\ge0$. For $s\ge0$ and $k=0,1$, we have
\begin{equation}\label{eq:low-L2-source}
\begin{aligned}
 \norm{\nabla_h^kS_0(t)\nabla_h f}{H^s}
 &\le C(1+t)^{-1-\frac{k}{2}}\norm f{L^1_{x_h}H^s_{x_3}},\\
 \norm{\nabla_h^kS_0(t)\partial_3 f}{H^s}
 &\le C(1+t)^{-\frac{k+1}{2}}\norm f{L^1_{x_h}H^{s+1}_{x_3}}.
\end{aligned}
\end{equation}
For an integer $k\ge0$, $d\ge0$, and $m>d+\frac{1}{2}$, we have
\begin{equation}\label{eq:low-pointwise-source}
\begin{aligned}
 \norm{|\xi_h|^k\langle\xi\rangle^d
                  \widehat{S_0(t)\nabla_h f}}1
 &\le C(1+t)^{-\frac{3}{2}-\frac{k}{2}}\norm f{L^1_{x_h}H^m_{x_3}},\\
 \norm{|\xi_h|^k\langle\xi\rangle^d
                  \widehat{S_0(t)\partial_3 f}}1
 &\le C(1+t)^{-1-\frac{k}{2}}\norm f{L^1_{x_h}H^{m+1}_{x_3}}.
\end{aligned}
\end{equation}
For the same $k$ and $d$, we also have
\begin{equation}\label{eq:low-Fourier-source}
 \norm{|\xi_h|^k\langle\xi\rangle^d
                  \widehat{S_0(t)\nabla_h f}}1
 \le C(1+t)^{-\frac{k+1}{2}}
                     \norm{\langle\xi\rangle^d\widehat f}1.
\end{equation}
\end{lemma}
\begin{proof}
On the region $|\xi_h||\xi|\le\rho$, we have $|\xi_h|\le\sqrt\rho<1$ and $\langle\xi\rangle\le C_\rho\langle\xi_3\rangle$.
The bounds in \eqref{eq:low-L2-source} follow from \eqref{eq:low-multipliers} and the horizontal heat kernel estimates.
Let $m>d+\frac{1}{2}$. By \eqref{eq:partial-Fourier-bound},
\begin{align*}
 \int_\R\langle \xi_3\rangle^d|\widehat f(\xi_h,\xi_3)|\dd \xi_3
 \le\bigg[\int_\R\langle \xi_3\rangle^{-2(m-d)}\dd\xi_3\bigg]^{\frac{1}{2}}
       \bigg[\int_\R\langle \xi_3\rangle^{2m}
                          |\widehat f(\xi_h,\xi_3)|^2\dd\xi_3\bigg]^{\frac{1}{2}}
 \le C\norm f{L^1_{x_h}H^m_{x_3}}.
\end{align*}
Thus $\langle\xi\rangle\le C_\rho\langle\xi_3\rangle$ and \eqref{eq:low-multipliers} give
\begin{align*}
\norm{|\xi_h|^k\langle\xi\rangle^d
                  \widehat{S_0(t)\nabla_h f}}1
 \le C\norm f{L^1_{x_h}H^m_{x_3}}
 \int_{|\xi_h|\le\sqrt\rho}|\xi_h|^{k+1}
                         e^{-ct|\xi_h|^2}\dd\xi_h
 \le C(1+t)^{-\frac{3}{2}-\frac{k}{2}}\norm f{L^1_{x_h}H^m_{x_3}}.
\end{align*}
For $\partial_3 f$, we use $|\xi_3|\langle\xi_3\rangle^d\le\langle\xi_3\rangle^{d+1}$ and apply the same Cauchy--Schwarz inequality with $d+1$ and $m+1$. This gives
\begin{align*}
 \norm{|\xi_h|^k\langle\xi\rangle^d\widehat{S_0(t)\partial_3 f}}1
 \le C\norm f{L^1_{x_h}H^{m+1}_{x_3}}
     \int_{|\xi_h|\le\sqrt\rho}|\xi_h|^ke^{-ct|\xi_h|^2}\dd\xi_h
 \le C(1+t)^{-1-\frac{k}{2}}\norm f{L^1_{x_h}H^{m+1}_{x_3}}.
\end{align*}
Finally, the direct computation gives
\begin{align*}
 \norm{|\xi_h|^k\langle\xi\rangle^d
                  \widehat{S_0(t)\nabla_h f}}1
 \le C\sup_{|\xi_h|\le\sqrt\rho}|\xi_h|^{k+1}
    e^{-ct|\xi_h|^2}\norm{\langle\xi\rangle^d\widehat f}1
 \le C(1+t)^{-\frac{k+1}{2}}\norm{\langle\xi\rangle^d\widehat f}1.                         	
\end{align*}
This proves \eqref{eq:low-Fourier-source}.
\end{proof}

For the third component, we retain $|\xi_h||\xi|^{-1}$ in \eqref{eq:low-multipliers}. In particular, $|\xi_3||\xi_h||\xi|^{-1}\le|\xi_h|$, so a vertical derivative can be estimated by the horizontal heat kernel.

\begin{lemma}\label{lem:low-third-product}
Let $t\ge0$. Then it holds that
\begin{equation}\label{eq:low-third-source}
\begin{aligned}
 \norm{(S_0(t)\nabla_h f)_3}2
 &\le C(1+t)^{-\frac{5}{4}}\norm f1
       +C(1+t)^{-\frac{3}{2}}\norm f{L^1_{x_h}L^2_{x_3}},\\
 \norm{(S_0(t)\partial_3 f)_3}2
 &\le C(1+t)^{-1}\norm f{L^1_{x_h}L^2_{x_3}}.
\end{aligned}
\end{equation}
The weighted norm satisfies
\begin{equation}\label{eq:low-third-Fourier-source}
\begin{aligned}
 \norm{\langle\xi\rangle^2
                     \widehat{(S_0(t)\nabla_h f)_3}}1
 &\le C(1+t)^{-2}
       \Big(\log(e+t)\norm f1
                    +\norm f{L^1_{x_h}H^{\frac{8}{5}}_{x_3}}\Big),\\
 \norm{\langle\xi\rangle^2
                     \widehat{(S_0(t)\partial_3 f)_3}}1
 &\le C(1+t)^{-\frac{3}{2}}\norm f{L^1_{x_h}H^{\frac{13}{5}}_{x_3}}.
\end{aligned}
\end{equation}
\end{lemma}
\begin{proof}
On  the region $|\xi_h||\xi|\le\rho$, we have $|\xi_h|\le\sqrt\rho<1$ and $\langle\xi\rangle\le C_\rho\langle\xi_3\rangle$.

For the first line of \eqref{eq:low-third-source}, it follows from \eqref{eq:low-multipliers} that 
\begin{align*}
\norm{(S_0(t)\nabla_h f)_3}2^2\le C\int_{|\xi_h|\le\sqrt\rho}|\xi_h|^4
       e^{-ct|\xi_h|^2}\int_\R\frac{|\widehat f(\xi_h,\xi_3)|^2}{|\xi_h|^2+\xi_3^2}\dd \xi_3\dd\xi_h.
\end{align*} 
For $|\xi_3|\le1$, we use $|\widehat f|\le C\norm f1$.
For $|\xi_3|>1$, we use $(|\xi_h|^2+\xi_3^2)^{-1}\le1$ and \eqref{eq:partial-Fourier-bound} with $m=0$. This gives
\begin{align*}
 \norm{(S_0(t)\nabla_h f)_3}2^2
 &\le C\norm f1^2
       \int_{|\xi_h|\le\sqrt\rho}|\xi_h|^4
       e^{-ct|\xi_h|^2}
       \bigg[\int_{-1}^1\frac{\dd \xi_3}{|\xi_h|^2+\xi_3^2}\bigg]\dd\xi_h\\
 &\quad+C\norm f{L^1_{x_h}L^2_{x_3}}^2
       \int_{|\xi_h|\le\sqrt\rho}|\xi_h|^4
                      e^{-ct|\xi_h|^2}\dd\xi_h\\
 &\le C(1+t)^{-\frac{5}{2}}\norm f1^2+C(1+t)^{-3}\norm f{L^1_{x_h}L^2_{x_3}}^2.
\end{align*}
Here we have used
\[
 \int_{-1}^1\frac{\dd\xi_3}{|\xi_h|^2+\xi_3^2}
 =\frac{2}{|\xi_h|}\arctan\frac{1}{|\xi_h|}
 \le\frac{\pi}{|\xi_h|}.
\]
For the second line of \eqref{eq:low-third-source}, it follows from \eqref{eq:partial-Fourier-bound} and \eqref{eq:low-multipliers} that  
\begin{align*}
 \norm{(S_0(t)\partial_3 f)_3}2^2
 &\le C\int_{|\xi_h|\le\sqrt\rho}
       \int_\R
       \frac{|\xi_h|^2\xi_3^2}{|\xi_h|^2+\xi_3^2}
       e^{-ct|\xi_h|^2}|\widehat f(\xi_h,\xi_3)|^2
                                      \dd \xi_3\dd\xi_h\\
 &\le C\int_{|\xi_h|\le\sqrt\rho}|\xi_h|^2
       e^{-ct|\xi_h|^2}
       \bigg[\int_\R|\widehat f(\xi_h,\xi_3)|^2\dd \xi_3\bigg]\dd\xi_h\\
 &\le C\norm f{L^1_{x_h}L^2_{x_3}}^2
       \int_{|\xi_h|\le\sqrt\rho}|\xi_h|^2
                         e^{-ct|\xi_h|^2}\dd\xi_h\\
 &\le C(1+t)^{-2}\norm f{L^1_{x_h}L^2_{x_3}}^2.
\end{align*}
This proves \eqref{eq:low-third-source}.

For the first line of \eqref{eq:low-third-Fourier-source}, by \eqref{eq:low-multipliers}, we have
\begin{align*}
  \norm{\langle\xi\rangle^2
                   \widehat{(S_0(t)\nabla_h f)_3}}1
 &\le C\int_{|\xi_h|\le\sqrt\rho}|\xi_h|^2
       e^{-ct|\xi_h|^2}
       \int_\R\frac{1+|\xi_h|^2+\xi_3^2}{\sqrt{|\xi_h|^2+\xi_3^2}}
                   |\widehat f(\xi_h,\xi_3)|\dd \xi_3\dd\xi_h\\
 &\le C\norm f1
       \int_{|\xi_h|\le\sqrt\rho}|\xi_h|^2
       e^{-ct|\xi_h|^2}
       \bigg[\int_{-1}^1\frac{\dd \xi_3}{\sqrt{|\xi_h|^2+\xi_3^2}}\bigg]\dd\xi_h\\
 &\quad+C\int_{|\xi_h|\le\sqrt\rho}|\xi_h|^2
       e^{-ct|\xi_h|^2}
       \int_{|\xi_3|>1}\langle \xi_3\rangle|\widehat f(\xi_h,\xi_3)|\dd \xi_3\dd\xi_h\\
 &=:Q_1+Q_2.
\end{align*}
Here in the last two lines, we used $1+|\xi_h|^2+\xi_3^2\le C_\rho$ for $|\xi_3|\le1$ and $\frac{1+|\xi_h|^2+\xi_3^2}{\sqrt{|\xi_h|^2+\xi_3^2}}\le C_\rho\langle \xi_3\rangle$ for $|\xi_3|>1$.
Since
\[
 \int_{-1}^1\frac{\dd \xi_3}{\sqrt{|\xi_h|^2+\xi_3^2}}
 =2\log\frac{1+\sqrt{1+|\xi_h|^2}}{|\xi_h|}
 \le C\log(e+|\xi_h|^{-1}),
\]
for $t\ge1$ we have
\begin{align*}
Q_1\le C\norm f1\int_0^{\sqrt\rho}
             r^3e^{-ct r^2}\log(e+r^{-1})\dd r
  &=C\norm f1t^{-2}\int_0^{\sqrt{\rho t}}
             y^3e^{-cy^2}\log(e+\frac{\sqrt{t}}{y})\dd y\\
  &\le Ct^{-2}\log(e+t)\norm f1.
\end{align*}
For $0\le t\le1$, we have
\begin{align*}
Q_1\le C\norm f1\int_0^{1}r^3\log(e+r^{-1})\dd r\le C\norm f1.
\end{align*}
Thus
\[
Q_1\le C(1+t)^{-2}\log(e+t)\norm f1.
\]
Then by virtue of \eqref{eq:partial-Fourier-bound}, it holds that
\begin{align*}
 \int_{|\xi_3|>1}\langle \xi_3\rangle|\widehat f(\xi_h,\xi_3)|\dd \xi_3
 \le\bigg[\int_{|\xi_3|>1}\langle \xi_3\rangle^{-\frac{6}{5}}\dd \xi_3\bigg]^{\frac{1}{2}}
       \bigg[\int_{|\xi_3|>1}\langle \xi_3\rangle^{\frac{16}{5}}|\widehat f(\xi_h,\xi_3)|^2\dd \xi_3\bigg]^{\frac{1}{2}}
 \le C\norm f{L^1_{x_h}H^{\frac{8}{5}}_{x_3}}.
\end{align*}
Hence we find
\[
 Q_2\le C\norm f{L^1_{x_h}H^{\frac{8}{5}}_{x_3}}
       \int_{|\xi_h|\le\sqrt\rho}|\xi_h|^2
                      e^{-ct|\xi_h|^2}\dd\xi_h
 \le C(1+t)^{-2}\norm f{L^1_{x_h}H^{\frac{8}{5}}_{x_3}}.
\]
The bounds for $Q_1,Q_2$ prove the first line of \eqref{eq:low-third-Fourier-source}.
For the second line of \eqref{eq:low-third-Fourier-source}, thanks to \eqref{eq:low-multipliers} and $\langle\xi\rangle\le C_\rho\langle\xi_3\rangle$ on the region $|\xi_h||\xi|\le\rho<1$, we have
\begin{align*}
 \norm{\langle\xi\rangle^2
                   \widehat{(S_0(t)\partial_3 f)_3}}1
 &\le C\int_{|\xi_h|\le\sqrt\rho}
       \int_\R\frac{|\xi_h||\xi_3|}{\sqrt{|\xi_h|^2+\xi_3^2}}
       (1+|\xi_h|^2+\xi_3^2)e^{-ct|\xi_h|^2}
                      |\widehat f(\xi_h,\xi_3)|\dd \xi_3\dd\xi_h\\
 &\le C\int_{|\xi_h|\le\sqrt\rho}|\xi_h|
       e^{-ct|\xi_h|^2}
       \bigg[\int_\R\langle \xi_3\rangle^2
                       |\widehat f(\xi_h,\xi_3)|\dd \xi_3\bigg]\dd\xi_h.
\end{align*}
The direct computation gives
\[
 \begin{aligned}
 \int_\R\langle \xi_3\rangle^2|\widehat f(\xi_h,\xi_3)|\dd\xi_3
 \le\bigg[\int_\R\langle \xi_3\rangle^{-\frac{6}{5}}\dd \xi_3\bigg]^{\frac{1}{2}}
       \bigg[\int_\R\langle \xi_3\rangle^{\frac{26}{5}}
                     |\widehat f(\xi_h,\xi_3)|^2\dd \xi_3\bigg]^{\frac{1}{2}}
 \le C\norm f{L^1_{x_h}H^{\frac{13}{5}}_{x_3}},
 \end{aligned}
\]
from which we infer
\begin{align*}
 \norm{\langle\xi\rangle^2
                   \widehat{(S_0(t)\partial_3 f)_3}}1
 \le C\norm f{L^1_{x_h}H^{\frac{13}{5}}_{x_3}}
       \int_{|\xi_h|\le\sqrt\rho}|\xi_h|
                            e^{-ct|\xi_h|^2}\dd\xi_h
 \le C(1+t)^{-\frac{3}{2}}\norm f{L^1_{x_h}H^{\frac{13}{5}}_{x_3}}.
\end{align*}
The proof is thus complete.
\end{proof}

We now estimate the initial term $S(t)(u_0,\theta_0)$ in \eqref{eq:Duhamel}.

\begin{lemma}\label{lem:initial-semigroup}
Under the assumption of \eqref{eq:data}, for $t\ge0$, it holds that
\begin{align*}
 \norm{S(t)(u_0,\theta_0)}{H^{\frac{8}{5}}}
 &\le C\eps(1+t)^{-\frac{1}{2}},&
 \norm{(S(t)(u_0,\theta_0))_u}{H^3}
 &\le C\eps(1+t)^{-\frac{1}{3}},\\
 \norm{\nabla_h(S(t)(u_0,\theta_0))_u}{H^{\frac{8}{5}}}
 &\le C\eps(1+t)^{-1},&
 \norm{\nabla_h(S(t)(u_0,\theta_0))_u}{H^3}
 &\le C\eps(1+t)^{-\frac{5}{6}},\\
 \norm{\nabla_h(S(t)(u_0,\theta_0))_\theta}2
 &\le C\eps(1+t)^{-1},&
 \norm{(S(t)(u_0,\theta_0))_3}2
 &\le C\eps(1+t)^{-\frac{3}{4}}.
\end{align*}
The weighted norms satisfy
\begin{align*}
 \norm{\langle\xi\rangle\widehat{(S(t)(u_0,\theta_0))_u}}1
 &\le C\eps(1+t)^{-1},\\
 \norm{\langle\xi\rangle^2\widehat{(S(t)(u_0,\theta_0))_u}}1
 &\le C\eps(1+t)^{-\frac{11}{16}},\\
 \norm{|\xi_h|\widehat{(S(t)(u_0,\theta_0))_u}}1
 &\le C\eps(1+t)^{-\frac{9}{8}},\\
 \norm{\langle\xi\rangle^2\widehat{(S(t)(u_0,\theta_0))_3}}1
 &\le C\eps(1+t)^{-\frac{9}{8}},\\
 \norm{\widehat{(S(t)(u_0,\theta_0))_\theta}}1
 &\le C\eps(1+t)^{-1},\\
 \norm{\langle\xi\rangle\widehat{(S(t)(u_0,\theta_0))_\theta}}1
 &\le C\eps(1+t)^{-\frac{11}{16}}.
\end{align*}

\end{lemma}
\begin{proof}
On the region $|\xi_h||\xi|\le\rho<1$, we have $|\xi_h|\le\sqrt{\rho}$ and $\langle\xi_3\rangle\le\langle\xi\rangle\le\sqrt{2}\langle\xi_3\rangle$.
For every $\xi\in\R^3$, \eqref{eq:data} gives
\begin{equation}\label{eq:initial-Fourier-bound}
 \langle\xi_3\rangle^3|\widehat{(u_0,\theta_0)}(\xi)|
 \le C\bigl(\norm{(u_0,\theta_0)}1+
                   \norm{\partial_3^3(u_0,\theta_0)}1\bigr)\le C\eps.
\end{equation}
For $0\le s<\frac{5}{2}$ and $k=0,1$, using \eqref{eq:low-multipliers} and \eqref{eq:initial-Fourier-bound}, we obtain
\begin{equation}\label{eq:7}
 \norm{\nabla_h^kS_0(t)(u_0,\theta_0)}{H^s}^2
 \le C\eps^2\int_{|\xi_h|\le\sqrt\rho}|\xi_h|^{2k}
       e^{-ct|\xi_h|^2}\dd\xi_h\int_\R\langle \xi_3\rangle^{2s-6}\dd \xi_3
 \le C\eps^2(1+t)^{-1-k}.
\end{equation}
For $s=3$, fix $Z\ge1$ and split at $|\xi_3|=Z$. On the region $|\xi_h||\xi|\le\rho<1$, we use $\langle\xi_3\rangle\le\langle\xi\rangle\le\sqrt{2}\langle\xi_3\rangle$, \eqref{eq:low-multipliers} and \eqref{eq:initial-Fourier-bound} to obtain
\begin{align*}
 \norm{\mathbf1_{\{|\xi_3|\le Z\}}\langle\xi\rangle^3
                  \widehat{S_0(t)(u_0,\theta_0)}}{L^2_\xi}^2
 \le C\eps^2\int_{|\xi_h|\le \sqrt\rho}
        e^{-ct|\xi_h|^2}\dd\xi_h
                 \int_{|\xi_3|\le Z}\langle \xi_3\rangle^{6-6}\dd \xi_3
 \le C\eps^2(1+t)^{-1}Z.
\end{align*}
If $|\xi_3|>Z$, then $\langle\xi\rangle^{-1}\le \langle\xi_3\rangle^{-1}\le Z^{-1}$. Hence we get 
\[
 \norm{\mathbf1_{\{|\xi_3|>Z\}}\langle\xi\rangle^3
                  \widehat{S_0(t)(u_0,\theta_0)}}{L^2_\xi}
 \le CZ^{-1}\norm{(u_0,\theta_0)}{H^4}
 \le C\eps Z^{-1}.
\]
Consequently,
\[
 \norm{S_0(t)(u_0,\theta_0)}{H^3}
 \le C\eps\bigl((1+t)^{-\frac{1}{2}}Z^{\frac{1}{2}}+Z^{-1}\bigr).
\]
Similarly, using $\sup_{|\xi_h|\le \sqrt\rho}|\xi_h|e^{-ct|\xi_h|^2} \le C(1+t)^{-\frac{1}{2}}$ when $|\xi_3|>Z$, we can deduce 
\[
 \norm{\nabla_hS_0(t)(u_0,\theta_0)}{H^3}
 \le C\eps\bigl((1+t)^{-1}Z^{\frac{1}{2}}+(1+t)^{-\frac{1}{2}}Z^{-1}\bigr).
\]
Taking $Z=(1+t)^{\frac{1}{3}}$ in both estimates proves
\begin{equation}\label{eq:initial-third-order}
\begin{aligned}
 \norm{S_0(t)(u_0,\theta_0)}{H^3}
 \le C\eps(1+t)^{-\frac{1}{3}},\qquad
 \norm{\nabla_hS_0(t)(u_0,\theta_0)}{H^3}
 \le C\eps(1+t)^{-\frac{5}{6}}.
\end{aligned}
\end{equation}

For $d=0,1$, \eqref{eq:low-multipliers} and \eqref{eq:initial-Fourier-bound} give
\begin{align}\label{eq:9}
 \norm{\langle\xi\rangle^d
                  \widehat{S_0(t)(u_0,\theta_0)}}{L^1_\xi}
 \le C\eps\int_{|\xi_h|\le\sqrt\rho}e^{-ct|\xi_h|^2}\dd\xi_h
          \int_\R\langle \xi_3\rangle^{d-3}\dd \xi_3
 \le C\eps(1+t)^{-1}.
\end{align}
Similarly, it holds that 
\begin{align}\label{eq:10}
 \norm{|\xi_h|
                  \widehat{S_0(t)(u_0,\theta_0)}}{L^1_\xi}
 \le C\eps(1+t)^{-\frac{3}{2}}.
\end{align}
For the weight $\langle\xi\rangle^2$, split again at $|\xi_3|=Z$. If $|\xi_3|\le Z$, we use $\langle\xi_3\rangle\le\langle\xi\rangle\le\sqrt{2}\langle\xi_3\rangle$, \eqref{eq:low-multipliers} and \eqref{eq:initial-Fourier-bound} to obtain
\[
 \norm{\mathbf1_{\{|\xi_3|\le Z\}}\langle\xi\rangle^2
                  \widehat{S_0(t)(u_0,\theta_0)}}{L^1_\xi}
 \le C\eps\int_{|\xi_h|\le\sqrt\rho}e^{-ct|\xi_h|^2}\dd\xi_h\int_{|\xi_3|\le Z}\langle \xi_3\rangle^{-1}\dd \xi_3
 \le C\eps(1+t)^{-1}\log(e+Z).
\]
On $|\xi_3|>Z$, the Cauchy--Schwarz inequality and $\langle\xi\rangle^{-2}\le\langle\xi_3\rangle^{-2}$ give
\begin{align*}
 \norm{\mathbf1_{\{|\xi_3|>Z\}}\langle\xi\rangle^2
                  \widehat{S_0(t)(u_0,\theta_0)}}{L^1_\xi}
 &\le C\norm{(u_0,\theta_0)}{H^4}
 \bigg[\int_{|\xi_h|\le \sqrt\rho}e^{-ct|\xi_h|^2}\dd\xi_h
       \int_{|\xi_3|>Z}\langle \xi_3\rangle^{-4}\dd \xi_3\bigg]^{\frac{1}{2}}\\
 &\le C\eps(1+t)^{-\frac{1}{2}}Z^{-\frac{3}{2}}.
\end{align*}
Choosing $Z=(1+t)^{\frac{1}{3}}$ therefore gives
\begin{equation}\label{eq:initial-second-Fourier}
 \norm{\langle\xi\rangle^2
                  \widehat{S_0(t)(u_0,\theta_0)}}{L^1_\xi}
 \le C\eps(1+t)^{-1}\log(e+t).
\end{equation}
Thanks to \eqref{eq:initial-Fourier-bound} and
\[
 \int_\R\frac{|\xi_h|^2}{|\xi_h|^2+\xi_3^2}\dd \xi_3
 =\pi|\xi_h|,
\]
we can use the second inequality of \eqref{eq:low-multipliers} to conclude 
\begin{equation}\label{eq:8}
\norm{(S_0(t)(u_0,\theta_0))_3}2\le C\eps(1+t)^{-\frac{3}{4}}.
\end{equation}
For its weight $\langle\xi\rangle^2$, split at $|\xi_3|=1$.
If $|\xi_3|>1$, then $\frac{1}{\sqrt{2}}\langle\xi_3\rangle\le|\xi_3|\le\langle\xi_3\rangle$ and $|\xi_3|\le|\xi|$. Using $\langle\xi_3\rangle\le\langle\xi\rangle\le\sqrt{2}\langle\xi_3\rangle$ on the support of $S_0(t)$, \eqref{eq:low-multipliers} and \eqref{eq:initial-Fourier-bound}, we obtain
\begin{equation}\label{eq:11}
\begin{split}
 \norm{\langle\xi\rangle^2
              \widehat{(S_0(t)(u_0,\theta_0))_3}}{L^1_\xi}
 \le{} &C\eps\int_{|\xi_h|\le \sqrt\rho}|\xi_h|e^{-ct|\xi_h|^2}\dd\xi_h\int_{|\xi_3|>1}\langle \xi_3\rangle^{2-1-3}\dd \xi_3\\
       &+C\eps\int_{|\xi_h|\le \sqrt\rho}|\xi_h|e^{-ct|\xi_h|^2}
           \bigg[\int_{-1}^1\frac{\dd \xi_3}{\sqrt{|\xi_h|^2+\xi_3^2}}\bigg]\dd\xi_h\\
 \le{} &C\eps(1+t)^{-\frac{3}{2}}+C\eps\int_{|\xi_h|\le \sqrt\rho}|\xi_h|e^{-ct|\xi_h|^2}\log(e+|\xi_h|^{-1})\dd\xi_h \\
 \le{} &C\eps(1+t)^{-\frac{3}{2}}\log(e+t).   
\end{split}
\end{equation}

We then handle the region $|\xi_h||\xi|\ge\rho/2$.
We can use \eqref{eq:complement-general} with $(s,k,\delta)=(3,0,1)$ and \eqref{eq:complement-grad-general} with $(s,\delta)=(3,0)$ to conclude 
\begin{align*}
 \norm{(S_1(t)(u_0,\theta_0))_u}{H^3}
 \le C\eps(1+t)^{-\frac{1}{2}},\qquad
 \norm{\nabla_h(S_1(t)(u_0,\theta_0))_u}{H^3}
 \le C\eps(1+t)^{-1}.
\end{align*}
For the remaining estimates, use \eqref{eq:complement-general} with
\[
 (s,k,\delta)=\Big(\frac{8}{5},0,1\Big),\quad(0,1,2).
\]
The respective Sobolev orders of the data are $\frac{13}{5}$ and $3$. Taking $(s,\delta)=(\frac{8}{5},0)$ in \eqref{eq:complement-grad-general} gives the bound for $\nabla_hu$ in $H^{\frac{8}{5}}$, and taking $(s,\delta)=(0,0)$ in \eqref{eq:complement-u3-general} gives the bound for $u_3$ in $L^2$. Combining these estimates with \eqref{eq:7}, \eqref{eq:initial-third-order}, and \eqref{eq:8} proves the Sobolev bounds.

For the temperature weighted norms, use \eqref{eq:complement-F-theta} with $(d,m)=(0,\frac{5}{2})$ and $(1,\frac{23}{8})$. The corresponding decay rates are $1$ and $\frac{11}{16}$.
For the two velocity weighted norms, take $(d,m)=(1,\frac{11}{4})$ and $(2,\frac{23}{8})$ in \eqref{eq:complement-F-u1}--\eqref{eq:complement-F-u2}.
The corresponding decay rates are $(\frac{11}{4}-1+\frac{1}{2})/2=\frac{9}{8}$ and $(\frac{23}{8}-2+\frac{1}{2})/2=\frac{11}{16}$.
For the horizontal gradient of velocity, take $(d,m)=(0,\frac{7}{4})$ in \eqref{eq:complement-F-hu}, giving power $(\frac{7}{4}+\frac{1}{2})/2=\frac{9}{8}$.
For the vertical velocity, take $(d,m)=(2,\frac{11}{4})$ in \eqref{eq:complement-F-third}, giving power $(\frac{11}{4}-2+\frac{3}{2})/2=\frac{9}{8}$.
The short-time singularities of these estimates can be removed for initial data by the direct bound
\[
 \norm{\langle\xi\rangle^2\widehat{S_1(t)(u_0,\theta_0)}}1
 \le C\bigg[\int_{\R^3}\langle\xi\rangle^{-4}\dd\xi\bigg]^{\frac{1}{2}}
              \norm{(u_0,\theta_0)}{H^4}\le C\eps,
 \qquad 0\le t\le1.
\]
Here we used the uniform estimate \eqref{eq:global-semigroup}.
Combining these inequalities with \eqref{eq:9}, \eqref{eq:10}, \eqref{eq:initial-second-Fourier} and \eqref{eq:11} gives the stated weighted estimates.
\end{proof}

\section{Decay Estimates}\label{sec:decay}

In the following two sections, we prove Theorem~\ref{thm:main}. Local well-posedness for \eqref{eq:system} follows by the standard Friedrichs approximation and the $H^4$ energy estimate (see \cite{MR2768550,MR1867882}). The local existence time has a positive lower bound depending only on $\nu,\kappa$ and the $H^4$ norm of the data. We first work with smooth data. For integers $m>4$, the transport commutator estimate and the cancellation of the coupling terms give
\[
 \frac{\mathrm d}{\mathrm dt}\norm{(u,\theta)}{H^m}^2
 \le C_m\norm{(u,\theta)}{H^4}\norm{(u,\theta)}{H^m}^2.
\]
Thus higher regularity persists throughout the $H^4$ existence interval. We thus focus on deriving the \emph{a priori} estimates on $[0,T]$ in the sequel.

Let $M>1$ be fixed below. We assume that $M\eps\le1$ and that for $0\le t\le T$,
\begin{align}
 \norm{(u,\theta)}{H^{\frac{8}{5}}}&\le M\eps(1+t)^{-\frac{1}{2}},&
 \norm u{H^3}&\le M\eps(1+t)^{-\frac{1}{3}},\label{eq:bootstrap-core}\\
 \norm{\nabla_hu}{H^{\frac{8}{5}}}&\le M\eps(1+t)^{-1},&
 \norm{\nabla_hu}{H^3}&\le M\eps(1+t)^{-\frac{1}{2}}\log(e+t),
 \label{eq:bootstrap-grad-u}\\
\norm{\partial_1\theta}2+[\log(e+t)]^{-1}\norm{\nabla_h\theta}2&\le M\eps(1+t)^{-1},&
 \norm{u_3}2&\le M\eps(1+t)^{-\frac{3}{4}}.\label{eq:bootstrap-grad-theta}
\end{align}
We also assume the following weighted estimates:
\begin{align}
 \norm{\langle\xi\rangle\widehat u}1
 &\le M\eps(1+t)^{-1},&
 \norm{\langle\xi\rangle^2\widehat u}1
 &\le M\eps(1+t)^{-\frac{11}{16}},\label{eq:bootstrap-F-u}\\
 \norm{|\xi_h|\widehat u}1
 &\le M\eps(1+t)^{-\frac{9}{8}},&
 \norm{\langle\xi\rangle^2\widehat u_3}1
 &\le M\eps(1+t)^{-\frac{17}{16}},\\
 \norm{\widehat\theta}1
 &\le M\eps(1+t)^{-1},&
 \norm{\langle\xi\rangle\widehat\theta}1
 &\le M\eps(1+t)^{-\frac{11}{16}}.\label{eq:bootstrap-F-theta}
\end{align}
On the same interval, we assume
\begin{equation}\label{eq:H4ener}
 \sup_{0\le s\le T}\norm{(u,\theta)(s)}{H^4}\le M\eps .
\end{equation}
We use fixed constants $C_0,C_1$ for the initial and nonlinear terms in all the decay estimates below. These constants are independent of $M,\eps,T$. We take $C_0\ge2$ to cover the estimates of Lemma~\ref{lem:initial-semigroup} and the bound
\[
 \norm{\langle\xi\rangle^2\widehat f}1
 \le \norm{\langle\xi\rangle^{-2}}2\norm f{H^4}
 \le C_0\norm f{H^4}.
\]
By \eqref{eq:Duhamel} and $S=S_0+S_1$, we write
\begin{equation}
\begin{split}
 (u,\theta)(t)
 &=S(t)(u_0,\theta_0)
   +\int_0^{t}S_1(t-s)\mathcal N(s)\dd s
   -\sum_{j=1}^3\int_0^{t}S_0(t-s)\partial_j(u_ju,u_j\theta)(s)\dd s.
 \label{eq:decay-representation}
\end{split}
\end{equation}

For $0\le s\le t\le\min\{4,T\}$, recalling $\mathcal N(u,\theta)=(-\Pp(u\cdot\nabla u),-u\cdot\nabla\theta)$, the product estimates \eqref{eq:product-Hm} and \eqref{eq:mixed-product}, together with \eqref{eq:H4ener}, give
\begin{align*}
 \norm{\mathcal N(s)}{H^3} &\le C\norm{u(s)}{H^4}\norm{(u,\theta)(s)}{H^4} \le CM^2\eps^2,\\
 \sum_{j=1}^3\norm{(u_ju,u_j\theta)(s)}{L^1_{x_h}H^4_{x_3}} &\le C\sum_{j=1}^3\norm{u_j(s)}{H^4}\norm{(u,\theta)(s)}{H^4} \le CM^2\eps^2.
\end{align*}
For the $S_0$ integrals in \eqref{eq:decay-representation}, we take $s=3$ in \eqref{eq:low-L2-source} and $(k,d,m)=(0,2,3)$ in \eqref{eq:low-pointwise-source}. For $j=1,2,3$ and $k=0,1$,
\begin{align*}
 \norm{\nabla_h^k S_0(t-s)\partial_j(u_ju,u_j\theta)(s)}{H^3}
 &\le C\norm{(u_ju,u_j\theta)(s)}{L^1_{x_h}H^4_{x_3}},\\
 \norm{\langle\xi\rangle^2
     \widehat{S_0(t-s)\partial_j(u_ju,u_j\theta)(s)}}1
 &\le C\norm{(u_ju,u_j\theta)(s)}{L^1_{x_h}H^4_{x_3}}.
\end{align*}
The $S_0$ contribution in each of \eqref{eq:bootstrap-core}--\eqref{eq:bootstrap-F-theta} is thus bounded by
\[
 C\int_0^t\sum_{j=1}^3\norm{(u_ju,u_j\theta)(s)}{L^1_{x_h}H^4_{x_3}}\dd s
 \le CM^2\eps^2t .
\]
For the $S_1$ integrals, \eqref{eq:complement-general} and \eqref{eq:complement-grad-bounded} give, for $t-s>0$,
\begin{align*}
 \norm{S_1(t-s)\mathcal N(s)}{H^3}
 &\le C\norm{\mathcal N(s)}{H^3},\\
 \norm{\nabla_h(S_1(t-s)\mathcal N(s))_u}{H^3}
 &\le C(t-s)^{-\frac{1}{2}}\norm{\mathcal N(s)}{H^3}.
\end{align*}
For the weighted norms, we take $(d,m)=(2,3)$ in \eqref{eq:complement-F-u1}--\eqref{eq:complement-F-u2} and $(d,m)=(1,3)$ in \eqref{eq:complement-F-theta}. The velocity factor for $0<t-s\le1$ is $(t-s)^{-(2+\frac{3}{2}-3)/2}=(t-s)^{-\frac{1}{4}}$. Hence
\begin{align*}
 \norm{\langle\xi\rangle^2\widehat{(S_1(t-s)\mathcal N(s))_u}}1
 &\le C(1+(t-s)^{-\frac{1}{4}})\norm{\mathcal N(s)}{H^3},\\
 \norm{\langle\xi\rangle\widehat{(S_1(t-s)\mathcal N(s))_\theta}}1
 &\le C\norm{\mathcal N(s)}{H^3}.
\end{align*}
Since $1+(t-s)^{-\frac{1}{4}}\le 2(1+(t-s)^{-\frac{1}{2}})$, the $S_1$ contribution in each of \eqref{eq:bootstrap-core}--\eqref{eq:bootstrap-F-theta} is bounded by
\[
 C\int_0^t(1+(t-s)^{-\frac{1}{2}})\norm{\mathcal N(s)}{H^3}\dd s
 \le CM^2\eps^2(t+2\sqrt t).
\]
For $t\le4$ and $\alpha\ge0$, we have $t+2\sqrt t\le 8\cdot5^\alpha(1+t)^{-\alpha}$. Since $\log(e+t)\ge1$, the temperature sum in \eqref{eq:bootstrap-grad-theta} is bounded by $2\norm{\nabla_h\theta}2$.
Adding the initial terms gives \eqref{eq:bootstrap-core}--\eqref{eq:bootstrap-F-theta} with $C_0\eps+C_1M^2\eps^2$ in place of $M\eps$ on $0\le t\le\min\{4,T\}$.

We next consider $4\le t\le T$ and first collect the following nonlinear estimates.

\begin{lemma}\label{lem:nonlinear-decay}
Under \eqref{eq:bootstrap-core}--\eqref{eq:H4ener}, the following estimates hold for $0\le t\le T$:
\begin{align}
 \norm{(u,\theta)}{H^m}
 &\le CM\eps(1+t)^{-\frac{1}{2}+\frac{5}{24}(m-\frac{8}{5})_+},
 &&0\le m\le4,\label{eq:interpolation-theta}\\
 \norm{\mathcal N}{H^m}
 &\le CM^2\eps^2(1+t)^{-1-\frac{3}{16}(3-m)},
 &&0\le m\le3,\label{eq:source-list}
\end{align}
where $(m-\frac{8}{5})_+=\max\{m-\frac{8}{5},0\}$. The horizontal products satisfy
\begin{align}
 \sum_{j=1}^2\Bigl(\norm{(u_ju,u_j\theta)}1
                  +\norm{(u_ju,u_j\theta)}{L^1_{x_h}H^{\frac{8}{5}}_{x_3}}\Bigr)
 &\le CM^2\eps^2(1+t)^{-1},\label{eq:mixed-horizontal-low}\\
 \sum_{j=1}^2\norm{(u_ju,u_j\theta)}{L^1_{x_h}H^3_{x_3}}
 &\le CM^2\eps^2(1+t)^{-\frac{17}{24}}.\label{eq:mixed-horizontal-high}
\end{align}
For the vertical products, we have
\begin{align}
 \norm{(u_3u,u_3\theta)}{L^1_{x_h}H^{\frac{13}{5}}_{x_3}}
 &\le CM^2\eps^2(1+t)^{-\frac{7}{6}},\label{eq:mixed-vertical-mid-1}\\
 \norm{(u_3u,u_3\theta)}{L^1_{x_h}H^4_{x_3}}
 &\le CM^2\eps^2(1+t)^{-\frac{7}{8}}.\label{eq:mixed-vertical-top}
\end{align}
Moreover,
\begin{align}
 \sum_{j=1}^2\norm{(u_ju,u_j\theta)}{H^3}
 &\le CM^2\eps^2(1+t)^{-\frac{29}{24}},\label{eq:structured-Sobolev-products-1}\\
 \norm{(u_3u,u_3\theta)}{H^4}
 &\le CM^2\eps^2(1+t)^{-\frac{17}{16}},\label{eq:structured-Sobolev-products-2}\\
 \sum_{j=1}^2\norm{\widehat{(u_ju,u_j\theta)}}1
 &\le CM^2\eps^2(1+t)^{-2},\label{eq:Fourier-horizontal-zero}\\
 \sum_{j=1}^2\norm{\langle\xi\rangle\widehat{(u_ju,u_j\theta)}}1
 &\le CM^2\eps^2(1+t)^{-\frac{27}{16}}.\label{eq:Fourier-horizontal-one}
\end{align}
\end{lemma}

\begin{proof}
For $\frac{8}{5}\le m\le4$, interpolation in \eqref{eq:bootstrap-core} and
\eqref{eq:H4ener} gives
\begin{align*}
 \norm{(u,\theta)}{H^m}
 &\le \norm{(u,\theta)}{H^{\frac{8}{5}}}^{\frac{5(4-m)}{12}}
       \norm{(u,\theta)}{H^4}^{\frac{5(m-\frac{8}{5})}{12}}
 \le M\eps(1+t)^{-\frac{1}{2}+\frac{5}{24}(m-\frac{8}{5})} .
\end{align*}
For $0\le m\le\frac{8}{5}$, \eqref{eq:interpolation-theta} follows from \eqref{eq:bootstrap-core}. By \eqref{eq:incompressibility},
\begin{align}
 \norm{u_3}{H^m}
 &\le C_m\bigl(\norm{u_3}2+\norm{\nabla_hu}{H^{m-1}}\bigr), &&1\le m\le4.
 \label{eq:u3-source-Sobolev}
\end{align}
By \eqref{eq:u3-source-Sobolev} and \eqref{eq:bootstrap-grad-u}--\eqref{eq:bootstrap-grad-theta},
\[
 \norm{u_3}{H^4}
 \le C\bigl(\norm{u_3}2+\norm{\nabla_hu}{H^3}\bigr)
 \le CM\eps(1+t)^{-\frac{1}{2}}\log(e+t).
\]
It follows from \eqref{eq:product-Hm}, H\"older's inequality and the bootstrap bounds that
\begin{align*}
 \norm{\mathcal N}{H^3}
 &\le C\Bigl[\norm u\infty\norm{(u,\theta)}{H^4}
       +\norm{u_h}{H^3}\norm{\nabla_h(u,\theta)}\infty
       +\norm{u_3}{H^3}\norm{\partial_3(u,\theta)}\infty\Bigr]\\
 &\le CM^2\eps^2\bigl((1+t)^{-1}+(1+t)^{-\frac{49}{48}}+(1+t)^{-\frac{19}{16}}\log(e+t)\bigr)
 \le CM^2\eps^2(1+t)^{-1},\\
 \norm{\mathcal N}2
 &\le C\bigl(\norm{u_h}\infty\norm{\nabla_h(u,\theta)}2
              +\norm{u_3}\infty\norm{\partial_3(u,\theta)}2\bigr)\\
 &\le CM^2\eps^2\bigl((1+t)^{-2}\log(e+t)+(1+t)^{-\frac{25}{16}}\bigr)
 \le CM^2\eps^2(1+t)^{-\frac{25}{16}}.
\end{align*}
Since $\norm{\mathcal N}{H^m}\le\norm{\mathcal N}2^{1-\frac{m}{3}}\norm{\mathcal N}{H^3}^{\frac{m}{3}}$ for $0\le m\le3$, we obtain \eqref{eq:source-list}.

By the one-dimensional Sobolev inequality, $\partial_3u_3=-\partial_1u_1-\partial_2u_2$, and \eqref{eq:bootstrap-core}--\eqref{eq:bootstrap-grad-theta},
\begin{align*}
 \norm{u_3}{L^2_{x_h}L^\infty_{x_3}}
 &\le C\norm{u_3}2^{\frac{1}{2}}\norm{\partial_3u_3}2^{\frac{1}{2}}
 \le CM\eps(1+t)^{-\frac{7}{8}},\\
 \norm{(u,\theta)}{L^2_{x_h}L^\infty_{x_3}}
 &\le C\norm{(u,\theta)}{H^{\frac{8}{5}}}\le CM\eps(1+t)^{-\frac{1}{2}}.
\end{align*}
Thus \eqref{eq:mixed-product} gives, for $0\le m\le4$,
\begin{align}
 \sum_{j=1}^2\norm{(u_ju,u_j\theta)}{L^1_{x_h}H^m_{x_3}}
 &\le CM\eps(1+t)^{-\frac{1}{2}}\norm{(u,\theta)}{H^m},\label{eq:12}\\
 \norm{(u_3u,u_3\theta)}{L^1_{x_h}H^m_{x_3}}
 &\le CM\eps\bigl((1+t)^{-\frac{7}{8}}\norm{(u,\theta)}{H^m}+(1+t)^{-\frac{1}{2}}\norm{u_3}{H^m}\bigr).\label{eq:13}
\end{align}
Taking $m=\frac{8}{5},3$ in \eqref{eq:interpolation-theta} and \eqref{eq:12} gives the mixed-norm bounds in \eqref{eq:mixed-horizontal-low} and \eqref{eq:mixed-horizontal-high}.
The $L^1$ term in \eqref{eq:mixed-horizontal-low} follows from
\[
 \sum_{j=1}^2\norm{(u_ju,u_j\theta)}1
 \le C\norm{u_h}2\norm{(u,\theta)}2\le CM^2\eps^2(1+t)^{-1}.
\]
By \eqref{eq:u3-source-Sobolev} and \eqref{eq:bootstrap-grad-u}--\eqref{eq:bootstrap-grad-theta},
\[
 \norm{u_3}{H^{\frac{13}{5}}}
 \le C\bigl(\norm{u_3}2+\norm{\nabla_hu}{H^{\frac85}}\bigr)
 \le CM\eps(1+t)^{-\frac34}.
\]
Taking $m=\frac{13}{5},4$ in \eqref{eq:interpolation-theta} and \eqref{eq:13} gives \eqref{eq:mixed-vertical-mid-1} and \eqref{eq:mixed-vertical-top}. For $m=4$, the term from $\norm{u_3}{H^4}$ uses $(1+t)^{-1}\log(e+t)\le C(1+t)^{-\frac78}$.
For \eqref{eq:structured-Sobolev-products-1} and \eqref{eq:structured-Sobolev-products-2}, we use \eqref{eq:product-Hm}, \eqref{eq:interpolation-theta} and the bootstrap bounds to obtain
\begin{align*}
 \sum_{j=1}^2\norm{(u_ju,u_j\theta)}{H^3}
 &\le C\bigl(\norm{u_h}\infty\norm{(u,\theta)}{H^3}
             +\norm{u_h}{H^3}\norm{(u,\theta)}\infty\bigr)\\
 &\le CM^2\eps^2\bigl((1+t)^{-\frac{29}{24}}+(1+t)^{-\frac{4}{3}}\bigr),\\
 \norm{(u_3u,u_3\theta)}{H^4}
 &\le C\bigl(\norm{u_3}\infty\norm{(u,\theta)}{H^4}
             +\norm{u_3}{H^4}\norm{(u,\theta)}\infty\bigr)\\
 &\le CM^2\eps^2\bigl((1+t)^{-\frac{17}{16}}+(1+t)^{-\frac{3}{2}}\log(e+t)\bigr)
 \le CM^2\eps^2(1+t)^{-\frac{17}{16}}.
\end{align*}
Finally, by \eqref{eq:product-Fourier} and \eqref{eq:bootstrap-F-u}--\eqref{eq:bootstrap-F-theta},
\begin{align*}
 \sum_{j=1}^2\norm{\widehat{(u_ju,u_j\theta)}}1
 &\le C\norm{\widehat u_h}1\norm{\widehat{(u,\theta)}}1
 \le CM^2\eps^2(1+t)^{-2},\\
 \sum_{j=1}^2\norm{\langle\xi\rangle\widehat{(u_ju,u_j\theta)}}1
 &\le C\norm{\langle\xi\rangle\widehat u_h}1\norm{\widehat{(u,\theta)}}1
         +C\norm{\widehat u_h}1\norm{\langle\xi\rangle\widehat{(u,\theta)}}1\\
 &\le CM^2\eps^2\bigl((1+t)^{-2}+(1+t)^{-1-\frac{11}{16}}\bigr)
 \le CM^2\eps^2(1+t)^{-\frac{27}{16}}.
\end{align*}
The proof is thus complete.
\end{proof}

The following convolution-type integral will be used frequently.

\begin{lemma}[\cite{WYZ}]\label{decay-lem}
Let $\alpha<1$ and $\beta\in\R$. Then for any $t>0$,
\begin{align}\label{decay second-1}
    &\int_0^{t}(t-\tau)^{-\alpha}(1+\tau)^{-\beta}\dd\tau\leqslant
    \begin{cases}
        C_{\alpha,\beta}(1+t)^{-\alpha}, &\beta >1,\\
        C_{\alpha,\beta}(1+t)^{-\alpha} \log(e+t), &\beta=1,\\
        C_{\alpha,\beta}(1+t)^{1-\alpha-\beta}, &\beta<1.
    \end{cases}
\end{align}
Let $0<\alpha\leqslant\beta$. Then for any $t>0$,
\begin{equation}\label{decay second}
    \int_0^t(1+t-\tau)^{-\alpha}(1+\tau)^{-\beta}\dd\tau\leqslant
     \begin{cases}
        C_{\alpha,\beta}(1+t)^{-\alpha}, &\beta >1,\\
        C_{\alpha,\beta}(1+t)^{-\alpha} \log(e+t), &\beta=1,\\
        C_{\alpha,\beta}(1+t)^{1-\alpha-\beta}, &\beta<1.
    \end{cases}
\end{equation}
\end{lemma}

In applying \eqref{decay second}, we interchange $s$ and $t-s$ whenever the decay exponent of $1+t-s$ exceeds that of $1+s$.
It remains to improve \eqref{eq:bootstrap-core}--\eqref{eq:bootstrap-F-theta} for $4\le t\le T$ using Lemma~\ref{lem:nonlinear-decay}.

\subsection{\texorpdfstring{Estimates of $\norm{(u,\theta)(t)}{H^{\frac{8}{5}}}$, $\norm{\nabla_hu(t)}{H^{\frac{8}{5}}}$ and $\norm{\nabla_h\theta(t)}2$}{Sobolev decay and horizontal gradients}}

By \eqref{eq:decay-representation} and Lemma~\ref{lem:initial-semigroup},
\begin{align*}
 &\norm{(u,\theta)(t)}{H^{\frac{8}{5}}} \le C_0\eps(1+t)^{-\frac{1}{2}}+\int_0^t
         \norm{S_1(t-s)\mathcal N(s)}{H^{\frac{8}{5}}}\dd s+I_0,\\
 &\norm{\nabla_hu(t)}{H^{\frac{8}{5}}} \le C_0\eps(1+t)^{-1}+\int_0^t\norm{\nabla_h(S_1(t-s)\mathcal N(s))_u}{H^{\frac{8}{5}}}\dd s+I_1,\\
 &\norm{\nabla_h\theta(t)}2 \le C_0\eps(1+t)^{-1}+\int_0^t\norm{\nabla_h(S_1(t-s)\mathcal N(s))_\theta}2\dd s+I_1.
\end{align*}
Here
\[
 I_k=\sum_{j=1}^3\int_0^t
      \norm{\nabla_h^k S_0(t-s)\partial_j(u_ju,u_j\theta)(s)}{H^{\frac{8}{5}}}\dd s,
 \qquad k=0,1 .
\]
By \eqref{eq:complement-general} and \eqref{eq:complement-grad-general}, we get
\begin{align*}
 \norm{S_1(t-s)\mathcal N(s)}{H^{\frac{8}{5}}}
 &\le C(1+t-s)^{-\frac{1}{2}}\norm{\mathcal N(s)}{H^{\frac{13}{5}}},\\
 \norm{\nabla_h(S_1(t-s)\mathcal N(s))_u}{H^{\frac{8}{5}}}
 &\le C(1+t-s)^{-1}\norm{\mathcal N(s)}{H^{\frac{13}{5}}},\\
 \norm{\nabla_h(S_1(t-s)\mathcal N(s))_\theta}2
 &\le C(1+t-s)^{-1}\norm{\mathcal N(s)}{H^3}.
\end{align*}
For the derivative in $x_1$, when $t-s\ge1$, we have $|\xi_1|e^{-c(t-s)\xi_1^2}\le C(t-s)^{-\frac12}$ and $e^{-c(t-s)/\langle\xi\rangle^2}\le C(t-s)^{-\frac32}\langle\xi\rangle^3$. When $0\le t-s\le1$, we have $|\xi_1|\le\langle\xi\rangle$. Thus the first line of \eqref{eq:complement-multipliers} gives
\[
 \norm{\partial_1(S_1(t-s)\mathcal N(s))_\theta}2
 \le C(1+t-s)^{-2}\norm{\mathcal N(s)}{H^3}.
\]
Since $\frac{13}{5}<\frac{11}{4}$, using \eqref{eq:source-list} with $m=\frac{11}{4}$ and \eqref{decay second}, we obtain
\begin{align*}
 \int_0^t\norm{S_1(t-s)\mathcal N(s)}{H^{\frac{8}{5}}}\dd s
 \le CM^2\eps^2\int_0^t(1+t-s)^{-\frac{1}{2}}(1+s)^{-\frac{67}{64}}\dd s
 \le CM^2\eps^2(1+t)^{-\frac{1}{2}}.
\end{align*}
\begin{align*}
 \int_0^t\norm{\nabla_h(S_1(t-s)\mathcal N(s))_u}{H^{\frac{8}{5}}}\dd s
 \le CM^2\eps^2\int_0^t(1+t-s)^{-1}(1+s)^{-\frac{67}{64}}\dd s
 \le CM^2\eps^2(1+t)^{-1}.
\end{align*}
For the temperature, using \eqref{eq:source-list} with $m=3$ and \eqref{decay second}, we get
\begin{align*}
 &\int_0^t\norm{\nabla_h(S_1(t-s)\mathcal N(s))_\theta}2\dd s
 \le CM^2\eps^2\int_0^t(1+t-s)^{-1}(1+s)^{-1}\dd s
 \le CM^2\eps^2(1+t)^{-1}\log(e+t),\\
 &\int_0^t\norm{\partial_1(S_1(t-s)\mathcal N(s))_\theta}2\dd s
 \le CM^2\eps^2\int_0^t(1+t-s)^{-2}(1+s)^{-1}\dd s
 \le CM^2\eps^2(1+t)^{-1}.
\end{align*}
By \eqref{eq:low-L2-source}, \eqref{eq:mixed-horizontal-low}, \eqref{eq:mixed-vertical-mid-1} and \eqref{decay second},
\begin{equation}
\begin{split}\label{eq:decay-S0-horizontal-H8}
 I_k &\le CM^2\eps^2\int_0^t\Big[
       (1+t-s)^{-1-\frac{k}{2}}(1+s)^{-1}
      +(1+t-s)^{-\frac{k+1}{2}}(1+s)^{-\frac{7}{6}}\Big]\dd s\\
 &\le CM^2\eps^2
 \begin{cases}
 (1+t)^{-\frac{1}{2}}+(1+t)^{-1}\log(e+t),& k=0,\\
 (1+t)^{-1}+(1+t)^{-\frac{7}{6}}\log(e+t),& k=1
 \end{cases}\\
 &\le CM^2\eps^2(1+t)^{-\frac{k+1}{2}}.
\end{split}
\end{equation}
The initial and $S_0$ terms for $\partial_1\theta$ are controlled by the respective bounds for $\nabla_h\theta$. Combining the estimates and using $\log(e+t)\ge1$ gives
\begin{align}
 \norm{(u,\theta)(t)}{H^{\frac{8}{5}}}
 &\le (C_0\eps+C_1M^2\eps^2)(1+t)^{-\frac{1}{2}},\label{eq:decay-H85}\\
 \norm{\nabla_hu(t)}{H^{\frac{8}{5}}}
 &\le (C_0\eps+C_1M^2\eps^2)(1+t)^{-1},\label{eq:decay-hu-H85}\\
 \norm{\nabla_h\theta(t)}2
 &\le C\eps(1+t)^{-1}+CM^2\eps^2(1+t)^{-1}\log(e+t),\label{eq:decay-htheta-L2}\\
 \norm{\partial_1\theta(t)}2+[\log(e+t)]^{-1}\norm{\nabla_h\theta(t)}2
 &\le (C_0\eps+C_1M^2\eps^2)(1+t)^{-1}.\label{eq:decay-p1theta-L2}
\end{align}

\subsection{\texorpdfstring{Estimates of $\norm{u(t)}{H^3}$ and $\norm{\nabla_h u(t)}{H^3}$}{Third-order velocity estimates}}

By \eqref{eq:decay-representation} and Lemma~\ref{lem:initial-semigroup}, for $k=0,1$ we have
\begin{align*}
 \norm{\nabla_h^k u(t)}{H^3}
 &\le C_0\eps(1+t)^{-\frac{1}{3}-\frac{k}{2}}+\int_0^t\norm{\nabla_h^k(S_1(t-s)\mathcal N(s))_u}{H^3}\dd s\\
 &\quad+\sum_{j=1}^3\int_0^t\norm{\nabla_h^k S_0(t-s)\partial_j(u_ju,u_j\theta)(s)}{H^3}\dd s\\
 &\eqqcolon C_0\eps(1+t)^{-\frac{1}{3}-\frac{k}{2}}+J_1+J_2.
\end{align*}
For $t-s\ge1$, we deduce from \eqref{eq:Duhamel}, \eqref{eq:complement-grad-bounded}, \eqref{eq:complement-u3order-vertical}, \eqref{eq:mixed-vertical-top}, \eqref{eq:structured-Sobolev-products-1} and \eqref{eq:structured-Sobolev-products-2} that
\begin{align*}
 &\norm{(S_1(t-s)\mathcal N(s))_u}{H^3}\\
 \le{} &C(t-s)^{-\frac{1}{2}}\bigg[\sum_{j=1}^2\norm{(u_ju,u_j\theta)(s)}{H^3}+\norm{(u_3u,u_3\theta)(s)}{H^4}+\norm{(u_3u,u_3\theta)(s)}{L^1_{x_h}H^4_{x_3}}\bigg]\\
 \le{} &CM^2\eps^2(1+t-s)^{-\frac{1}{2}}
       \bigl[(1+s)^{-\frac{29}{24}}+(1+s)^{-\frac{17}{16}}+(1+s)^{-\frac{7}{8}}\bigr]\\
 \le{} &CM^2\eps^2(1+t-s)^{-\frac{1}{2}}(1+s)^{-\frac{7}{8}}.
\end{align*}
For $0\le t-s\le1$, \eqref{eq:complement-general} and \eqref{eq:source-list} with $m=3$ give
\begin{align*}
 \norm{(S_1(t-s)\mathcal N(s))_u}{H^3}
 &\le C\norm{\mathcal N(s)}{H^3}
 \le CM^2\eps^2(1+s)^{-1}
 \le CM^2\eps^2(1+t-s)^{-\frac{1}{2}}(1+s)^{-\frac{7}{8}}.
\end{align*}
If $k=0$, then we use \eqref{decay second} to conclude
\begin{align*}
 J_1 \le CM^2\eps^2\int_0^t(1+t-s)^{-\frac{1}{2}}(1+s)^{-\frac{7}{8}}\dd s\le CM^2\eps^2(1+t)^{-\frac{3}{8}}.
\end{align*}
If $k=1$, then \eqref{eq:complement-grad-bounded}, \eqref{eq:source-list} and \eqref{decay second-1} give
\begin{align*}
 J_1 \le CM^2\eps^2\int_0^t(t-s)^{-\frac{1}{2}}(1+s)^{-1}\dd s
 \le CM^2\eps^2(1+t)^{-\frac{1}{2}}\log(e+t).
\end{align*}
For $k=0,1$, we apply \eqref{eq:low-L2-source}, \eqref{eq:mixed-horizontal-high}, \eqref{eq:mixed-vertical-top} and \eqref{decay second} to obtain
\begin{align*}
 J_2 &\le CM^2\eps^2\bigg[
       \int_0^t(1+t-s)^{-1-\frac{k}{2}}(1+s)^{-\frac{17}{24}}\dd s
      +\int_0^t(1+t-s)^{-\frac{k+1}{2}}(1+s)^{-\frac{7}{8}}\dd s\bigg]\\
     &\le CM^2\eps^2
\begin{cases}
(1+t)^{-\frac{17}{24}}\log(e+t)+(1+t)^{-\frac{3}{8}},& k=0,\\
(1+t)^{-\frac{17}{24}}+(1+t)^{-\frac{7}{8}}\log(e+t),& k=1
\end{cases}.
\end{align*}
In summary, we conclude
\begin{align}
 \norm{u(t)}{H^3} &\le (C_0\eps+C_1M^2\eps^2)(1+t)^{-\frac{1}{3}},\label{eq:decay-u-H3}\\
 \norm{\nabla_hu(t)}{H^3}
 &\le (C_0\eps+C_1M^2\eps^2)(1+t)^{-\frac12}\log(e+t).\label{eq:decay-hu-H3}
\end{align}

\subsection{\texorpdfstring{Estimates of the weighted norms of $(u,\theta)$}{Weighted Fourier estimates of the velocity and temperature}}

By \eqref{eq:decay-representation} and Lemma~\ref{lem:initial-semigroup}, for $d=1,2$ we have
\begin{align*}
 &\norm{\langle\xi\rangle^d\widehat u(t)}1+\norm{\langle\xi\rangle^{d-1}\widehat\theta(t)}1\\
 \le{}&C_0\eps(1+t)^{-1+\frac{5(d-1)}{16}}
  +\int_0^t\Bigl(\norm{\langle\xi\rangle^d\widehat{(S_1(t-s)\mathcal N(s))_u}}1
       +\norm{\langle\xi\rangle^{d-1}\widehat{(S_1(t-s)\mathcal N(s))_\theta}}1\Bigr)\dd s\\
 &+C\sum_{j=1}^3\int_0^t\norm{\langle\xi\rangle^d\widehat{S_0(t-s)\partial_j(u_ju,u_j\theta)(s)}}1\dd s\\
 \eqqcolon{}&C_0\eps(1+t)^{-1+\frac{5(d-1)}{16}}+K_1+K_2.
\end{align*}
For $d=1$, taking $m=\frac{11}{4}$ in \eqref{eq:complement-F-theta}--\eqref{eq:complement-F-u2} and \eqref{eq:source-list}, we get by \eqref{decay second} that
\begin{align*}
 K_1 &\le C\int_0^t(1+t-s)^{-\frac{9}{8}}\norm{\mathcal N(s)}{H^{\frac{11}{4}}}\dd s \le CM^2\eps^2\int_0^t(1+t-s)^{-\frac{9}{8}}(1+s)^{-\frac{67}{64}}\dd s\\
 &\le CM^2\eps^2(1+t)^{-\frac{67}{64}}.
\end{align*}
Then \eqref{eq:low-pointwise-source} with $(k,d,m)=(0,1,\frac{8}{5})$, \eqref{eq:mixed-horizontal-low}, \eqref{eq:mixed-vertical-mid-1} and \eqref{decay second} give
\begin{align*}
 K_2
 &\le CM^2\eps^2\int_0^t
    \bigl[(1+t-s)^{-\frac{3}{2}}(1+s)^{-1}+(1+t-s)^{-1}(1+s)^{-\frac{7}{6}}\bigr]\dd s
 \le CM^2\eps^2(1+t)^{-1}.
\end{align*}
For $d=2$, we take $m=\frac{23}{8}$ in \eqref{eq:complement-F-theta}--\eqref{eq:complement-F-u2} and \eqref{eq:source-list}. Since $(t-s)^{-\frac{5}{16}}\le(t-s)^{-\frac{11}{16}}$ for $0<t-s\le1$, \eqref{decay second-1} gives
\begin{align*}
 K_1
 &\le C\int_0^t(t-s)^{-\frac{11}{16}}\norm{\mathcal N(s)}{H^{\frac{23}{8}}}\dd s
 \le CM^2\eps^2\int_0^t(t-s)^{-\frac{11}{16}}(1+s)^{-\frac{131}{128}}\dd s\\
 &\le CM^2\eps^2(1+t)^{-\frac{11}{16}}.
\end{align*}
Using \eqref{eq:low-pointwise-source} with $(k,d,m)=(0,2,3)$, \eqref{eq:mixed-horizontal-high}, \eqref{eq:mixed-vertical-top} and \eqref{decay second}, we obtain
\begin{align*}
 K_2
 &\le CM^2\eps^2\int_0^t
    \bigl[(1+t-s)^{-\frac{3}{2}}(1+s)^{-\frac{17}{24}}+(1+t-s)^{-1}(1+s)^{-\frac{7}{8}}\bigr]\dd s\\
 &\le CM^2\eps^2\bigl[(1+t)^{-\frac{17}{24}}+(1+t)^{-\frac{7}{8}}\log(e+t)\bigr]
 \le CM^2\eps^2(1+t)^{-\frac{17}{24}}.
\end{align*}
In summary, for $d=1$ and $d=2$, respectively, we have
\begin{align}
 \norm{\langle\xi\rangle\widehat u(t)}1+\norm{\widehat\theta(t)}1
 &\le C_0\eps(1+t)^{-1}+K_1+K_2
 \le (C_0\eps+C_1M^2\eps^2)(1+t)^{-1},\label{eq:decay-Fu1}\\
 \norm{\langle\xi\rangle^2\widehat u(t)}1+\norm{\langle\xi\rangle\widehat\theta(t)}1
 &\le C_0\eps(1+t)^{-\frac{11}{16}}+K_1+K_2
 \le (C_0\eps+C_1M^2\eps^2)(1+t)^{-\frac{11}{16}}.\label{eq:decay-Fu2}
\end{align}

For the horizontal gradient, \eqref{eq:decay-representation} and Lemma~\ref{lem:initial-semigroup} give
\begin{align*}
 \norm{|\xi_h|\widehat u(t)}1
 \le{} &C_0\eps(1+t)^{-\frac{9}{8}}+\int_0^t\norm{|\xi_h|\widehat{(S_1(t-s)\mathcal N(s))_u}}1\dd s\\
 &+\sum_{j=1}^3\int_0^t\norm{|\xi_h|\widehat{S_0(t-s)\partial_j(u_ju,u_j\theta)(s)}}1\dd s\\
 \eqqcolon &C_0\eps(1+t)^{-\frac{9}{8}}+L_1+L_2.
\end{align*}
By \eqref{eq:complement-F-hu} with $(d,m)=(0,\frac{7}{4})$ and \eqref{eq:source-list}, we use $1+s\ge\frac{1+t}{2}$ for $0<t-s\le1$ and \eqref{decay second} to get
\begin{align*}
 L_1
 &\le CM^2\eps^2\biggl[
 \int_0^t(1+t-s)^{-\frac{9}{8}}(1+s)^{-\frac{79}{64}}\dd s +(1+t)^{-\frac{79}{64}}\int_{t-1}^{t}(t-s)^{-\frac{3}{8}}\dd s\biggr]\\
 &\le CM^2\eps^2\bigl[(1+t)^{-\frac{9}{8}}+(1+t)^{-\frac{79}{64}}\bigr]
 \le CM^2\eps^2(1+t)^{-\frac{9}{8}}.
\end{align*}
By \eqref{eq:low-pointwise-source} with $(k,d,m)=(1,0,\frac{3}{5})$ and \eqref{eq:mixed-horizontal-low}, and by \eqref{eq:low-Fourier-source} and \eqref{eq:Fourier-horizontal-zero}, we have
\begin{align*}
 &\sum_{j=1}^2\norm{|\xi_h|\widehat{S_0(t-s)\partial_j(u_ju,u_j\theta)(s)}}1\\
 \le{} &CM^2\eps^2\min\bigl\{(1+t-s)^{-2}(1+s)^{-1},\ (1+t-s)^{-1}(1+s)^{-2}\bigr\}\\
 \le{} &CM^2\eps^2(1+t-s)^{-\frac{3}{2}}(1+s)^{-\frac{3}{2}}.
\end{align*}
For $j=3$, we use \eqref{eq:low-pointwise-source} with the same indices and \eqref{eq:mixed-vertical-mid-1}. Thus \eqref{decay second} gives
\begin{align*}
 L_2
 &\le CM^2\eps^2\int_0^t(1+t-s)^{-\frac{3}{2}}
        \bigl[(1+s)^{-\frac{3}{2}}+(1+s)^{-\frac{7}{6}}\bigr]\dd s\\
 &\le CM^2\eps^2\bigl[(1+t)^{-\frac{3}{2}}+(1+t)^{-\frac{7}{6}}\bigr]
 \le CM^2\eps^2(1+t)^{-\frac{7}{6}}.
\end{align*}
It follows that
\begin{align}
 \norm{|\xi_h|\widehat u(t)}1
 &\le C_0\eps(1+t)^{-\frac{9}{8}}+L_1+L_2
 \le (C_0\eps+C_1M^2\eps^2)(1+t)^{-\frac{9}{8}}.\label{eq:decay-Fhu}
\end{align}

\subsection{\texorpdfstring{Estimates of $\norm{u_3(t)}2$ and $\norm{\langle\xi\rangle^2\widehat u_3(t)}1$}{Decay estimates of the vertical velocity}}

By \eqref{eq:decay-representation} and Lemma~\ref{lem:initial-semigroup},
\begin{align*}
 \norm{u_3(t)}2
 \le{} &C_0\eps(1+t)^{-\frac{3}{4}}+\int_0^t\norm{(S_1(t-s)\mathcal N(s))_3}2\dd s\\
  &+\sum_{j=1}^3\int_0^t\norm{(S_0(t-s)\partial_j(u_ju,u_j\theta)(s))_3}2\dd s\\
 \eqqcolon{} &C_0\eps(1+t)^{-\frac{3}{4}}+P_1+P_2.
\end{align*}
By \eqref{eq:complement-u3-general} with $(s,\delta)=(0,0)$, \eqref{eq:source-list} with $m=0$ and \eqref{decay second},
\begin{align*}
 P_1
 &\le C\int_0^t(1+t-s)^{-1}\norm{\mathcal N(s)}2\dd s
 \le CM^2\eps^2\int_0^t(1+t-s)^{-1}(1+s)^{-\frac{25}{16}}\dd s
 \le CM^2\eps^2(1+t)^{-1}.
\end{align*}
Next, we deduce from \eqref{eq:low-third-source}, \eqref{eq:mixed-horizontal-low}, \eqref{eq:mixed-vertical-mid-1} and \eqref{decay second} that
\begin{align*}
 P_2
 &\le CM^2\eps^2\int_0^t\Bigl[
    \bigl((1+t-s)^{-\frac{5}{4}}+(1+t-s)^{-\frac{3}{2}}\bigr)(1+s)^{-1}
             +(1+t-s)^{-1}(1+s)^{-\frac{7}{6}}\Bigr]\dd s\\
 &\le CM^2\eps^2(1+t)^{-1}.
\end{align*}
Combining the bounds for $P_1$ and $P_2$ with the initial term gives
\begin{align}
 \norm{u_3(t)}2
 &\le C_0\eps(1+t)^{-\frac{3}{4}}+P_1+P_2
 \le (C_0\eps+C_1M^2\eps^2)(1+t)^{-\frac{3}{4}}.\label{eq:decay-u3}
\end{align}

For the weighted norm, \eqref{eq:decay-representation} and Lemma~\ref{lem:initial-semigroup} give
\begin{align*}
 \norm{\langle\xi\rangle^2\widehat u_3(t)}1
 \le{} &C_0\eps(1+t)^{-\frac{9}{8}}
     +\int_0^t\norm{\langle\xi\rangle^2\widehat{(S_1(t-s)\mathcal N(s))_3}}1\dd s\\
     &+\sum_{j=1}^3\int_0^t\norm{\langle\xi\rangle^2\widehat{(S_0(t-s)\partial_j(u_ju,u_j\theta)(s))_3}}1\dd s\\
 \eqqcolon{} &C_0\eps(1+t)^{-\frac{9}{8}}+R_1+R_2.
\end{align*}
By \eqref{eq:complement-F-third} with $(d,m)=(2,\frac{21}{8})$, \eqref{eq:source-list} and \eqref{decay second}, we have
\begin{align*}
 R_1
 &\le CM^2\eps^2\biggl[
 \int_0^t(1+t-s)^{-\frac{17}{16}}(1+s)^{-\frac{137}{128}}\dd s
 +(1+t)^{-\frac{137}{128}}\int_{t-1}^{t}(t-s)^{-\frac{7}{16}}\dd s\biggr]\\
 &\le CM^2\eps^2\bigl[(1+t)^{-\frac{17}{16}}+(1+t)^{-\frac{137}{128}}\bigr]
 \le CM^2\eps^2(1+t)^{-\frac{17}{16}}.
\end{align*}
For the horizontal terms in $R_2$, \eqref{eq:low-third-Fourier-source} and \eqref{eq:mixed-horizontal-low} give
\begin{align*}
 \sum_{j=1}^2\norm{\langle\xi\rangle^2\widehat{(S_0(t-s)\partial_j(u_ju,u_j\theta)(s))_3}}1
 &\le CM^2\eps^2(1+t-s)^{-2}\log(e+t-s)(1+s)^{-1}\\
 &\le CM^2\eps^2(1+t-s)^{-\frac{7}{4}}(1+s)^{-1}.
\end{align*}
On the support of $S_0$, we also have $|\xi_j|^2\langle\xi\rangle^2|\xi|^{-2}=|\xi_j|^2+|\xi_j|^2|\xi|^{-2}\le\rho+1$ for $j=1,2$. Thus \eqref{eq:low-multipliers} and \eqref{eq:Fourier-horizontal-one} imply
\begin{align*}
 \sum_{j=1}^2\norm{\langle\xi\rangle^2\widehat{(S_0(t-s)\partial_j(u_ju,u_j\theta)(s))_3}}1
 &\le C(1+t-s)^{-\frac{1}{2}}\sum_{j=1}^2\norm{\langle\xi\rangle\widehat{(u_ju,u_j\theta)(s)}}1\\
 &\le CM^2\eps^2(1+t-s)^{-\frac{1}{2}}(1+s)^{-\frac{27}{16}}.
\end{align*}
Taking the geometric mean of the two horizontal bounds and applying the vertical estimate in \eqref{eq:low-third-Fourier-source} with \eqref{eq:mixed-vertical-mid-1}, we get by \eqref{decay second} that
\begin{align*}
 R_2
 &\le CM^2\eps^2\int_0^t
       \bigl[(1+t-s)^{-\frac{9}{8}}(1+s)^{-\frac{43}{32}}+(1+t-s)^{-\frac{3}{2}}(1+s)^{-\frac{7}{6}}\bigr]\dd s\\
 &\le CM^2\eps^2\bigl[(1+t)^{-\frac{9}{8}}+(1+t)^{-\frac{7}{6}}\bigr]
 \le CM^2\eps^2(1+t)^{-\frac{9}{8}}.
\end{align*}
We therefore obtain
\begin{align}
 \norm{\langle\xi\rangle^2\widehat u_3(t)}1
 &\le C_0\eps(1+t)^{-\frac{9}{8}}+R_1+R_2
 \le (C_0\eps+C_1M^2\eps^2)(1+t)^{-\frac{17}{16}}.\label{eq:decay-Fu3}
\end{align}

\begin{remark}\label{rem1}
The small-time estimates and \eqref{eq:decay-H85}--\eqref{eq:decay-Fu3} give \eqref{eq:bootstrap-core}--\eqref{eq:bootstrap-F-theta} on $[0,T]$ with $C_0\eps+C_1M^2\eps^2$ in place of $M\eps$. In particular,
Fourier inversion in \eqref{eq:decay-Fu1}--\eqref{eq:decay-Fu3} gives the rates in \eqref{eq:main-point-u}--\eqref{eq:main-point-theta} with $C(\eps+M^2\eps^2)$ in place of $C\eps$.	
\end{remark}

\section{Energy Estimates}\label{sec:uniform-fourth}

We improve \eqref{eq:H4ener} on $[0,T]$ using the corrected energy $\mathcal E_4$ in \eqref{eq:nd-energy}, which is equivalent to $\norm{(u,\theta)}{H^4}^2$. The velocity--temperature cross term yields the dissipation $\norm{\nabla_h\theta}{H^2}^2$, and the weight $B$ controls the contribution of $\partial_3u_2$ to the fourth-order temperature commutator. To construct $B$, we first estimate $\partial_3u_2$.
Since $M\eps\le1$, the coefficient in \eqref{eq:decay-H85}--\eqref{eq:decay-Fu3} is at most $CM\eps$.

\subsection{\texorpdfstring{Estimates of $\partial_3u_2$}{Estimates of the vertical derivative of u2}}

By \eqref{eq:decay-representation}, we write
\begin{equation}\label{eq:shear-definition}
 \psi(t)=\bigl(\partial_3S_0(t)(u_0,\theta_0)\bigr)_2
      -\int_0^{\frac{t}{2}}\bigl(\partial_3^2S_0(t-s)(u_3u,u_3\theta)(s)\bigr)_2\dd s.
\end{equation}
By \eqref{eq:product-Hm} and \eqref{eq:low-multipliers}, $\psi(t)\in H^2(\R^3)$. Hence
\[
 \norm{\widehat \psi(t)}1\le\norm{\langle\xi\rangle^{-2}}2\norm{\psi(t)}{H^2}.
\]

\begin{lemma}\label{lem:shear-localization}
For $0\le t\le T$, we have
\begin{align}
 \norm{\psi(t)}{L^2_{x_1}L^\infty_{x_2,x_3}}&\le CM\eps(1+t)^{-\frac{3}{4}},\label{eq:shear-mixed}\\
 \norm{|\xi_3|^{\frac{1}{2}}\widehat \psi(t)}1
        +(1+t)^{\frac{1}{2}}\norm{\xi_2\widehat \psi(t)}1
 &\le CM\eps(1+t)^{-1},\label{eq:shear-Fourier}\\
 \norm{\partial_3u_2(t)-\psi(t)}\infty&\le CM\eps(1+t)^{-\frac{33}{32}}.\label{eq:shear-remainder}
\end{align}
\end{lemma}
\begin{proof}
Interpolating \eqref{eq:mixed-vertical-mid-1} and \eqref{eq:mixed-vertical-top}, we get
\begin{align}
 \norm{(u_3u,u_3\theta)}{L^1_{x_h}H^{\frac{16}{5}}_{x_3}}
 \le \norm{(u_3u,u_3\theta)}{L^1_{x_h}H^{\frac{13}{5}}_{x_3}}^{\frac{4}{7}}
      \norm{(u_3u,u_3\theta)}{L^1_{x_h}H^4_{x_3}}^{\frac{3}{7}}
 \le C(M\eps)^2(1+t)^{-\frac{25}{24}}.
 \label{eq:shear-vertical-product}
\end{align}
On the support of $S_0(\tau)$, $|\xi_h|^2\le\rho$, so
\[
 e^{-c\tau|\xi_h|^2}\le e^{c\rho}e^{-c(1+\tau)|\xi_h|^2},
 \qquad \tau\ge0.
\]
Let $0\le s\le t\le T$. Since $|\xi_3|^2\langle\xi_3\rangle^{-\frac{13}{5}}\in L^2(\R)$, \eqref{eq:partial-Fourier-bound}, \eqref{eq:low-multipliers} and Minkowski's inequality give
\begin{align*}
 \norm{\partial_3^2(S_0(t-s)f)_2}{L^2_{x_1}L^\infty_{x_2,x_3}}
 &\le C\int_{\R^2}\norm{\xi_3^2\widehat{(S_0(t-s)f)_2}(\cdot,\xi_2,\xi_3)}{L^2_{\xi_1}}\dd\xi_2\dd\xi_3\\
 &\le C\int_\R e^{-c(1+t-s)\xi_2^2}
        \bigg[\int_\R e^{-2c(1+t-s)\xi_1^2}
         \norm{\langle\xi_3\rangle^{\frac{13}{5}}\widehat f(\xi_h,\cdot)}{L^2_{\xi_3}}^2\dd\xi_1\bigg]^{\frac{1}{2}}\dd\xi_2\\
 &\le C(1+t-s)^{-\frac{3}{4}}\norm f{L^1_{x_h}H^{\frac{13}{5}}_{x_3}}.
\end{align*}
For the initial term, \eqref{eq:low-multipliers} and \eqref{eq:initial-Fourier-bound} give
\begin{align*}
 \norm{\partial_3(S_0(t)(u_0,\theta_0))_2}{L^2_{x_1}L^\infty_{x_2,x_3}}
 &\le C\eps\norm{e^{-c(1+t)\xi_1^2}}{L^2_{\xi_1}}
          \int_{\R^2}e^{-c(1+t)\xi_2^2}|\xi_3|\langle\xi_3\rangle^{-3}\dd\xi_2\dd\xi_3
 \le C\eps(1+t)^{-\frac{3}{4}}.
\end{align*}
Since $1+t-s\ge\frac{1+t}{2}$ for $0\le s\le\frac{t}{2}$,
\eqref{eq:mixed-vertical-mid-1} and \eqref{eq:shear-definition} give
\begin{align*}
 \norm{\psi(t)}{L^2_{x_1}L^\infty_{x_2,x_3}}
 &\le C\eps(1+t)^{-\frac{3}{4}}
     +C(M\eps)^2\int_0^{\frac{t}{2}}(1+t-s)^{-\frac{3}{4}}(1+s)^{-\frac{7}{6}}\dd s\\
 &\le C(1+t)^{-\frac{3}{4}}
         \bigg(\eps+(M\eps)^2\int_0^{\frac{t}{2}}(1+s)^{-\frac{7}{6}}\dd s\bigg)
 \le CM\eps(1+t)^{-\frac{3}{4}}.
\end{align*}
For \eqref{eq:shear-Fourier}, we use
$|\xi_3|(1+|\xi_3|^{\frac{1}{2}})\langle\xi_3\rangle^{-3}\in L^1(\R)$ and
$|\xi_3|^2(1+|\xi_3|^{\frac{1}{2}})\langle\xi_3\rangle^{-\frac{16}{5}}\in L^2(\R)$.
Using $1+t-s\ge\frac{1+t}{2}$ on the Duhamel integral in \eqref{eq:shear-definition},
we obtain from \eqref{eq:partial-Fourier-bound}, \eqref{eq:low-multipliers},
\eqref{eq:initial-Fourier-bound} and \eqref{eq:shear-vertical-product}
\begin{align*}
 &\norm{|\xi_3|^{\frac{1}{2}}\widehat \psi(t)}1+(1+t)^{\frac{1}{2}}\norm{\xi_2\widehat \psi(t)}1\\
 \le{} &C\int_{\R^2}\bigl(1+(1+t)^{\frac{1}{2}}|\xi_2|\bigr)e^{-c(1+t)|\xi_h|^2}\dd\xi_h
      \bigg(\eps+\int_0^{\frac{t}{2}}\norm{(u_3u,u_3\theta)(s)}{L^1_{x_h}H^{\frac{16}{5}}_{x_3}}\dd s\bigg)\\
 \le{} &C(1+t)^{-1}\bigg(\eps+(M\eps)^2\int_0^{\frac{t}{2}}(1+s)^{-\frac{25}{24}}\dd s\bigg)\\
 \le{} & CM\eps(1+t)^{-1}.
\end{align*}
Applying $\partial_3$ to the second velocity component of \eqref{eq:decay-representation} and subtracting $\psi$ gives
\begin{align*}
 \norm{\partial_3u_2(t)-\psi(t)}\infty
 &\le\bigg(\norm{(\partial_3S_1(t)(u_0,\theta_0))_2}\infty
	      +\int_0^t\norm{(\partial_3S_1(t-s)\mathcal N(s))_2}\infty\dd s\bigg)\\
 &\quad+\sum_{j=1}^2\int_0^t
          \norm{(\partial_3S_0(t-s)\partial_j(u_ju,u_j\theta)(s))_2}\infty\dd s\\
 &\quad+\int_{\frac{t}{2}}^t\norm{(\partial_3^2S_0(t-s)(u_3u,u_3\theta)(s))_2}\infty\dd s
 \eqqcolon I_1+I_2+I_3.
\end{align*}
For $I_1$, take $(d,m)=(1,4)$ for the initial term and $(d,m)=(1,\frac{11}{4})$ for the integral in \eqref{eq:complement-F-u1}--\eqref{eq:complement-F-u2}. By \eqref{eq:source-list} and \eqref{decay second} with $s$ and $t-s$ interchanged,
\begin{align*}
 I_1\le C\eps(1+t)^{-\frac{7}{4}}
     +C(M\eps)^2\int_0^t(1+t-s)^{-\frac{9}{8}}(1+s)^{-\frac{67}{64}}\dd s
 \le C\eps(1+t)^{-\frac{7}{4}}+C(M\eps)^2(1+t)^{-\frac{67}{64}}.
\end{align*}
For $I_2$, by \eqref{eq:low-pointwise-source} with $(k,d,m)=(0,1,\frac{8}{5})$, \eqref{eq:mixed-horizontal-low}, \eqref{eq:low-Fourier-source} with $(k,d)=(0,1)$ and \eqref{eq:Fourier-horizontal-one},
\begin{align*}
 &\sum_{j=1}^2\norm{(\partial_3S_0(t-s)\partial_j(u_ju,u_j\theta)(s))_2}\infty\\
 \le{} &C(M\eps)^2\min\bigl\{(1+t-s)^{-\frac{3}{2}}(1+s)^{-1},\
                                  (1+t-s)^{-\frac{1}{2}}(1+s)^{-\frac{27}{16}}\bigr\}\\
 \le{} &C(M\eps)^2(1+t-s)^{-\frac{7}{6}}(1+s)^{-\frac{59}{48}}.
\end{align*}
The last line uses powers $\frac{2}{3}$ and $\frac{1}{3}$ of the two bounds. Thus \eqref{decay second} gives
\begin{align*}
 I_2&\le C(M\eps)^2\int_0^t(1+t-s)^{-\frac{7}{6}}(1+s)^{-\frac{59}{48}}\dd s
 \le C(M\eps)^2(1+t)^{-\frac{7}{6}}.
\end{align*}
For $I_3$, we use the vertical estimate in \eqref{eq:low-pointwise-source} with $(k,d,m)=(0,1,\frac{8}{5})$ and \eqref{eq:mixed-vertical-mid-1} to obtain
\begin{align*}
 I_3&\le C(M\eps)^2\int_{\frac{t}{2}}^t (1+t-s)^{-1}(1+s)^{-\frac{7}{6}}\dd s\\
 &\le C(M\eps)^2(1+t)^{-\frac{7}{6}}\int_{\frac{t}{2}}^t(1+t-s)^{-1}\dd s
 \le C(M\eps)^2(1+t)^{-\frac{7}{6}}\log(e+t).
\end{align*}
Consequently,
\begin{align*}
 \norm{\partial_3u_2(t)-\psi(t)}\infty
 \le I_1+I_2+I_3
 &\le C\eps(1+t)^{-\frac{7}{4}}
    +C(M\eps)^2\bigl((1+t)^{-\frac{67}{64}}+(1+t)^{-\frac{7}{6}}\log(e+t)\bigr)\\
 &\le CM\eps(1+t)^{-\frac{33}{32}}.
\end{align*}
The proof is thus complete.
\end{proof}

\subsection{\texorpdfstring{Construction of the weight $B$}{Construction of the weight B}}\label{subsec:nd-weight}

Let $L,K\ge1$ be constants to be chosen later. We set
\begin{equation}\label{eq:nd-weight-definition}
\begin{aligned}
 h(t,x_1)=2L\int_0^t\bigg(\frac{1+t}{1+s}\bigg)^{\frac{1}{8}}
        e^{(t-s)\partial_1^2}\norm{\psi(s,x_1)}{L^\infty_{x_2,x_3}}\dd s,\quad
 B(t,x_1)=-\frac{1}{K}\log(1+Kh(t,x_1)).
\end{aligned}
\end{equation}
By \eqref{eq:shear-mixed}, the one-dimensional heat kernel estimates and \eqref{decay second-1}, for $j=0,1$ we have
\begin{align*}
 \norm{\partial_1^j h(t,x_1)}\infty
 &\le CL(1+t)^{\frac{1}{8}}\int_0^t(t-s)^{-\frac{1}{4}-\frac{j}{2}}(1+s)^{-\frac{1}{8}}\norm{\psi(s,x_1)}{L^2_{x_1}L^\infty_{x_2,x_3}}\dd s\\
 &\le CLM\eps(1+t)^{\frac{1}{8}}\int_0^t(t-s)^{-\frac{1}{4}-\frac{j}{2}}(1+s)^{-\frac{7}{8}}\dd s
 \le CLM\eps(1+t)^{-\frac{j}{2}}.
\end{align*}
Since $0\le -B\le h$ and $\partial_1B=-\frac{\partial_1h}{1+Kh}$, it follows that
\begin{equation}\label{eq:nd-weight-size}
 \norm B\infty+(1+t)^{\frac{1}{2}}\norm{\partial_1B}\infty\le CLM\eps,\qquad B(0)=0.
\end{equation}
Assume $CKLM\eps\le1$, so that $0\le Kh\le1$ by the bound for $h$. By \eqref{eq:nd-weight-definition},
\[
\partial_t h-\partial_1^2h=2L\norm{\psi}{L^\infty_{x_2,x_3}}+\frac{h}{8(1+t)},
\]
and thus
\begin{equation}\label{eq:nd-weight-heat}
\begin{split}
 -\partial_tB+\partial_1^2B
 &=\frac{2L\norm{\psi}{L^\infty_{x_2,x_3}}+\frac{h}{8(1+t)}}{1+Kh}+K|\partial_1B|^2\\
 &\ge L\norm{\psi}{L^\infty_{x_2,x_3}}+\frac{-B}{16(1+t)}+K|\partial_1B|^2.
\end{split}
\end{equation}
For $d=\nu,\kappa$, \eqref{eq:nd-weight-heat} and integration by parts give
\begin{equation}\label{eq:nd-weight-absorb}
\begin{split}
 &\int_{\R^3}(\partial_tB+d\partial_1^2B)|f|^2\dd x
       +\int_{\R^3}\bigg(L\norm{\psi}{L^\infty_{x_2,x_3}}+\frac{-B}{16(1+t)}\bigg)|f|^2\dd x\\
 \le &-K\int_{\R^3}|\partial_1B|^2|f|^2\dd x
        -2(1+d)\int_{\R^3}\partial_1B\, f\cdot\partial_1f\dd x
 \le\frac{(1+d)^2}{K}\norm{\partial_1 f}2^2.
\end{split}
\end{equation}

\subsection{\texorpdfstring{Estimate of $\mathcal E_4$}{Fourth-order energy estimate}}

Let $\xi_{23}=(\xi_2,\xi_3)$, $\Delta_{23}=\partial_2^2+\partial_3^2$ and $Q=\frac{(1-\partial_2^2)^{1/2}}{(1-\Delta_{23})^{1/2}}$. We also use $Q(\xi)$ to denote the symbol of $Q$. For $0<\gamma\le1$, define
\begin{align}
 \mathcal E_4(t)
 &=\norm{(u,\theta)}2^2+\norm{\partial_1^4(u,\theta)}2^2+\norm{\Delta_{23}^2(u,\theta)}2^2
     -\gamma\ip{\nabla u_3}{\nabla\theta}_{H^2}\notag\\
 &\quad+\int_{\R^3} B(t,x_1)\bigl(|Q^{\frac{1}{2}}\Delta_{23}^2u|^2+|Q^{\frac{1}{2}}\Delta_{23}^2\theta|^2\bigr)\dd x.
 \label{eq:nd-energy}
\end{align}
We assume $CLM\eps\le\frac12$, which gives $\norm B\infty\le\frac12$ by \eqref{eq:nd-weight-size}. Since $0<Q(\xi)\le1$,
\begin{align*}
 \left|\int_{\R^3}B\bigl(|Q^{\frac{1}{2}}\Delta_{23}^2u|^2
             +|Q^{\frac{1}{2}}\Delta_{23}^2\theta|^2\bigr)\dd x\right|
 \le \norm B\infty\norm{\Delta_{23}^2(u,\theta)}2^2
 \le \frac{1}{2}\norm{\Delta_{23}^2(u,\theta)}2^2.
\end{align*}
Also, $\gamma\left|\ip{\nabla u_3}{\nabla\theta}_{H^2}\right|\le
C\gamma\norm{(u,\theta)}{H^4}^2$. Since
$\frac{1}{27}\langle\xi\rangle^8\le1+\xi_1^8+|\xi_{23}|^8\le\langle\xi\rangle^8$, taking $\gamma$
sufficiently small gives
\begin{equation}\label{eq:uniform-energy-equivalence}
 c\norm{(u,\theta)}{H^4}^2\le\mathcal E_4(t)\le C\norm{(u,\theta)}{H^4}^2.
\end{equation}
Hence it suffices to estimate $\mathcal E_4$. Taking the $L^2$ inner products of \eqref{eq:system} and of its $\partial_1^4$ derivatives with the corresponding unknowns, and using $\diver u=0$ and integration by parts, we have
\begin{equation}\label{eq:uniform-x1-identity}
\begin{split}
 \frac{\dd}{\dd t}\big(\norm{(u,\theta)}2^2+\norm{\partial_1^4(u,\theta)}2^2\big)
 +2\nu\big(\norm{\nabla_hu}2^2+\norm{\nabla_h\partial_1^4u}2^2\big)
 +2\kappa\big(\norm{\partial_1\theta}2^2+\norm{\partial_1^5\theta}2^2\big)=J_1
\end{split}
\end{equation}
with
\[
J_1=-2\ip{[\partial_1^4,u\cdot\nabla]u}{\partial_1^4u}
         -2\ip{[\partial_1^4,u\cdot\nabla]\theta}{\partial_1^4\theta}.
\]
Using $\bigl(\Pp(\theta e_3)\bigr)_3=-\Delta_h(-\Delta)^{-1}\theta$ in \eqref{eq:system}, we get
\begin{equation}\label{eq:uniform-cross}
\begin{split}
-\gamma\frac{\dd}{\dd t}\ip{\nabla u_3}{\nabla\theta}_{H^2}+\gamma\norm{\nabla_h\theta}{H^2}^2=J_2
\end{split}
\end{equation}
with
\begin{align*}
J_2=&-\gamma\nu\ip{\nabla_h\Delta u_3}{\nabla_h\theta}_{H^2}
       -\gamma\kappa\ip{\partial_1\Delta u_3}{\partial_1\theta}_{H^2}+\gamma\norm{\nabla u_3}{H^2}^2\\
 &+\gamma\ip{\nabla(\Pp(u\cdot\nabla u))_3}{\nabla\theta}_{H^2}
        +\gamma\ip{\nabla u_3}{\nabla(u\cdot\nabla\theta)}_{H^2}.	
\end{align*}
Applying $\Delta_{23}^2$ to \eqref{eq:system}, we test the two equations with $2(1+BQ)\Delta_{23}^2u$ and $2(1+BQ)\Delta_{23}^2\theta$. As $[B,Q]=0$, the coupling and pressure terms satisfy
\begin{align*}
 \ip{\Delta_{23}^2\theta e_3}{(1+BQ)\Delta_{23}^2u}
       -\ip{\Delta_{23}^2u_3}{(1+BQ)\Delta_{23}^2\theta}&=0,\\
 -2\ip{\nabla\Delta_{23}^2p}{(1+BQ)\Delta_{23}^2u}
       &=2\ip{\Delta_{23}^2p}{(\partial_1B)Q\Delta_{23}^2u_1}.
\end{align*}
The time derivative and diffusion terms give
\begin{align*}
 &2\ip{\partial_t\Delta_{23}^2u}{(1+BQ)\Delta_{23}^2u}
   +2\ip{\partial_t\Delta_{23}^2\theta}{(1+BQ)\Delta_{23}^2\theta}\\
 ={}&\frac{\dd}{\dd t}\bigg[\norm{\Delta_{23}^2(u,\theta)}2^2+\int_{\R^3}B\bigl(|Q^{\frac{1}{2}}\Delta_{23}^2u|^2+|Q^{\frac{1}{2}}\Delta_{23}^2\theta|^2\bigr)\dd x\bigg]\\
    &-\int_{\R^3}(\partial_tB)\bigl(|Q^{\frac{1}{2}}\Delta_{23}^2u|^2+|Q^{\frac{1}{2}}\Delta_{23}^2\theta|^2\bigr)\dd x
 \end{align*}
 and
 \begin{align*}
 &2\nu\ip{\Delta_h\Delta_{23}^2u}{(1+BQ)\Delta_{23}^2u}
   +2\kappa\ip{\partial_1^2\Delta_{23}^2\theta}{(1+BQ)\Delta_{23}^2\theta}\\
 =&-2\nu\norm{\nabla_h\Delta_{23}^2u}2^2-2\kappa\norm{\partial_1\Delta_{23}^2\theta}2^2
  -2\int_{\R^3} B\bigl(\nu|\nabla_hQ^{\frac{1}{2}}\Delta_{23}^2u|^2+\kappa|\partial_1Q^{\frac{1}{2}}\Delta_{23}^2\theta|^2\bigr)\dd x\\
 &+\int_{\R^3}(\partial_1^2B)\bigl(\nu|Q^{\frac{1}{2}}\Delta_{23}^2u|^2+\kappa|Q^{\frac{1}{2}}\Delta_{23}^2\theta|^2\bigr)\dd x.
\end{align*}
Combining these equalities with \eqref{eq:uniform-x1-identity} and \eqref{eq:uniform-cross}, we obtain
\begin{equation} \label{eq:nd-identity}
\begin{split}
 &\frac{\dd}{\dd t}\mathcal E_4(t)
 +2\nu\bigl(\norm{\nabla_hu}2^2+\norm{\nabla_h\partial_1^4u}2^2+\norm{\nabla_h\Delta_{23}^2u}2^2\bigr)\\
 &+2\kappa\bigl(\norm{\partial_1\theta}2^2+\norm{\partial_1^5\theta}2^2+\norm{\partial_1\Delta_{23}^2\theta}2^2\bigr)
 +\gamma\norm{\nabla_h\theta}{H^2}^2\\
 ={}&J_1+J_2+2\ip{\Delta_{23}^2p}{(\partial_1B)Q\Delta_{23}^2u_1}\\
 &-2\ip{\Delta_{23}^2(u\cdot\nabla u)}{(1+BQ)\Delta_{23}^2u}-2\ip{\Delta_{23}^2(u\cdot\nabla\theta)}{(1+BQ)\Delta_{23}^2\theta}\\
 &-2\int_{\R^3}B\bigl(\nu|\nabla_hQ^{\frac{1}{2}}\Delta_{23}^2u|^2+\kappa|\partial_1Q^{\frac{1}{2}}\Delta_{23}^2\theta|^2\bigr)\dd x\\
 &+\int_{\R^3}\Big[(\partial_tB+\nu\partial_1^2B)|Q^{\frac{1}{2}}\Delta_{23}^2u|^2+(\partial_tB+\kappa\partial_1^2B)|Q^{\frac{1}{2}}\Delta_{23}^2\theta|^2\Big]\dd x\\
 \eqqcolon{} &J_1+J_2+J_3+J_4+J_5+J_6+J_7.
\end{split}
\end{equation}
For $J_1$ in \eqref{eq:uniform-x1-identity}, Leibniz's rule, H\"older's inequality and interpolation give
\begin{align*}
 \norm{[\partial_1^4,u\cdot\nabla]u}2+\norm{[\partial_1^4,u\cdot\nabla]\theta}2
 \le C\bigl(\norm{\partial_1 u}\infty\norm{(u,\theta)}{H^4}
                 +\norm{\partial_1u}{H^3}\norm{\nabla(u,\theta)}\infty\bigr).
\end{align*}
Thus we further deduce from \eqref{eq:H4ener}, \eqref{eq:decay-hu-H3}, \eqref{eq:decay-Fu1}, \eqref{eq:decay-Fu2} and \eqref{eq:decay-Fhu} that
\begin{equation}\label{eq:uniform-x1-bound}
\begin{split}
 |J_1| &\le C\norm{(u,\theta)}{H^4}
       \bigl(\norm{\partial_1u}\infty\norm{(u,\theta)}{H^4}+\norm{\partial_1u}{H^3}\norm{\nabla(u,\theta)}\infty\bigr)\\
 &\le C(M\eps)^3\bigl((1+t)^{-\frac{9}{8}}+(1+t)^{-\frac{19}{16}}\log(e+t)\bigr)
 \le C(M\eps)^3(1+t)^{-\frac{9}{8}}.
\end{split}
\end{equation}

For $J_2$ in \eqref{eq:uniform-cross}, by \eqref{eq:incompressibility}, \eqref{eq:interpolation-theta}, \eqref{eq:source-list} at $m=3$ and \eqref{eq:decay-u-H3}, we get
\begin{align}
 J_2 &\le C_{\nu,\kappa}\gamma\big(\norm{\nabla_hu}{H^2}^2
  +\norm{\nabla_hu}{H^4}\norm{\nabla_h\theta}{H^2}\big)
  +C\gamma\norm{\mathcal N}{H^3}\bigl(\norm\theta{H^3}+\norm{u_3}{H^3}\bigr)\notag\\
 &\le C_{\nu,\kappa}\gamma\norm{\nabla_hu}{H^4}^2
     +\frac{\gamma}{2}\norm{\nabla_h\theta}{H^2}^2+C\gamma(M\eps)^3(1+t)^{-\frac{29}{24}}.
 \label{eq:uniform-cross-bound}
\end{align}

For $J_3$, the divergence of \eqref{eq:system} yields $\Delta p=\partial_3\theta-\sum_{i,j=1}^3\partial_i\partial_j(u_i u_j)$.
Hence we deduce from \eqref{eq:product-Hm}, \eqref{eq:H4ener}, \eqref{eq:interpolation-theta} and \eqref{eq:decay-Fu1} that
\begin{align*}
 \norm{\Delta_{23}^2p}2
 &\le C\bigg(\norm{\theta}{H^3}+\sum_{i,j=1}^3\norm{u_i u_j}{H^4}\bigg)
 \le C\bigl(\norm{\theta}{H^3}+\norm u\infty\norm u{H^4}\bigr)\\
 &\le C\bigl(M\eps(1+t)^{-\frac{5}{24}}+(M\eps)^2(1+t)^{-1}\bigr)
 \le CM\eps(1+t)^{-\frac{5}{24}}.
\end{align*}
Recalling $\xi_{23}=(\xi_2,\xi_3)$, we have $|\xi_{23}|^4Q(\xi)\le\langle\xi\rangle^3(1+|\xi_2|)$. Hence by \eqref{eq:decay-u-H3} and \eqref{eq:decay-hu-H3},
\begin{align*}
 \norm{Q\Delta_{23}^2u_1}2
 &\le C\bigl(\norm u{H^3}+\norm{\partial_2u}{H^3}\bigr)
 \le CM\eps\bigl((1+t)^{-\frac{1}{3}}+(1+t)^{-\frac{1}{2}}\log(e+t)\bigr)
 \le CM\eps(1+t)^{-\frac{1}{3}}.
\end{align*}
Thus \eqref{eq:nd-weight-size} gives
\begin{align}
 |J_3|&\le 2\norm{\partial_1B}\infty\norm{\Delta_{23}^2p}2\norm{Q\Delta_{23}^2u_1}2
 \le C_L(M\eps)^3(1+t)^{-\frac{1}{2}-\frac{5}{24}-\frac{1}{3}}
 =C_L(M\eps)^3(1+t)^{-\frac{25}{24}}.
 \label{eq:uniform-pressure}
\end{align}

For $J_6$, since $0<Q\le1$, by \eqref{eq:nd-weight-size} we have
\begin{align}
 0\le J_6
 \le 2\norm B\infty\bigl(\nu\norm{\nabla_h\Delta_{23}^2u}2^2
                         +\kappa\norm{\partial_1\Delta_{23}^2\theta}2^2\bigr)
 \le CLM\eps\bigl(\nu\norm{\nabla_hu}{H^4}^2+\kappa\norm{\partial_1\theta}{H^4}^2\bigr).
 \label{eq:uniform-diffusion}
\end{align}

For $J_7$, applying \eqref{eq:nd-weight-absorb} to $f=Q^{\frac{1}{2}}\Delta_{23}^2u$ with $d=\nu$ and to $f=Q^{\frac{1}{2}}\Delta_{23}^2\theta$ with $d=\kappa$, we obtain
\begin{equation}\label{eq:uniform-weight-bound}
\begin{split}
 &J_7+\int_{\R^3}\bigg(L\norm{\psi}{L^\infty_{x_2,x_3}}+\frac{-B}{16(1+t)}\bigg)
          \bigl(|Q^{\frac{1}{2}}\Delta_{23}^2u|^2+|Q^{\frac{1}{2}}\Delta_{23}^2\theta|^2\bigr)\dd x\\
 \le{} &\frac{(1+\nu)^2}{K}\norm{\partial_1Q^{\frac{1}{2}}\Delta_{23}^2u}2^2
     +\frac{(1+\kappa)^2}{K}\norm{\partial_1Q^{\frac{1}{2}}\Delta_{23}^2\theta}2^2\\
 \le{} &\frac{C_{\nu,\kappa}}{K}\bigl(\nu\norm{\nabla_hu}{H^4}^2 + \kappa\norm{\partial_1\theta}{H^4}^2\bigr).
\end{split}
\end{equation}

For $J_4+J_5$, it follows from $\diver u=0$ and $[u\cdot\nabla,BQ]=u_1(\partial_1B)Q-B[Q,u\cdot\nabla]$ that
\begin{equation}\label{eq:uniform-transport}
\begin{split}
 J_4+J_5
 &=\ip{\Delta_{23}^2u}{u_1(\partial_1B)Q\Delta_{23}^2u}
       +\ip{\Delta_{23}^2\theta}{u_1(\partial_1B)Q\Delta_{23}^2\theta}\\
 &\quad-\ip{\Delta_{23}^2u}{B[Q,u\cdot\nabla]\Delta_{23}^2u}
          -\ip{\Delta_{23}^2\theta}{B[Q,u\cdot\nabla]\Delta_{23}^2\theta}\\
 &\quad-2\ip{[\Delta_{23}^2,u\cdot\nabla]u}{(1+BQ)\Delta_{23}^2u}
          -2\ip{[\Delta_{23}^2,u\cdot\nabla]\theta}{(1+BQ)\Delta_{23}^2\theta}.
\end{split}
\end{equation}
By $0<Q(\xi)\le1$, \eqref{eq:H4ener}, \eqref{eq:decay-Fu1} and \eqref{eq:nd-weight-size}, the terms in the first line of \eqref{eq:uniform-transport} satisfy
\begin{equation}\label{eq:uniform-transport-Bx}
\begin{split}
 \left|\ip{\Delta_{23}^2u}{u_1(\partial_1B)Q\Delta_{23}^2u}
       +\ip{\Delta_{23}^2\theta}{u_1(\partial_1B)Q\Delta_{23}^2\theta}\right|
 &\le \norm{u_1}\infty\norm{\partial_1B}\infty\norm{\Delta_{23}^2(u,\theta)}2^2\\
 &\le C_L(M\eps)^4(1+t)^{-\frac{3}{2}}.
\end{split}
\end{equation}
For the terms with $[Q,u_1\partial_1]=[Q,u_1]\partial_1$ in the second line, \eqref{eq:decay-Fu1}, \eqref{eq:H4ener} and \eqref{eq:nd-weight-size} give, for $\eta>0$,
\begin{align*}
 \left|\ip{\Delta_{23}^2u}{B[Q,u_1]\partial_1\Delta_{23}^2u}
       +\ip{\Delta_{23}^2\theta}{B[Q,u_1]\partial_1\Delta_{23}^2\theta}\right|
 \le 2\norm B\infty\norm{u_1}\infty
       \norm{\Delta_{23}^2(u,\theta)}2\norm{\partial_1\Delta_{23}^2(u,\theta)}2\\
 \le \eta\bigl(\norm{\partial_1u}{H^4}^2+\norm{\partial_1\theta}{H^4}^2\bigr)
                 +C_{\eta,L}(M\eps)^6(1+t)^{-2}.
\end{align*}
For $j=2,3$, we write
\begin{equation}\label{eq:uniform-Q}
 [Q,u_j\partial_j]=[(1-\partial_2^2)^{\frac12},u_j]\frac{\partial_j}{(1-\Delta_{23})^{\frac12}}
            -Q[(1-\Delta_{23})^{\frac12},u_j]\frac{\partial_j}{(1-\Delta_{23})^{\frac12}}.
\end{equation}
Since $|\langle\xi_2\rangle-\langle\zeta_2\rangle|\le|\xi_2-\zeta_2|$ and $|\langle\xi_{23}\rangle-\langle\zeta_{23}\rangle|\le|\xi_{23}-\zeta_{23}|$, Young's inequality for convolution gives
\begin{equation}\label{eq:uniform-Q-operator}
 \norm{[(1-\partial_2^2)^{\frac12},u_j]}{L^2\to L^2}\le C\norm{\xi_2\widehat u_j}1,\qquad
 \norm{[(1-\Delta_{23})^{\frac12},u_j]}{L^2\to L^2}\le C\norm{|\xi_{23}|\widehat u_j}1.
\end{equation}
By $\xi_{23}=(\xi_2,\xi_3)$, \eqref{eq:incompressibility} and \eqref{eq:uniform-Q-operator},
\begin{align*}
 &\sum_{j=2}^3\normmm{[(1-\partial_2^2)^{\frac12},u_j]\frac{\partial_j}{(1-\Delta_{23})^{\frac12}}}{L^2\to L^2}
  +\normmm{Q[(1-\Delta_{23})^{\frac12},u_3]\frac{\partial_3}{(1-\Delta_{23})^{\frac12}}}{L^2\to L^2}\\
 \le~ &C\bigl(\norm{\xi_2\widehat u}1+\norm{|\xi_{23}|\widehat u_3}1\bigr)\\
 \le~ &C\norm{|\xi_h|\widehat u}1\le CM\eps(1+t)^{-\frac{9}{8}},
\end{align*}
where the last step follows from \eqref{eq:decay-Fhu}. With \eqref{eq:H4ener} and \eqref{eq:nd-weight-size} we get
\[
 CM\eps(1+t)^{-\frac{9}{8}}\norm B\infty\norm{\Delta_{23}^2(u,\theta)}2^2
 \le C_L(M\eps)^4(1+t)^{-\frac{9}{8}}.
\]
For the second term of \eqref{eq:uniform-Q} with $j=2$, we use that $\sqrt{-B}$ commutes with the multipliers and $\frac{|\xi_2|}{\langle\xi_{23}\rangle}\le Q(\xi)\le Q(\xi)^{\frac{1}{2}}\le 1$. Hence recalling $\xi_{23}=(\xi_2,\xi_3)$, we deduce from \eqref{eq:decay-Fu1} and \eqref{eq:uniform-Q-operator} that
\begin{align*}
 &\left|\ip{\Delta_{23}^2u}{BQ[(1-\Delta_{23})^{\frac12},u_2]\frac{\partial_2}{(1-\Delta_{23})^{\frac12}}\Delta_{23}^2u}\right|\\
 \le &C\norm{\sqrt{-B}Q^{\frac{1}{2}}\Delta_{23}^2u}2\normmm{[(1-\Delta_{23})^{\frac12},u_2]\sqrt{-B}\frac{\partial_2}{(1-\Delta_{23})^{\frac12}}\Delta_{23}^2u}2\\
 \le &C\norm{|\xi_{23}|\widehat u_2}1\norm{\sqrt{-B}Q^{\frac{1}{2}}\Delta_{23}^2u}2^2 \\
 \le &\frac{CM\eps}{1+t}\int_{\R^3}(-B)|Q^{\frac{1}{2}}\Delta_{23}^2u|^2\dd x .
\end{align*}
Similarly, we have
\[
\left|\ip{\Delta_{23}^2\theta}{BQ[(1-\Delta_{23})^{\frac12},u_2]\frac{\partial_2}{(1-\Delta_{23})^{\frac12}}\Delta_{23}^2\theta}\right| \le \frac{CM\eps}{1+t}\int_{\R^3}(-B)
                 |Q^{\frac{1}{2}}\Delta_{23}^2\theta|^2\dd x.
\]
Combining these estimates yields
\begin{equation}
\begin{split}\label{eq:uniform-Q-bound}
 &\big|\ip{\Delta_{23}^2u}{B[Q,u\cdot\nabla]\Delta_{23}^2u}
            +\ip{\Delta_{23}^2\theta}{B[Q,u\cdot\nabla]\Delta_{23}^2\theta}\big|\\
 \le~ &\eta\bigl(\norm{\partial_1u}{H^4}^2+\norm{\partial_1\theta}{H^4}^2\bigr)+\frac{CM\eps}{1+t}\int_{\R^3}(-B)
                   \bigl(|Q^{\frac{1}{2}}\Delta_{23}^2u|^2+|Q^{\frac{1}{2}}\Delta_{23}^2\theta|^2\bigr)\dd x\\
 &+C_{\eta,L}(M\eps)^4(1+t)^{-\frac{9}{8}}.
\end{split}
\end{equation}
In the last line of \eqref{eq:uniform-transport}, for the velocity term and the vertical transport of $\theta$, we get, via \eqref{eq:incompressibility}, \eqref{eq:horizontal-commutator-general} and \eqref{eq:vertical-commutator-general}, that
\begin{equation}
\begin{split}\label{eq:uniform-regular-transverse}
 &\norm{[\Delta_{23}^2,u\cdot\nabla]u}2+\norm{[\Delta_{23}^2,u_3\partial_3]\theta}2\\
 \le~ &C\bigl(\norm{\nabla u}\infty\norm{\nabla_hu}{H^3}
       +\norm u{H^4}\norm{\nabla_hu}\infty
       +\norm{\nabla u_3}\infty\norm{(u,\theta)}{H^4}
       +\norm{\nabla_hu}{H^3}\norm{\partial_3(u,\theta)}\infty\bigr)\\
 \le~ &C(M\eps)^2\bigl((1+t)^{-\frac{19}{16}}\log(e+t)+(1+t)^{-\frac{9}{8}}+(1+t)^{-\frac{17}{16}}\bigr)\\
 \le~ &C(M\eps)^2(1+t)^{-\frac{17}{16}}.
\end{split}
\end{equation}
Here we used \eqref{eq:H4ener}, \eqref{eq:decay-hu-H3} and \eqref{eq:decay-Fu1}--\eqref{eq:decay-Fu3} in the last inequality.
For the horizontal transport of $\theta$, we write, for $j=1,2$,
\begin{equation}
\begin{split}\label{eq:uniform-Leibniz}
 [\Delta_{23}^2,u_j\partial_j]\theta
 &=4\sum_{i=2}^3(\partial_i u_j)\partial_i\partial_j\Delta_{23}\theta
       +2(\Delta_{23}u_j)\partial_j\Delta_{23}\theta\\
 &\quad+4\sum_{i,k=2}^3(\partial_i\partial_k u_j)\partial_i\partial_k\partial_j\theta
       +4\sum_{i=2}^3(\partial_i\Delta_{23}u_j)\partial_i\partial_j\theta
       +(\Delta_{23}^2u_j)\partial_j\theta .
\end{split}
\end{equation}
For the terms with three derivatives on $u_j$, apply \eqref{eq:mixed-interpolation} to $\nabla^2u_j$ and $\partial_j\theta$, respectively. By H\"older's and Young's inequalities,
\begin{align*}
 \norm{(\partial_i\Delta_{23}u_j)\partial_i\partial_j\theta}2
 &\le C\norm{\nabla^3u_j}{L^{16}_{x_h}L^4_{x_3}}\norm{\nabla\partial_j\theta}{L^{\frac{16}{7}}_{x_h}L^4_{x_3}}\\
 &\le C\bigl(\norm{\nabla^2u}\infty\norm{\partial_j\theta}{H^2}\bigr)^{\frac{1}{2}}
     \bigg[\sum_{|\alpha|=4}\norm{\partial^\alpha u}{L^8_{x_h}L^2_{x_3}}\norm{\partial_j\theta}{L^{\frac{8}{3}}_{x_h}L^\infty_{x_3}}\bigg]^{\frac{1}{2}}\\
 &\le C\norm{\nabla^2u}\infty\norm{\partial_j\theta}{H^2}
       +C\sum_{|\alpha|=4}\norm{\partial^\alpha u}{L^8_{x_h}L^2_{x_3}}\norm{\partial_j\theta}{L^{\frac{8}{3}}_{x_h}L^\infty_{x_3}}.
\end{align*}
For the terms with two or four derivatives on $u_j$, H\"older's inequality gives
\begin{align*}
 &\norm{(\Delta_{23}u_j)\partial_j\Delta_{23}\theta}2
     +\sum_{i,k=2}^3\norm{(\partial_i\partial_k u_j)\partial_i\partial_k\partial_j\theta}2
 \le C\norm{\nabla^2u}\infty\norm{\partial_j\theta}{H^2},\\
 &\norm{(\Delta_{23}^2u_j)\partial_j\theta}2
 \le C\sum_{|\alpha|=4}\norm{\partial^\alpha u}{L^8_{x_h}L^2_{x_3}}
         \norm{\partial_j\theta}{L^{\frac83}_{x_h}L^\infty_{x_3}}.
\end{align*}
By \eqref{eq:H4ener} and \eqref{eq:decay-htheta-L2},
\[
 \norm{\nabla_h\theta}{H^1}
 \le \norm{\nabla_h\theta}2^{\frac{2}{3}}\norm{\nabla_h\theta}{H^3}^{\frac{1}{3}}
 \le \norm{\nabla_h\theta}2^{\frac{2}{3}}\norm{\theta}{H^4}^{\frac{1}{3}}
 \le CM\eps(1+t)^{-\frac23}[\log(e+t)]^{\frac23}.
\]
Combining this with the one-dimensional Sobolev inequality, \eqref{eq:decay-htheta-L2} and \eqref{eq:decay-Fu2}, we obtain
\begin{equation}\label{eq:mixed-theta-decay}
\begin{split}
 \norm{\nabla_h\theta}{L^{\frac{8}{3}}_{x_h}L^\infty_{x_3}}
 &\le \norm{\nabla_h\theta}{L^2_{x_h}L^\infty_{x_3}}^{\frac{3}{4}}\norm{\nabla_h\theta}\infty^{\frac{1}{4}}
 \le C\norm{\nabla_h\theta}2^{\frac{3}{8}}\norm{\nabla_h\theta}{H^1}^{\frac{3}{8}}
          \norm{\langle\xi\rangle\widehat\theta}1^{\frac{1}{4}}\\
 &\le CM\eps(1+t)^{-\frac{51}{64}}[\log(e+t)]^{\frac58}
 \le CM\eps(1+t)^{-\frac{23}{32}}.
\end{split}
\end{equation}
Using $0<Q(\xi)\le1$, $\norm B\infty\le\frac12$, \eqref{eq:horizontal-GN}, \eqref{eq:H4ener}, \eqref{eq:decay-Fu2} and \eqref{eq:mixed-theta-decay}, we obtain
\begin{equation}
\begin{split}\label{eq:uniform-shifted-product}
 &\sum_{j=1}^2\bigg|
   \ip{[\Delta_{23}^2,u_j\partial_j]\theta}
      {(1+BQ)\Delta_{23}^2\theta}-4\sum_{i=2}^3\ip{(\partial_i u_j)\partial_i\partial_j\Delta_{23}\theta}{(1+BQ)\Delta_{23}^2\theta}\bigg|\\
 \le~&C\norm{\theta}{H^4}\biggl[\norm{\nabla^2u}\infty\norm{\nabla_h\theta}{H^2}
       +\norm u{H^4}^{\frac{1}{4}}\norm{\nabla_hu}{H^4}^{\frac{3}{4}}
                               \norm{\nabla_h\theta}{L^{\frac{8}{3}}_{x_h}L^\infty_{x_3}}\biggr]\\
 \le~&\eta\bigl(\norm{\nabla_h\theta}{H^2}^2+\norm{\nabla_hu}{H^4}^2\bigr)
       +C_\eta\norm{\nabla^2u}\infty^2\norm{\theta}{H^4}^2
       +C_\eta\norm{\nabla_h\theta}{L^{\frac{8}{3}}_{x_h}L^\infty_{x_3}}^{\frac{8}{5}}\norm{(u,\theta)}{H^4}^2\\
 \le~&\eta\bigl(\norm{\nabla_h\theta}{H^2}^2+\norm{\nabla_hu}{H^4}^2\bigr)
       +C_\eta(M\eps)^4(1+t)^{-\frac{11}{8}}+C_\eta(M\eps)^{\frac{18}{5}}(1+t)^{-\frac{23}{20}}.
\end{split}
\end{equation}
For the first sum in \eqref{eq:uniform-Leibniz}, by \eqref{eq:H4ener}, \eqref{eq:decay-Fu1} and \eqref{eq:decay-Fhu}, we have
\begin{equation}\label{eq:uniform-first-transverse}
\begin{split}
 \sum_{i=2}^3\left|\ip{(\partial_i u_1)\partial_i\partial_1\Delta_{23}\theta}
                                {(1+BQ)\Delta_{23}^2\theta}\right|
 &\le C\norm{\nabla u}\infty\norm{\partial_1\theta}{H^3}\norm{\theta}{H^4}\\
 &\le\eta\norm{\partial_1\theta}{H^4}^2+C_\eta(M\eps)^4(1+t)^{-2},\\
 \left|\ip{(\partial_2u_2)\partial_2^2\Delta_{23}\theta}{(1+BQ)\Delta_{23}^2\theta}\right|
 &\le C\norm{\partial_2u_2}\infty\norm{\theta}{H^4}^2
 \le C(M\eps)^3(1+t)^{-\frac{9}{8}}.
\end{split}
\end{equation}
To treat the term with $\partial_3u_2$, we write
\begin{align*}
 (\partial_3u_2)\partial_3\partial_2\Delta_{23}\theta
 &=-\psi\frac{\partial_3\partial_2}{1-\Delta_{23}}\Delta_{23}^2\theta
   -(\partial_3u_2-\psi)\frac{\partial_3\partial_2}{1-\Delta_{23}}\Delta_{23}^2\theta
   +(\partial_3u_2)\frac{\partial_3\partial_2}{1-\Delta_{23}}\Delta_{23}\theta .
\end{align*}
By virtue of \eqref{eq:H4ener}, \eqref{eq:interpolation-theta}, \eqref{eq:decay-Fu1} and \eqref{eq:shear-remainder}, we obtain
\begin{align*}
 &\left|\ip{(\partial_3u_2-\psi)\frac{\partial_3\partial_2}{1-\Delta_{23}}\Delta_{23}^2\theta}
                   {(1+BQ)\Delta_{23}^2\theta}\right|
  +\left|\ip{(\partial_3u_2)\frac{\partial_3\partial_2}{1-\Delta_{23}}\Delta_{23}\theta}
                   {(1+BQ)\Delta_{23}^2\theta}\right|\\
 \le~ &C\norm{\partial_3u_2-\psi}\infty\norm{\theta}{H^4}^2
                 +C\norm{\partial_3u_2}\infty\norm{\theta}{H^2}\norm{\theta}{H^4}\\
 \le~ &C(M\eps)^3\bigl((1+t)^{-\frac{33}{32}}+(1+t)^{-1-\frac{5}{12}}\bigr).
\end{align*}
For the first term, since 
\[
-\frac{\partial_3\partial_2}{1-\Delta_{23}}
 = Q^{\frac{1}{2}}\frac{-\partial_3\partial_2}{(1-\partial_2^2)^{\frac12}(1-\Delta_{23})^{\frac12}}Q^{\frac{1}{2}},
\]
we have
\begin{align*}
 \ip{\psi\frac{-\partial_3\partial_2}{1-\Delta_{23}}\Delta_{23}^2\theta}{(1+BQ)\Delta_{23}^2\theta}
 =\ip{\frac{-\partial_3\partial_2}{(1-\partial_2^2)^{\frac12}(1-\Delta_{23})^{\frac12}}Q^{\frac{1}{2}}\Delta_{23}^2\theta}
                  {\psi(1+BQ)Q^{\frac{1}{2}}\Delta_{23}^2\theta}\\
 +\ip{\frac{-\partial_3\partial_2}{(1-\partial_2^2)^{\frac12}(1-\Delta_{23})^{\frac12}}Q^{\frac{1}{2}}\Delta_{23}^2\theta}{[Q^{\frac{1}{2}},\psi](1+BQ)\Delta_{23}^2\theta}.
\end{align*}
Since $|\psi|\le\norm{\psi}{L^\infty_{x_2,x_3}}$ and this norm depends only on $(t,x_1)$, its square root commutes with the Fourier multipliers in $x_2,x_3$. Hence
\begin{align*}
 &\left|\ip{\frac{-\partial_3\partial_2}{(1-\partial_2^2)^{\frac12}(1-\Delta_{23})^{\frac12}}Q^{\frac{1}{2}}\Delta_{23}^2\theta}
              {\psi(1+BQ)Q^{\frac{1}{2}}\Delta_{23}^2\theta}\right|
 \le (1+\norm B\infty)\int_{\R^3} \norm{\psi}{L^\infty_{x_2,x_3}}|Q^{\frac{1}{2}}\Delta_{23}^2\theta|^2\dd x.
\end{align*}
Using $0<Q\le1$, $|\partial_{\zeta_2}Q^{\frac{1}{2}}|\le C$ and $|\partial_{\zeta_3}Q^{\frac{1}{2}}|\le C\langle\zeta_{23}\rangle^{-1}$, we obtain
\begin{align*}
 |Q^{\frac{1}{2}}(\zeta+\ell)-Q^{\frac{1}{2}}(\zeta)|
 \le C|\ell_2|+C\min\bigl\{1,|\ell_3|\langle\zeta_{23}\rangle^{-1}\bigr\}
 \le C|\ell_2|+C|\ell_3|^{\frac{1}{2}}\langle\zeta_{23}\rangle^{-\frac{1}{2}}.
\end{align*}
Set $f=(1+BQ)\Delta_{23}^2\theta$. We have
\begin{align*}
 |\widehat{[Q^{\frac{1}{2}},\psi]f}(\xi)|
 &\le \frac{1}{(2\pi)^{\frac{3}{2}}}\int_{\R^3}\big|
   \bigl(Q^{\frac{1}{2}}(\xi)-Q^{\frac{1}{2}}(\zeta)\bigr)
   \widehat \psi(\xi-\zeta)\widehat f(\zeta)\big|\dd\zeta \\
 &\le C\int_{\R^3}|\xi_2-\zeta_2|\,|\widehat \psi(\xi-\zeta)|
              |\widehat f(\zeta)|\dd\zeta
  +C\int_{\R^3}|\xi_3-\zeta_3|^{\frac{1}{2}}|\widehat \psi(\xi-\zeta)|
              \langle\zeta_{23}\rangle^{-\frac{1}{2}}|\widehat f(\zeta)|\dd\zeta .
\end{align*}
Hence Young's inequality and Plancherel's identity yield
\[
 \norm{[Q^{\frac{1}{2}},\psi]f}2
 \le C\norm{\xi_2\widehat \psi}1\norm f2
     +C\norm{|\xi_3|^{\frac{1}{2}}\widehat \psi}1
         \norm{(1-\Delta_{23})^{-\frac14}f}2 .
\]
Since $B=B(t,x_1)$, it commutes with $(1-\Delta_{23})^{-\frac14}$, as does $Q$.
Using $\xi_{23}=(\xi_2,\xi_3)$, $|Q(\xi)|\le1$ and $\norm B\infty\le\frac{1}{2}$, we obtain 
\begin{align*}
 \norm f2
 &\le (1+\norm B\infty)\norm{\Delta_{23}^2\theta}2
 \le C\norm{\theta}{H^4},\\
 \norm{(1-\Delta_{23})^{-\frac14}f}2
 &=\norm{(1+BQ)(1-\Delta_{23})^{-\frac14}\Delta_{23}^2\theta}2
 \le C\norm{|\xi_{23}|^4\langle\xi_{23}\rangle^{-\frac{1}{2}}\widehat\theta}2
 \le C\norm{\theta}{H^{\frac{7}{2}}}.
\end{align*}
Together with \eqref{eq:H4ener}, \eqref{eq:interpolation-theta} and  \eqref{eq:shear-Fourier}, these bounds give
\begin{align*}
 \norm{[Q^{\frac{1}{2}},\psi](1+BQ)\Delta_{23}^2\theta}2
 &\le C\norm{\xi_2\widehat \psi}1\norm{\theta}{H^4}
            +C\norm{|\xi_3|^{\frac{1}{2}}\widehat \psi}1\norm{\theta}{H^{\frac{7}{2}}}\\
 &\le C(M\eps)^2\bigl((1+t)^{-\frac{3}{2}}+(1+t)^{-1-\frac{5}{48}}\bigr).
\end{align*}
Combining these bounds and using $\norm B\infty\le CLM\eps\le\frac{1}{2}$, we obtain
\begin{equation}\label{eq:nd-shear-control}
\begin{split}
 &8\left|\ip{(\partial_3u_2)\partial_3\partial_2\Delta_{23}\theta}{(1+BQ)\Delta_{23}^2\theta}\right|\\
 \le~ &12\int_{\R^3} \norm{\psi}{L^\infty_{x_2,x_3}}|Q^{\frac{1}{2}}\Delta_{23}^2\theta|^2\dd x\\
 &\quad+C(M\eps)^3\bigl((1+t)^{-\frac{33}{32}}+(1+t)^{-\frac{17}{12}}+(1+t)^{-\frac{3}{2}}+(1+t)^{-\frac{53}{48}}\bigr)\\
 \le~ &12\int_{\R^3} \norm{\psi}{L^\infty_{x_2,x_3}}|Q^{\frac{1}{2}}\Delta_{23}^2\theta|^2\dd x+C(M\eps)^3(1+t)^{-\frac{33}{32}}.
\end{split}
\end{equation}
Collecting \eqref{eq:uniform-transport-Bx}, \eqref{eq:uniform-Q-bound}, \eqref{eq:uniform-regular-transverse}, \eqref{eq:uniform-shifted-product}, \eqref{eq:uniform-first-transverse} and \eqref{eq:nd-shear-control} in \eqref{eq:uniform-transport}, we obtain
\begin{equation}\label{eq:uniform-total-transport}
\begin{split}
 |J_4+J_5|
 &\le C\eta\bigl(\norm{\nabla_hu}{H^4}^2+\norm{\partial_1\theta}{H^4}^2+\norm{\nabla_h\theta}{H^2}^2\bigr)
            +C_{\eta,L}(M\eps)^3(1+t)^{-\frac{33}{32}}\\
 &\quad+12\int_{\R^3} \norm{\psi}{L^\infty_{x_2,x_3}}|Q^{\frac{1}{2}}\Delta_{23}^2\theta|^2\dd x\\
 &\quad+\frac{CM\eps}{1+t}\int_{\R^3}(-B)\bigl(|Q^{\frac{1}{2}}\Delta_{23}^2u|^2+|Q^{\frac{1}{2}}\Delta_{23}^2\theta|^2\bigr)\dd x.
\end{split}
\end{equation}

By $\frac{1}{27}\langle\xi\rangle^8\le1+\xi_1^8+|\xi_{23}|^8\le\langle\xi\rangle^8$, the velocity and temperature diffusion terms on the left of \eqref{eq:nd-identity} control $c_0(\nu\norm{\nabla_hu}{H^4}^2+\kappa\norm{\partial_1\theta}{H^4}^2)$ for some $c_0>0$. Substituting \eqref{eq:uniform-x1-bound}, \eqref{eq:uniform-cross-bound}, \eqref{eq:uniform-pressure}, \eqref{eq:uniform-diffusion}, \eqref{eq:uniform-weight-bound} and \eqref{eq:uniform-total-transport} into \eqref{eq:nd-identity}, we get
\begin{equation}\label{eq:nd-final-energy}
\begin{split}
 &\frac{\dd}{\dd t}\mathcal E_4(t)+\big(c_0-C_{\nu,\kappa}(\gamma+K^{-1}+\eta)-CLM\eps\big)
       \bigl(\nu\norm{\nabla_hu}{H^4}^2+\kappa\norm{\partial_1\theta}{H^4}^2\bigr)\\
 &+\bigg(\frac{\gamma}{2}-C\eta\bigg)\norm{\nabla_h\theta}{H^2}^2+(L-12)\int_{\R^3} \norm{\psi}{L^\infty_{x_2,x_3}}|Q^{\frac{1}{2}}\Delta_{23}^2\theta|^2\dd x\\
 &+\bigg(\frac{1}{16}-CM\eps\bigg)\int_{\R^3}\frac{-B}{1+t}
        \bigl(|Q^{\frac{1}{2}}\Delta_{23}^2u|^2+|Q^{\frac{1}{2}}\Delta_{23}^2\theta|^2\bigr)\dd x\\
 \le~ &C_{\eta,L}(M\eps)^3(1+t)^{-\frac{33}{32}}.
\end{split}
\end{equation}
Now fix $L=24$. Take $0<\gamma\le1$ as in \eqref{eq:uniform-energy-equivalence} with $8C_{\nu,\kappa}\gamma\le c_0$. Then choose $K\ge1$ and $\eta>0$ so that
\[
 \frac{C_{\nu,\kappa}}{K}\le\frac{c_0}{8},\qquad
 C_{\nu,\kappa}\eta\le\frac{c_0}{8},\qquad
 C\eta\le\frac{\gamma}{4}.
\]
The constants in these conditions and the next display are fixed to dominate the corresponding constants in the weight and energy estimates. Assume
\begin{align}\label{eq:constant}
 M\eps\le1,\qquad CKLM\eps\le1,\qquad
 CLM\eps\le\min\Bigl\{\frac12,\frac{c_0}{8}\Bigr\},\qquad
 CM\eps\le\frac1{32}.
\end{align}
Since $B(0)=0$, we have $\mathcal E_4(0)\le C\eps^2$. Integrating \eqref{eq:nd-final-energy} gives
\[
\begin{aligned}
 &\mathcal E_4(t)+\frac{c_0}{2}\int_0^t\bigl(\nu\norm{\nabla_hu}{H^4}^2+\kappa\norm{\partial_1\theta}{H^4}^2\bigr)\dd s
                +\frac{\gamma}{4}\int_0^t\norm{\nabla_h\theta}{H^2}^2\dd s\\
 \le~&\mathcal E_4(0)+C_{\eta,L}(M\eps)^3\int_0^t(1+s)^{-\frac{33}{32}}\dd s
 \le C\eps^2+32C_{\eta,L}(M\eps)^3.
\end{aligned}
\]
Thus by \eqref{eq:uniform-energy-equivalence},
\begin{align}
 &\sup_{0\le s\le t}\norm{(u,\theta)(s)}{H^4}^2
       +\int_0^t\bigl(\nu\norm{\nabla_hu}{H^4}^2+\kappa\norm{\partial_1\theta}{H^4}^2
                  +\norm{\nabla_h\theta}{H^2}^2\bigr)\dd s
 \le C_2\eps^2+C_3(M\eps)^3 .
 \label{eq:H4-improved-bound}
\end{align}
The constant $C_2$ depends on $\nu,\kappa,\gamma$, and $C_3$ also depends on $\eta,L$.

\subsection{Completing the proof of Theorem \ref{thm:main}}
Recalling \eqref{eq:bootstrap-core}--\eqref{eq:bootstrap-F-theta} and \eqref{eq:H4-improved-bound}, we choose $M\ge\max\{2,4C_0,\sqrt{8C_2}\}$. Take $\eps_0>0$ so that $M\eps_0$ satisfies \eqref{eq:constant} and
\[
 C_1M\eps_0\le\frac14,\qquad C_3M\eps_0\le\frac18.
\]
For $0<\eps\le\eps_0$, this gives
\begin{equation}\label{eq:boot-1}
\begin{split}
 C_0\eps+C_1M^2\eps^2
 &=M\eps\bigg(\frac{C_0}{M}+C_1M\eps\bigg)\le\frac{M\eps}{2},\\
 C_2\eps^2+C_3(M\eps)^3
 &=(M\eps)^2\bigg(\frac{C_2}{M^2}+C_3M\eps\bigg)\le\frac{(M\eps)^2}{4}.
\end{split}
\end{equation}
Let $T_{\max}$ be the maximal $H^4$ existence time. Define
\[
 T_*=\sup\bigl\{T\in(0,T_{\max}):\text{\eqref{eq:bootstrap-core}--\eqref{eq:H4ener} hold on }[0,T]\bigr\}.
\]
At $t=0$, the temperature sum in \eqref{eq:bootstrap-grad-theta} is at most $2\eps$. By \eqref{eq:data} and the weighted bound with constant $C_0$, all the bootstrap inequalities hold strictly at $t=0$. Hence $T_*>0$.
By Remark~\ref{rem1}, \eqref{eq:H4-improved-bound} and \eqref{eq:boot-1}, the bounds in \eqref{eq:bootstrap-core}--\eqref{eq:H4ener} hold with $M\eps/2$ in place of $M\eps$ on $[0,T_*)$. If $T_*<T_{\max}$, continuity gives the improved bounds at $T_*$ and extends the bootstrap interval past $T_*$. Thus $T_*=T_{\max}$.
The uniform $H^4$ bound and the local existence time estimate at the beginning of Section~\ref{sec:decay} give $T_{\max}=\infty$. The zero data give the zero solution.

Finally, for general data satisfying \eqref{eq:data}, mollification preserves $\diver u_0=0$ and gives initial sizes at most $\eps$. The uniform $H^4$ bound gives a common local existence time at each restart. Iterating continuous dependence on the data gives convergence in $C([0,t];H^4)$ on each finite interval.
The decay estimates pass to the limit by this convergence. Weak lower semicontinuity of the dissipation integrals in \eqref{eq:H4-improved-bound}, followed by $t\to\infty$, gives \eqref{eq:main-top}. Since this procedure is standard, we omit the details. The proof of Theorem \ref{thm:main} is thus complete.

\section*{Acknowledgements}
T. Yu was supported by the National Natural Science Foundation of China (Grant No. 12501297), the Natural Science Foundation of Liaoning Province in China (Grant No. 2026-BS-0217), and the Fundamental Research Funds for the Central Universities (Grant No. 3132026351). Y. Zhong was supported by the National Natural Science Foundation of China (Grant Nos. 12301289 and 12571246). N. Zhu was supported by the National Natural Science Foundation of China (Grant Nos. 12301285 and 12171010) and the Shandong Provincial Natural Science Foundation (Project No. ZR2023QA002).

\subsection*{Data availability}
No data were used in the research described in this article.

\subsection*{Disclosure statement}
The authors declare that they have no conflict of interest.

\end{document}